\documentclass[11pt,reqno]{amsart}
\usepackage[a4paper,margin=27mm,headheight=14pt]{geometry}
\usepackage{amsmath,amssymb,mathtools,xcolor}
\definecolor{ink}{HTML}{1D4C64}
\usepackage[colorlinks=true,linkcolor=ink,citecolor=ink,urlcolor=ink,bookmarksnumbered=true,bookmarksdepth=2]{hyperref}
\newtheorem{theorem}{Theorem}[section]
\newtheorem{proposition}[theorem]{Proposition}
\newtheorem{lemma}[theorem]{Lemma}
\numberwithin{equation}{section}
\newcommand{\R}{\operatorname{Re}}
\newcommand{\I}{\operatorname{Im}}
\newcommand{\eps}{\varepsilon}
\newcommand{\dd}{\,\mathrm d}
\newcommand{\roc}{Rouch\'e}
\allowdisplaybreaks[1]
\makeatletter
\renewcommand{\section}{\@startsection{section}{1}{\z@}%
  {.6\linespacing \@plus .2\linespacing}{.3\linespacing}%
  {\normalfont\scshape\centering}}
\renewcommand{\subsection}{\@startsection{subsection}{2}{\z@}%
  {.3\linespacing \@plus .1\linespacing}{-.5em}{\normalfont\bfseries}}
\renewcommand{\subsubsection}{\@startsection{subsubsection}{3}{\z@}%
  {.3\linespacing \@plus .1\linespacing}{-.5em}{\normalfont\itshape}}
\makeatother

\newcommand{\Ds}{\mathbb D}

\hypersetup{pdftitle={Zeros of the deformed exponential and conjectures of Sokal}}
\title[Zeros of the deformed exponential]{Zeros of the deformed exponential\\
and conjectures of Sokal}
\author{Guiyu Xie}
\address{Qiuzhen College, Tsinghua University, Beijing 100084, P.R. China}
\email{xiegy25@mails.tsinghua.edu.cn}
\author{Cheng Zhang}
\address{Yau Mathematical Sciences Center, Tsinghua University, Beijing 100084, P.R. China}
\email{czhang98@tsinghua.edu.cn}
\date{}
\begin{document}

\begin{abstract}
We prove three conjectures of Sokal and answer a question of Eremenko
and Ostrovskii. For $0<|q|\le1$, $q\ne1$, the zeros $x_k(q)$ of the
deformed exponential are simple and satisfy
\mbox{$|x_k(q)|<|q|\,|x_{k+1}(q)|$} for $k\ge1$.
The normalized zeros $-q^{k-1}x_k(q)/k$ extend holomorphically to
$|q|<1$. We give two-sided bounds for their positive Taylor coefficients
$a_{k,n}$ in terms of $k$, $n$ and the divisor sum $\sigma_1(n)$.
For fixed $k$ the coefficients converge to $1/(ke)$ with square-summable errors.
\end{abstract}
\maketitle
\setlength{\abovedisplayskip}{4pt plus 3pt minus 1pt}
\setlength{\belowdisplayskip}{\abovedisplayskip}

\section{Introduction}\label{intro}
Let $\Ds$ be the open unit disk and $\mathbb T=\partial\Ds$.
For $z\in\mathbb C$ and $q\in\overline{\Ds}$, the \emph{deformed exponential function}
is defined by
\begin{equation}\label{Fdef}
 F(z,q)=\sum_{j\ge0}q^{j(j-1)/2}\frac{z^j}{j!}.
\end{equation}
Termwise differentiation of \eqref{Fdef} gives the pantograph equation \cite{Is,WZ}
\begin{equation}\label{diffeqs}
 F_z(z,q)=F(qz,q),\qquad F(0,q)=1.
\end{equation}
By \eqref{diffeqs}, a zero $z$ of $F(\cdot,q)$ is multiple if and only if $qz$ is also a zero.

For $0<q<1$, $F$ is the partition function of a one-site lattice gas
\cite{Sok,WZ}. The distance from the origin to the nearest zero is the
radius of convergence in $z$ of $\log F(z,q)$, the exponential
generating function for connected labelled graphs with edge weight $q-1$~\cite[(3.4), (3.9)]{ScottSokal}.

Following Zhang \cite{Zhang} and Wang--Zhang \cite{WZ}, we index the
zeros by integers $k\ge1$. Near $q=0$ the terms of degrees $k-1$ and $k$
in \eqref{Fdef} cancel at $z=-kq^{1-k}$. This suggests scaling $z$ by $-q^{1-k}$.
Let $e_j=(j-k)(j-k+1)/2$ for $j\in\mathbb Z$. For $w\in\mathbb C$ and
$0<|q|\le1$, define
\begin{equation}\label{normalized}
 H_k(w,q)=(-1)^k(k-1)!\,q^{\binom k2}F(-q^{1-k}w,q)
  =(k-1)!\sum_{j\ge0}(-1)^{j+k}q^{e_j}\frac{w^j}{j!}.
\end{equation}
The series on the right extends $H_k$ to $q=0$, where
$H_k(w,0)=w^{k-1}(w/k-1)$ has a simple zero at $w=k$.
By \eqref{normalized} the implicit function theorem defines $w_k$ uniquely near $q=0$ by
\begin{equation}\label{eq:wk}
 H_k(w_k(q),q)=0,\qquad w_k(0)=k.
\end{equation}
The holomorphic function $w_k$ has real Taylor coefficients by conjugation.
For small nonzero $q$, \eqref{normalized} and \eqref{eq:wk} give a zero of $F$ and its normalization
\begin{equation}\label{germ}
 x_k(q)=-q^{1-k}w_k(q),\qquad
 X_k(q)=\frac{w_k(q)}k=1+\sum_{n\ge1}a_{k,n}q^n .
\end{equation}
We retain $w_k=kX_k$ and $x_k=-q^{1-k}w_k$ from \eqref{germ} wherever defined.

\subsection{Sokal's conjectures and the multiple-zero problem}
In 2009 Sokal \cite[pp.~7--8, 11]{Sok09} conjectured that for $|q|<1$
the zeros are simple and have distinct moduli. He suggested that both
properties also hold for $|q|=1$. He further conjectured that
$a_{k,n}\ge0$ for all $k,n\ge1$.

For $0<q<1$ all zeros are simple and negative \cite{MFB,Is}.
By Rolle's theorem and \eqref{diffeqs}, the first $k$ gaps contain at least $k$ derivative zeros, so $|x_k|/q<|x_{k+1}|$.
The ratio $|x_{k+1}|/|x_k|$ tends to $1/q$ \cite{Lang}.
Dyachenko \cite[Section~4.9, p.~101]{Dya} proves simplicity and separation by
modulus for purely imaginary $q$ and refers to his earlier proof for negative real $q$.
Sokal \cite[p.~7]{Sok} attributes to Eremenko the result that,
for $q$ in compact subsets of $0<|q|<1$, all sufficiently large zeros of $F(\cdot,q)$
are simple and asymptotic to $-kq^{1-k}$.
Eriksson \cite[Corollary~7.2]{Erik} reports distinct moduli for $0<|q|\le4/9$
and $|x_k|<|q|\,|x_{k+1}|$ for $0<|q|\le(50/93)^2$.

For $|q|=1$, a related question arose in the study of the pits
effect. For $\alpha\in\mathbb R$ let
\begin{equation}\label{eq:phaseEO}
 f_\alpha(z)=\sum_{n\ge0}e^{2\pi i\alpha n^2}\frac{z^n}{n!}
 =F\big(e^{2\pi i\alpha}z,e^{4\pi i\alpha}\big).
\end{equation}
Eremenko and Ostrovskii \cite[Theorem~3 and p.~935]{EO} proved
completely regular growth for irrational $\alpha$ and asked whether
$f_\alpha$ can have a multiple zero.

Let $\sigma_j(n)=\sum_{d\mid n}d^j$ for $j\ge0$ and $n\ge1$,
with $d$ positive. For fixed $0<q<1$, Zhang \cite[Theorem~1]{Zhang} proved
\begin{equation}\label{eq:history}
 X_k(q)=1+\frac1{k^2}\sum_{n\ge1}\sigma_1(n)q^n+o(k^{-2})
 \qquad(k\to\infty).
\end{equation}
Wang and Zhang \cite[Theorem~1]{WZ} extended \eqref{eq:history} to all orders.
For fixed $n\ge1$, Kuznetsov's formulas \cite[Theorem~3]{Kuz} imply
\[
 a_{k,n}=\frac{\sigma_1(n)}{(k+n/2)^2}+O_n(k^{-4})\qquad(k\to\infty).
\]
He also verified nonnegativity through degree $300$ for every $k$ \cite[Section~3]{Kuz}.
Tserkovny and Bushuev proved that $\log X_k$ is strictly convex on
$(0,1)$ \cite[Theorem~4]{TBreal}. They also disproved Sokal's stronger conjecture
\cite[p.~12]{Sok09} that $[q^n](1/X_k)\le0$ for all $k,n\ge1$ by taking
$k=64$ and $n=840$ \cite[Theorem~1]{TBrec}.

For fixed $k$, let $y=(1-q)/q$ with $0<q<1$. The zero asymptotics in
\cite[Theorem~1, (3)]{RRW} (see also \cite{Dov}) give
$-x_k(q)\sim1/(ey)$ as $q\uparrow1$. Hence by \eqref{germ},
\[
 \lim_{q\uparrow1}(1-q)X_k(q)=\frac1{ke}.
\]
By Abel's theorem, if $a_{k,n}$ converges as $n\to\infty$, its limit
must therefore be $1/(ke)$.

\subsection{Main results}
Since radial limits need not preserve strict inequalities, we first
order the zeros by modulus for $|q|=1$ and then treat $0<|q|<1$.

\begin{theorem}\label{explicit}
Each $X_k$ in \eqref{germ} extends to a nonvanishing continuous function on
$\overline{\Ds}\setminus\{1\}$, holomorphic in $\Ds$. The product
\begin{equation}\label{zeroProduct}
 F(z,q)=\prod_{k\ge1}\bigg(1-\frac{z}{x_k(q)}\bigg)
\end{equation}
converges locally uniformly on $\mathbb C\times\Ds$, with
$1/x_k$ defined at $q=0$ by continuity.
For $|q|\le1$ all zeros of $F(\cdot,q)$ are simple.
For $0<|q|\le1$, $q\ne1$, the values $x_k(q)$ exhaust the zeros and satisfy
\begin{equation}\label{sharpOrd}
 |x_k(q)|<|q|\,|x_{k+1}(q)|\qquad(k\ge1).
\end{equation}
\end{theorem}

Theorem~\ref{explicit} proves Sokal's conjectures on simplicity and
separation by modulus for $|q|<1$ and extends both conclusions to $|q|=1$.
By \eqref{eq:phaseEO}, it also answers the question of Eremenko and
Ostrovskii. For every real $\alpha$, all zeros of $f_\alpha$ are simple
and have distinct moduli.

Our second theorem strengthens Sokal's coefficient conjecture by giving
the order of $a_{k,n}$ even when $k$ and $n$ grow together.

\begin{theorem}\label{coeffMain}
For all integers $k,n\ge1$, the coefficients in \eqref{germ} satisfy
\begin{equation}\label{goal}
 a_{k,n}\approx\frac1k\min\left\{1,\frac nk\right\}
      +\frac{\sigma_1(n)}{k^2}e^{-n/k},
\end{equation}
where the implied constants are absolute.
For every fixed integer $k\ge1$,
\begin{equation}\label{ell2}
 \lim_{n\to\infty}a_{k,n}=\frac1{ke},
 \qquad
 \sum_{n\ge1}\left|a_{k,n}-\frac1{ke}\right|^2<\infty.
\end{equation}
\end{theorem}

Both terms in \eqref{goal} are necessary. For fixed $k$ the second tends
to zero, whereas $ka_{k,n}\to1/e$ by \eqref{ell2}. On the diagonal,
$ka_{k,k}\approx\sigma_1(k)/k$ is unbounded, since for $k=m!$ we have
$\sigma_1(k)/k=\sum_{d\mid k}1/d\ge\sum_{d=1}^m1/d$.
By \eqref{goal} all coefficients in \eqref{germ} are positive, so $X_k^{(j)}(q)>0$ for $0<q<1$ and $j\ge1$.

\subsection{Organization}
In Section~\ref{sec:reduction} we deduce Theorem~\ref{explicit} from
Proposition~\ref{p:join} by the maximum principle and Green's identity.
Section~\ref{sec:prelim} gives the Fourier and saddle point estimates
used in the two approximations. Propositions~\ref{p:lambert},
\ref{p:saddle} and~\ref{p:cusp} select zeros on the corresponding arcs.
In Section~\ref{sec:joinproof} we prove Proposition~\ref{p:join} by
ordering the selected zeros and showing that they exhaust the zeros of $F$.
In Section~\ref{sec:comparebranches} we prove Theorem~\ref{coeffMain}
using a coefficient recurrence and Fourier inversion.

\subsection{Notation}
We use principal branches and fill in removable singularities unless otherwise stated.
Let 
$t_+=\max(t,0)$ for real $t$, and $\operatorname{sinc}z=\sin z/z$.
We write $f^{\circ2}=f\circ f$.
We write $[v^j]f$ for the coefficient of $v^j$ in a power or Laurent series.
We use subscripts for partial derivatives, as in $F_z=\partial_z F$.
For nonnegative quantities, $U\lesssim V$ or $V\gtrsim U$ means $U\le CV$
with $C$ absolute unless subscripted, and $U\approx V$ means both
$U\lesssim V$ and $V\lesssim U$. We write $U\sim V$ if $U/V\to1$.
For $v>0$ let
\begin{equation}\label{eq:gaussianmean}
 \langle f\rangle_v=\frac1{\sqrt{2\pi v}}\int_{\mathbb R}f(t)e^{-t^2/(2v)}\dd t .
\end{equation}

\subsection*{Acknowledgments}
We thank Professor Alan Sokal for encouraging this work and for helpful discussions
during his  visit to Tsinghua University in 2025.

\section{Reduction and proof of Theorem~\ref{explicit}}\label{sec:reduction}
We deduce Theorem~\ref{explicit} from the following description of the zeros for $q\in\mathbb T\setminus\{1\}$,
where the $w_k$ are defined independently of the germs \eqref{eq:wk}.

\begin{proposition}\label{p:join}
For each $q\in\mathbb T\setminus\{1\}$ the zeros of $F(\cdot,q)$,
counted with multiplicity, can be listed as
\begin{equation}\label{onCircle}
 -q^{1-k}w_k(q),\qquad w_k(q)\notin(-\infty,0],\qquad
 |w_k(q)|<|w_{k+1}(q)|\quad(k\ge1).
\end{equation}
For each fixed $k$,
\begin{equation}\label{eq:bdryX}
 e(1-q)w_k(q)=1+O_k(|1-q|^{2/3})\qquad(q\to1,\ |q|=1).
\end{equation}
\end{proposition}

For $0<|q|<1$ and $r>0$ let $c=-\tfrac12\log|q|$. By \eqref{Fdef} and
$\sum_{j\ge0}1/j!=e$,
\[
 \log\max_{|z|=r}|F(z,q)|
 \le 1+\max_{x\in\mathbb R}\{(c+\log r)x-cx^2\}
 =1+\frac{(c+\log r)^2}{4c}.
\]
Thus $F(\cdot,q)$ is transcendental of order zero and has infinitely many
zeros by Hadamard factorization \cite[Ch.~5, Theorem~5.1]{SS}.
Write $r_1(q)\le r_2(q)\le\cdots$ for their moduli, counted with multiplicity.
By \roc's theorem and \eqref{onCircle} of Proposition~\ref{p:join}, each $r_j$ is continuous
up to $\mathbb T\setminus\{1\}$, where $r_j=|w_j|$.
Let $S_0=u_0=0$. For $m\ge1$ define
\begin{equation}\label{eq:envelope}
 S_m=-\sum_{j=1}^m\log r_j,\qquad
 u_m=S_m-\binom m2\log|q|-m\log|1-q|,\qquad u_m(0)=-\log(m!).
\end{equation}

\begin{lemma}\label{lem:um}
Each $u_m$ in \eqref{eq:envelope} is harmonic on $\Ds$ and extends continuously to $\overline\Ds$, with $u_m(1)=m$.
\end{lemma}

\begin{proof}[Proof of Theorem~\ref{explicit} from Lemma~\ref{lem:um}]
By \eqref{eq:envelope}, for $m\ge1$ and $0<|q|=r<1$,
\begin{equation}\label{eq:gap}
 v_m(q):=2u_m(q)-u_{m-1}(q)-u_{m+1}(q)
 =\log\frac{|q|r_{m+1}(q)}{r_m(q)}\ge\log r.
\end{equation}
By Lemma~\ref{lem:um} and \eqref{eq:gap}, the minimum principle gives
$v_m\ge\log r$ on $|q|\le r$. Letting $r\uparrow1$ gives $v_m\ge0$ in $\Ds$.
By \eqref{eq:envelope}, $v_m(0)=\log(1+1/m)>0$. The strong minimum
principle gives $v_m>0$, hence $r_m<|q|r_{m+1}$ by \eqref{eq:gap}.

The zeros are simple, so the implicit function theorem gives local
holomorphic branches. By \eqref{normalized} and \roc's theorem,
$H_k(\cdot,q)$ has $k-1$ zeros near zero and one near $k$ for small $|q|$.
Thus the branch in \eqref{eq:wk} has rank $k$ after rescaling by \eqref{germ}.
The rank determines each branch on overlaps and gives \eqref{sharpOrd}.
Thus the $w_k$ extend holomorphically without zeros to $\Ds$ and continuously
to the boundary values in \eqref{onCircle}.
Since $1/x_k=-q^{k-1}/w_k$ by \eqref{germ} and $1/r_k\le |q|^{k-1}/r_1$,
\eqref{zeroProduct} converges locally uniformly. Hadamard factorization and
\eqref{diffeqs} identify it with $F$. By \eqref{Fdef}, $F(z,0)=1+z$ and $F(z,1)=e^z$.
\end{proof}

\begin{proof}[Proof of Lemma~\ref{lem:um}]
By \eqref{normalized} the $j$th smallest zero modulus of $H_j(\cdot,q)$ is $|q|^{j-1}r_j(q)$ for $q\ne0$
and tends to $j$ by \roc's theorem, since $H_j(w,0)=w^{j-1}(w/j-1)$.
Thus by \eqref{eq:envelope}, $u_m(q)\to-\log(m!)=u_m(0)$ as $q\to0$.

Fix $0<|q_0|<1$ and let $\{a+1,\ldots,b\}=\{j:r_j(q_0)=r_m(q_0)\}$.
For $\ell\in\{a,b\}$ with $\ell>0$, the gap $r_\ell<r_{\ell+1}$ persists
near $q_0$. Enclose the first $\ell$ zeros at $q_0$ in disjoint small disks
avoiding zero, one disk per distinct zero. Choose a branch of $\log z$ on
each disk and let $\Gamma_\ell$ be the union of their positively oriented
boundaries. By the residue theorem,
\[
 S_\ell(q)=-\R\bigg(\frac1{2\pi i}\int_{\Gamma_\ell}
 \log z\,\frac{F_z(z,q)}{F(z,q)}\dd z\bigg)
 \qquad(q\text{ near }q_0).
\]
The integral is holomorphic in $q$, so $S_a$ and $S_b$ are harmonic near
$q_0$. By \eqref{eq:envelope}, $S_j-S_{j-1}=-\log r_j$ is nonincreasing in $j$, so
\[
 S_m\ge\frac{b-m}{b-a}S_a+\frac{m-a}{b-a}S_b
\]
with equality at $q_0$. The mean value property on the right gives the
submean inequality for $S_m$ at $q_0$. By \eqref{eq:envelope}, $u_m$ is
subharmonic off zero and hence on $\Ds$ by continuity at zero.

Near each $q\in\mathbb T\setminus\{1\}$ the first $m$ zeros are simple and
separated in modulus by \eqref{onCircle}. Integrating $zF_z/(2\pi iF)$
around each disk gives local zero branches $x_j$. Their normalizations
$w_j=-q^{j-1}x_j$ as in \eqref{germ} are locally holomorphic in $\Ds$ and
smooth up to the arc by \eqref{Fdef}. Let
\begin{equation}\label{eq:localLog}
 L=-\sum_{j=1}^m\big(\log(1-q)+\log w_j(q)\big),\qquad u_m=\R L .
\end{equation}
The second identity follows from \eqref{eq:envelope}. By \eqref{onCircle},
the principal logarithms make $L$ single-valued on $\mathbb T\setminus\{1\}$.
Since $|\arg(1-q)+\arg w_j|<3\pi/2$, \eqref{eq:bdryX} gives
\begin{equation}\label{eq:boundaryLog}
 L=m+O_m(|1-q|^{2/3})\qquad(q\to1,\ |q|=1).
\end{equation}

Let $h$ be the Poisson extension of the boundary values of $u_m$, with
value $m$ at $1$ by \eqref{eq:boundaryLog}. It is continuous on
$\overline\Ds$ and smooth up to each open arc away from $1$.
By \eqref{Fdef}, as $q\to1$, $F(\cdot,q)\to e^z$ locally uniformly, so $r_1(q)\to\infty$
and $u_m(q)\le m\log(1/|1-q|)+O_m(1)$ by \eqref{eq:envelope}.
For $\eps>0$, since $\R[(1-q)^{-1/2}]\ge(2|1-q|)^{-1/2}$, the function
$u_m-h-\eps\R[(1-q)^{-1/2}]$ tends to $-\infty$ at $1$.
The maximum principle followed by $\eps\downarrow0$ gives $u_m\le h$.

If $u_m\ne h$, the strong maximum principle gives $u_m<h$ in $\Ds$.
Choose $c>0$ so that $u_m\le h+c\log|q|$ on $|q|=1/2$.
Since $u_m\le h$ and $\log|q|\to0$ at the outer circle, the maximum
principle extends this comparison to $1/2\le|q|<1$.
Let $\partial_\nu$ denote the outward normal derivative and $s$ counterclockwise
arclength. Differentiating on $\mathbb T\setminus\{1\}$ and applying the
Cauchy--Riemann equations to \eqref{eq:localLog} gives
\begin{equation}\label{eq:flux}
 c\dd s\le(\partial_\nu u_m-\partial_\nu h)\dd s=\dd(\I L)-\partial_\nu h\dd s .
\end{equation}
Let $\Omega=\Ds\cap\{|1-q|>\eps\}$, $I=\partial\Omega\cap\mathbb T$ and
$\phi=\log(|1-q|/\eps)$. Since $\phi=0$ on the inner arc, integration
by parts in \eqref{eq:flux} on $I$ and Green's identity for $h,\phi$ give
\[
 c\int_I\phi\dd s\le-\int_I (\I L)\dd\phi-\int_{\partial\Omega}h\partial_\nu\phi\dd s
 =O_m(1).
\]
Indeed $|(\I L)\dd\phi|\lesssim_m|1-q|^{-1/3}\dd s$ by \eqref{eq:boundaryLog},
while $\partial_\nu\phi=1/2$ on $I$ and $-1/\eps$ on the inner arc of
length at most $\pi\eps$. The left side tends to infinity. Hence $u_m=h$, giving the claimed continuous extension.
\end{proof}

\section{Fourier expansion and saddle point analysis}\label{sec:prelim}
We develop and compare two approximations to the zeros of $H_k$ in \eqref{normalized}, one based on
a Lambert series and the other on the saddle points of a Gaussian integral.

\subsection{Choice of a root of unity}\label{prelim}
Fix $k\ge1$. A \emph{lift} of $q\in\mathbb T\setminus\{1\}$ is a pair
$(\zeta,\theta)$ such that
\begin{equation}\label{eq:lift}
 q=\zeta e^{-i\theta},\qquad \theta\in\mathbb R,\qquad
 \zeta\ \text{has order }b,\qquad \delta=\pi/b .
\end{equation}
For this lift define the height at scale $r>0$ by
\begin{equation}\label{eq:latticepars}
 \Lambda(r)=\frac{r\delta^2}{1+r^2\theta^2},\qquad \Lambda=\Lambda(k).
\end{equation}
At each scale only finitely many lifts exceed any fixed positive height.

\begin{lemma}\label{height}
At most one lift has $\Lambda(r)>\pi/2$. For $r\ge1$ some lift has
$\Lambda(r)\ge\pi\sqrt3/4$.
\end{lemma}
\begin{proof}
Let $z=(\arg q+i/r)/(2\pi)$. In \eqref{eq:lift}, writing $\theta=2\pi a/b-\arg q$ identifies
lifts ($a\in\mathbb Z$, $\gcd(a,b)=1$) with primitive vectors $w=bz-a$ of $\mathbb Z+\mathbb Z z$ with $b>0$.
By \eqref{eq:latticepars}, $\Lambda(r)=\pi\I z/(2|w|^2)$ and distinct lifts give
$|w_1w_2|\ge\I z$ by area.

Complete a shortest nonzero vector $w$ to a lattice basis $w,v$.
Reduce $v$ modulo $w$ so that $|\R(v/w)|\le1/2$. Since $|v/w|\ge1$,
\[
 \I z=|w|^2|\I(v/w)|\ge\sqrt3\,|w|^2/2 .
\]
For $r\ge1$ this gives $|w|<1$, so one of $\pm w$ represents a lift.
\end{proof}

Let $\Lambda_*=\Lambda_*(k,q)$ be the maximum of \eqref{eq:latticepars} at $r=k$, restricting to
$\zeta=1$ for $k<6$. Define
\begin{equation}\label{eq:heightcut}
 M_k=\min(k,50),\qquad R_k=\frac{7k}{2M_k},\qquad
 \Lambda_0=\begin{cases}R_k&k<100,\\ \tfrac32\log k&k\ge100.\end{cases}
\end{equation}
The components of $\{q:\Lambda_*\le\Lambda_0\}$ and
$\{q:\Lambda_*\ge\Lambda_0\}$ are the \emph{Lambert arcs} and
\emph{saddle arcs}, respectively. On each arc we seek a piecewise continuous
solution $X=X(q)$ of
\begin{equation}\label{eq:selzero}
 H_k(kX,q)=0,\qquad X\in\mathbb C\setminus(-\infty,0].
\end{equation}

The Lambert approximation uses the radius $C_r$ ($r>0$) and correction $\Delta_k$
\begin{equation}\label{eq:radiusT}
 C_r=\frac25\big(1+(r/2-3/4)^2\big),\qquad
 \Delta_k(q)=
 \begin{cases}
  0 & k\ge6,\\[2pt]
  \dfrac{(k-2)_+}{6}\bigg(\dfrac{1-q}{2k+1+(2k-1)q}\bigg)^5 & k<6.
 \end{cases}
\end{equation}

\begin{lemma}\label{lem:lamranges}
For $k>50$,
\begin{equation}\label{eq:Tscale}
 \Lambda_0^2/k<1/2,\qquad \Lambda_0\le\tfrac32\log k+1/2 .
\end{equation}
Let $\alpha_k=\sqrt{2\pi^2/(7k)-1/k^2}$. Then $\alpha_k$ decreases with $k$.
For $b=1$, $\Lambda\ge7/2$ exactly when $|\theta|\le\alpha_k$.
\end{lemma}
\begin{proof}
By \eqref{eq:heightcut}, $\Lambda_0^2/k$ and $\Lambda_0-\tfrac32\log k$ increase up to $k=99$
and are nonincreasing for $k\ge100$. Check $99,100$ and use \eqref{eq:latticepars} for $\alpha_k$.
\end{proof}

For $k<6$ and $q=-e^{i\vartheta}$, $|\vartheta|<\pi$, \eqref{eq:radiusT} gives
\begin{equation}\label{eq:localized}
 v=2i\frac{1+q}{1-q}=2\tan(\vartheta/2),\qquad
 |v|\ge|\vartheta|,\qquad \Delta_k(q)=\frac{(k-2)_+}{6(1-ikv)^5}.
\end{equation}

\subsection{Fourier expansion and the Lambert series}\label{multipliers}
For a lift \eqref{eq:lift} and the exponents $e_j$ in \eqref{normalized}, let
\begin{equation}\label{eq:halfarg}
 N=k-1/2,\qquad M=j-N,\qquad \psi(M)=(-1)^{j-k}\zeta^{e_j}\qquad(j\in\mathbb Z).
\end{equation}
Since $2e_j=M^2-1/4$, \eqref{normalized} becomes
\begin{equation}\label{half}
 H_k(kX,q)=(k-1)!\,e^{i\theta/8}
 \sum_{j\ge0}\psi(M)e^{-i\theta M^2/2}\frac{(kX)^j}{j!}.
\end{equation}

\begin{lemma}\label{lem:fourier}
For odd $\ell\in\mathbb Z$ let
$\widehat\psi_\ell=b^{-1}\sum_{j=1}^b\psi(j-N)e^{-i\ell\delta(j-N)}$.
Then $\psi$ is odd and
\begin{equation}\label{psiFourier}
 \psi(M)=\sum_{\ell=1,3,\ldots,2b-1}\widehat\psi_\ell e^{i\ell\delta M},
 \quad \widehat\psi_{-\ell}=\widehat\psi_{\ell+2b}=-\widehat\psi_\ell,
 \quad |\widehat\psi_\ell|=b^{-1/2}\quad(\ell\text{ odd}).
\end{equation}
\end{lemma}
\begin{proof}
Reflection reverses the sign in \eqref{eq:halfarg}, as does translation
by $b$ since $(-1)^b\zeta^{b(b+1)/2}=-1$. Thus only odd frequencies occur
modulo $2b$. The two coefficient symmetries follow from oddness and
$e^{2\pi iM}=-1$. Writing $\zeta=e^{2ia\delta}$ with $a\in\mathbb Z$ coprime to $b$, we have
\[
 \psi(M+1)=-e^{2ia\delta(M+1/2)}\psi(M),\qquad
 |\widehat\psi_\ell|=|\widehat\psi_{\ell-2a}|.
\]
Thus Parseval gives the common modulus.
\end{proof}

Replacing the factorial weights in \eqref{half} by a Gaussian in $M$
leads to an odd theta series. For complex $s$ with $\R s>-1$ let
\begin{equation}\label{eq:liftvars}
 C=1+s,\qquad \eta=1/C,\qquad \rho=\delta\eta,\qquad d=|\rho|.
\end{equation}
For $s=ik\theta$ \eqref{eq:latticepars} and \eqref{eq:liftvars} give $\Lambda=kd^2$ and
\begin{equation}\label{eq:halfparam}
 c=\bar C/C,\qquad \eta=(1+c)/2,\qquad Z=k\rho^2=\Lambda c .
\end{equation}
For $Q=qe^{-1/k}$ define $v_{\rm L}$ by the absolutely convergent series
\begin{equation}\label{lambert}
 k^2v_{\rm L}(q)=\sum_{j\ge1}\sigma_1(j)Q^j-\frac1{24}
 =\sum_{j\ge1}\frac{jQ^j}{1-Q^j}-\frac1{24}.
\end{equation}
For odd $\ell\in\mathbb Z$ define $\gamma_\ell,g_\ell$ using \eqref{psiFourier}.
Sums over positive modes below run over odd indices only. Let
\begin{equation}\label{eq:Gtheta}
 \gamma_\ell=\widehat\psi_\ell/\widehat\psi_1,\qquad
 g_\ell=\gamma_\ell e^{-(\ell^2-1)kC\rho^2/2},\qquad
 S_1=\sum_{\ell\ge1}\ell g_\ell .
\end{equation}

For $a\in\mathbb R$ and Schwartz functions $g$ we use Poisson summation \cite[1.8.14]{DLMF} in the form
\begin{equation}\label{eq:poisson}
 \sum_{j\in\mathbb Z}g(j+a)=\sum_{\ell\in\mathbb Z}e^{2\pi i\ell a}\widehat g(2\pi\ell),
 \qquad \widehat g(\xi)=\int_{\mathbb R}g(x)e^{-i\xi x}\dd x .
\end{equation}

\begin{lemma}\label{lem:theta}
For $v\in\mathbb C$ and $\R C>0$,
\begin{equation}\label{thetaPoisson}
 \sum_{M\in\mathbb Z+1/2}\psi(M)e^{-CM^2/(2k)+vM}
 =\sqrt{\frac{2\pi k}{C}}
  \sum_{\ell\ {\rm odd}}\widehat\psi_\ell
  \exp\bigg(\frac{k(v+i\ell\delta)^2}{2C}\bigg).
\end{equation}
At $C=1+ik\theta$, $S_1$ in \eqref{eq:Gtheta} is nonzero. Define $\Theta$ by the last equality in
\begin{equation}\label{thetaexact}
 kv_{\rm L}+\frac\eta2=\frac Z{6S_1}\sum_{\ell\ge1}\ell^3g_\ell
 =\frac Z6+\Theta.
\end{equation}
For $\Lambda\ge15/16$ and $u=e^{-4\Lambda}$,
\begin{equation}\label{Fouriertails}
 |S_1-1|\le\frac{3u}{1-u},\qquad |\Theta|\le\frac{4\Lambda u}{1-4u}.
\end{equation}
\end{lemma}
\begin{proof}
Apply \eqref{eq:poisson} with $a=1/2$ to each mode in \eqref{psiFourier}.
The sign $(-1)^j$ of the $j$th translate is absorbed by the shift
$\ell\mapsto\ell-2bj$, giving \eqref{thetaPoisson}.
Differentiate \eqref{thetaPoisson} at $v=0$. In Jacobi's formulas
\cite[20.2.1, 20.5.1]{DLMF} take the nome $r$ with $r^2=Q=\zeta e^{-C/k}$,
differentiate at zero and divide by $2r^{1/4}$.
Pairing opposite modes as in \eqref{eq:Gtheta} gives
\begin{equation}\label{Jacobi}
 e^{-C/(8k)}\prod_{j\ge1}(1-Q^j)^3
 =2ik\rho\widehat\psi_1\sqrt{\frac{2\pi k}{C}}e^{-kC\rho^2/2}S_1\ne0 .
\end{equation}
Logarithmic differentiation of \eqref{Jacobi} in $C$, using \eqref{eq:liftvars} and \eqref{eq:Gtheta}, gives
\[
 -\frac1{8k}+\frac3k\sum_{j\ge1}\frac{jQ^j}{1-Q^j}
 =-\frac3{2C}+\frac{k\rho^2}{2S_1}\sum_{\ell\ge1}\ell^3g_\ell .
\]
At $C=1+ik\theta$, $Q=qe^{-1/k}$, so the left side is $3kv_{\rm L}(q)$ by \eqref{lambert}, giving \eqref{thetaexact}.

By \eqref{psiFourier} and \eqref{eq:Gtheta}, $|g_\ell|=u^{(\ell^2-1)/8}$. By \eqref{thetaexact}, successive absolute terms in
$S_1-1$ and $6S_1\Theta/Z=\sum_{\ell\ge3}\ell(\ell^2-1)g_\ell$
have ratio at most $5u^2\le u$ for $\Lambda\ge15/16$.
Summing from $\ell=3$ gives \eqref{Fouriertails}.
\end{proof}

For a fixed lift let
\begin{equation}\label{eq:shiftz}
 \eta_r=(1+ir\theta)^{-1},\qquad z_r=r\delta^2\eta_r^2/6-\eta_r/2
 \qquad (r>0).
\end{equation}

\begin{lemma}\label{lem:drift}
For $r,l>0$, if $\Lambda(r)+\Lambda(l)\ge3/2$, then
\begin{equation}\label{eq:drift}
 |z_r-z_l|\le\frac{|r-l|}6\sqrt{\frac{\Lambda(r)\Lambda(l)}{rl}} .
\end{equation}
\end{lemma}
\begin{proof}
By \eqref{eq:shiftz},
\[
 6(z_r-z_l)=(r-l)\eta_r\eta_l\big(\delta^2(\eta_r+\eta_l-1)+3i\theta\big).
\]
The first term in parentheses has modulus at most $\delta^2$ since
$|2\eta_r-1|=|2\eta_l-1|=1$. By \eqref{eq:latticepars} its imaginary part is
$-\theta(\Lambda(r)+\Lambda(l))$, so adding $3i\theta$ cannot increase the modulus.
\end{proof}

\subsection{A Gaussian integral and its saddle points}\label{profiles}
\begin{lemma}\label{lem:gaussian}
Let $n,\tau>0$, $s=i\tau$ and $\omega\in\mathbb C$. In the coordinate
$w+s\omega/n$, let $\Gamma$ run from a ray in the fourth quadrant
to a vertical ray in the second. For $m\ge0$,
\begin{equation}\label{eq:boundaryGaussian}
 \frac1i\sqrt{\frac n{2\pi s}}\int_\Gamma
 \exp\!\left(\frac{nw^2}{2s}+(\omega-m)w\right)\dd w
 =e^{-s(\omega-m)^2/(2n)} .
\end{equation}
\end{lemma}
\begin{proof}
Let $u=w+s(\omega-m)/n$. The exponent becomes $nu^2/(2s)-s(\omega-m)^2/(2n)$.
The downward shift preserves the two end quadrants at infinity.
Deform to $u=i\sqrt s\,t$, $t\in\mathbb R$. On the joining circular arcs
$2\R u\,\I u\le-c|u|$ for some $c>0$, so only the normalized Gaussian integral remains.
\end{proof}

\subsubsection{Balancing the first two frequencies}
For a lift \eqref{eq:lift}, with $N$ as in \eqref{eq:halfarg}, let
\begin{equation}\label{eq:boundaryscale}
 n=n_b=\begin{cases}k&b=1,\\N&b\ge2,\end{cases}
 \qquad \tau=n\theta,\qquad s=i\tau .
\end{equation}
The height is still evaluated at $k$ as in \eqref{eq:latticepars}. Each mode $e^{ij\delta M}$
in \eqref{psiFourier} contributes a factor $e^{-ijN\delta}$
and rotates the argument of $F$ by $j\delta$.
Accordingly, for odd $j$ and $p\in\mathbb C\setminus\{0\}$ let
\begin{equation}\label{hh:eq}
 p_j=p e^{ij\delta},\qquad G_j(w)=w^2/2+p_j e^{-w},\qquad G_j'(w)=w-p_j e^{-w}.
\end{equation}
At a stationary point $w$, \eqref{hh:eq} gives $we^w=p_j$ and
$G_j(w)=w+w^2/2$. For $s\ne0$ we choose the saddles $W_\pm$ of $G_{\pm1}$
so that the leading exponentials $e^{nG_{\pm1}(W_\pm)/s\mp in\delta}$
agree. For $b=1$ these are two saddles of the same mode and
$e^{\pm in\pi}=(-1)^k$. Write $W_\pm=B-1\pm iA$.
Imposing $G_1(W_+)-G_{-1}(W_-)=2i\delta s$ gives
\begin{equation}\label{eq:bal}
 W_\pm e^{W_\pm}=p_{\pm1},\qquad AB=\delta s,\qquad
 \frac{W_+}{W_-}=e^{2i(\delta-A)} .
\end{equation}
We first solve \eqref{eq:bal} for real $s>0$ and $0<A<\delta$, then
continue to the imaginary axis. Solving for $B$ and normalizing $p$ gives
\begin{equation}\label{param}
 \xi=\delta-A,\quad B=1+A\cot\xi,\quad s=AB/\delta,\qquad
 f_b(s):=\frac p{se^s}=\frac{\delta e^{B-1-s}}{B\sin\xi}.
\end{equation}
Let $D_\pm=G_{\pm1}''(W_\pm)$. By \eqref{hh:eq} and \eqref{eq:bal},
\begin{align}
 \kappa=\delta/B,\qquad W_\pm/s&=\kappa(\cot\xi\pm i),\quad
 D_\pm=1+W_\pm=B\pm iA,\label{eq:saddlepars}\\
 G_{\pm1}(W_\pm)&=W_\pm+W_\pm^2/2=G_*\pm i\delta s,\qquad
 G_*=(B^2-A^2-1)/2 .\label{mid:stationary}
\end{align}
On $0<A<\delta$ the map $s(A)=AB/\delta$ increases from zero to infinity, since \eqref{param} gives
\begin{equation}\label{inverseDerivative}
 \delta s'(A)=B^2+A^2=D_+D_- .
\end{equation}

\subsubsection{Inverting the parametrization}\label{inverse}
Write $A=a+iy$, $x=\delta-a$ and $s(A)=\sigma+i\tau$.
For $0<a<\delta$, \eqref{param} gives
\begin{equation}\label{Are}
 \begin{aligned}
 D_0&=\cosh(2y)-\cos(2x),\\
 F_0(a,y)&=\delta D_0\sigma/a=D_0-2y\sinh(2y)+(a-y^2/a)\sin(2x).
 \end{aligned}
\end{equation}
Let $y_c>0$ solve $y_c(1+\tanh y_c)=1$.

\begin{lemma}\label{inverseLemma}
The inverse $A(s)$ in \eqref{param} is holomorphic for $\R s>0$ and continuous
for $\R s\ge0$, with $A(0)=0$ and $|A|\le\delta$.
For $s=i\tau$, $\tau>0$, we have $y>0$ and $a$ increases strictly
except on the initial segment $0\le\tau\le y_c^2/\delta$ for $b=2$, where $a=0$.
\end{lemma}
\begin{proof}
Fix $\sigma\ge0$ and take $\tau\ge0$ by conjugation. Let $a_\sigma$ be the
real solution of $s(a_\sigma)=\sigma$. By \eqref{Are}, for $y>0$,
\[
 \partial_y F_0=-2y\big(2\cosh(2y)+\sin(2x)/a\big)<0
\]
since $\sin(2x)\ge-2a$. Thus $F_0-\delta\sigma D_0/a$ decreases to $-\infty$
and has a positive root $y=y(a)$ exactly for $a_\sigma<a<\delta$.
On this graph $\sigma_y<0$. By the Cauchy--Riemann equations,
\[
 \frac{\dd\tau}{\dd a}=\tau_a-\tau_y\,\frac{\sigma_a}{\sigma_y}=-\frac{|s'(A)|^2}{\sigma_y}>0 .
\]
By \eqref{Are} and $\cosh(2y)-2y\sinh(2y)\le1-2y^2-2y^4$,
\begin{equation}\label{eq:invbound}
 y^2+y^4\le\sin^2 x+(a-y^2/a)\sin(2x)/2
 \le\delta x+y^2\mathbf1_{\{x>\pi/2\}} .
\end{equation}
By \eqref{eq:invbound}, $y^2\le\delta x$ since $\delta x>1$ if $x>\pi/2$.
Hence $|A|\le\delta$, and $\tau\to\infty$ as $A$ approaches the simple pole $\delta$.

For $\sigma>0$ the graph starts at $a_\sigma$ with $\tau=0$, giving the
holomorphic inverse by \eqref{inverseDerivative} and $\sigma_y<0$.
For $\sigma=0$ it starts at zero if $b\ne2$, since
$F_0(0+,y)<0$ for every $y>0$. For $b=2$, \eqref{param} and \eqref{Are} give
\[
 \delta s(iy)=i\phi(y),\qquad \phi(y)=y(1-y\tanh y),\qquad
 F_0(0,y)=2\cosh^2 y\,\phi'(y).
\]
Here $\phi'(y)=(1-y\tanh y)^2-y^2$ changes sign only at $y_c$.
Thus the graph starts at $iy_c$ and the segment from $0$ to $iy_c$
covers $0\le\delta \tau\le\phi(y_c)=y_c^2$ once.
Every cluster point as $s$ approaches the imaginary axis lies on the
corresponding boundary curve by \eqref{Are} and $F_0\ge0$.
Compactness and uniqueness give continuity.
\end{proof}

By \eqref{param}, $f_b(s)\ne0$ for $s\ne0$, and $f_b(0)=\delta/\sin\delta$ for $b\ge2$.
For $b=1$, $B=1-A\cot A=A^2/3+O(A^4)$ gives, as $s\to0$,
\begin{equation}\label{eq:atone}
 A=O(|s|^{1/3}),\qquad sf_1(s)=\frac{A}{\sin A}e^{B-1-s}
 =e^{-1}+O(|s|^{2/3}).
\end{equation}

For the next bounds recall \cite[4.22.1, 4.22.3]{DLMF}
\begin{equation}\label{eq:cotpf}
 1-x\cot x=2\sum_{j\ge1}\frac{x^2}{\pi^2j^2-x^2},
 \qquad
 \frac{\sin x}{x}=\prod_{j\ge1}\bigg(1-\frac{x^2}{\pi^2j^2}\bigg).
\end{equation}

\begin{lemma}\label{lem:strip}
For $\R s,\I s\ge0$ and $s\ne0$,
\begin{equation}\label{box}
 \begin{aligned}
 b=1&:\quad 0\le3\arg A\le\arg s,\qquad y<1,\qquad |A|^2\le\pi a,\\
 b=2&:\quad y<5\pi/24 .
 \end{aligned}
\end{equation}
\end{lemma}
\begin{proof}
For $b=1$ the terms of $B/A^2$ from \eqref{param} and \eqref{eq:cotpf} lie in the closed
first quadrant. Thus $\pi s=A^3(B/A^2)$ gives the angle bound by
continuity, so $y^2\le a^2/3$. By \eqref{Are},
\[
 2y\sinh(2y)-\cosh(2y)\le\sqrt{1+\pi^2}<2\sinh2-\cosh2 .
\]
Hence $y<1$. For $a\le\pi/2$ we have $y^2\le a^2/3\le ax$.
Otherwise $y^2(1+y^2)\le\pi x\le ax(1+ax)$ by \eqref{eq:invbound}. Thus $y^2\le ax$.

For $b=2$, differentiation of \eqref{Are} gives
\begin{equation}\label{eq:Fzero}
 \partial_a F_0=2(y^2-a^2)\frac{\operatorname{sinc}(2a)-\cos(2a)}a .
\end{equation}
Since $\sin t>t\cos t$ for $0<t<\pi$, the maximum occurs at $a=y$.
With $t=2y$, all nonconstant Taylor coefficients below are nonpositive, so
\[
 0\le F_0(y,y)=\cosh t-t\sinh t+\cos t
 \le 2-t^2-t^4/12-t^6/120 .
\]
The polynomial is negative at $5\pi/12$.
\end{proof}

\subsection{The zero equation in saddle point coordinates}
Take $n=n_b$, $\tau>0$ as in \eqref{eq:boundaryscale} and $\chi\in\mathbb C$.
To give the two saddles the factors $e^{\pm i\chi}$, use \eqref{param} and let
\begin{equation}\label{eq:selchi}
 \omega=\chi/A,\qquad \mathcal U=\frac{\chi+(n-N)A}{\kappa},\qquad
 kX=n f_b(s)e^{\mathcal U/n}=\frac{np}s e^{(\omega-N)s/n}.
\end{equation}
When $b\ge2$, the formulas for $\mathcal U$ and $X$ extend to $\tau=0$.
For each odd $j$ choose a contour $\Gamma_j$ as in Lemma~\ref{lem:gaussian}.
Factor out $e^{nG_*/s}$ from \eqref{mid:stationary} by writing
\begin{equation}\label{hh:int}
 I_j=\frac1i\sqrt{\frac{n}{2\pi s}}
 \int_{\Gamma_j}\exp\bigg(\frac n s(G_j(w)-G_*)
            +\omega(w-B+1)-ij\delta n\bigg)\dd w.
\end{equation}
With $\gamma_j$ from \eqref{eq:Gtheta} let $\mathcal J(\chi)=\sum_j\gamma_j I_j$, with one representative
per odd residue modulo $2b$. Take $1$ for $b=1$ and include $\pm1$ otherwise.

\begin{lemma}\label{lem:integral}
The Fourier modes and their sum satisfy
\begin{gather}
 e^{nG_*/s+(B-1)\omega+s\omega^2/(2n)+ij\delta n} I_j
 = F\!\left(\frac{np_j}s e^{s(\omega-1/2)/n},e^{-s/n}\right),\label{hh:factor}\\
 \frac{e^{s\binom k2/n}H_k(kX,q)}{(k-1)!\,\widehat\psi_1}
 =e^{nG_*/s+(B-1)\omega+s\omega^2/(2n)+i(n-N)\delta}\mathcal J(\chi).\label{mid:sum}
\end{gather}
\end{lemma}
\begin{proof}
In \eqref{hh:int} expand $\exp(np_j e^{-w}/s)$. Boundedness of $e^{-w}$
on $\Gamma_j$ and exponential decay allow termwise integration.
By \eqref{eq:boundaryGaussian} the $m$th term acquires the factor
$e^{-s(\omega-m)^2/(2n)}$, giving \eqref{hh:factor} by \eqref{Fdef}.
Its first argument is $kXe^{(k-1)s/n+ij\delta}$ by \eqref{eq:selchi}.
Multiply by $\widehat\psi_j e^{-ijN\delta}$ and sum using \eqref{psiFourier}
and \eqref{normalized}. This gives \eqref{mid:sum} since
$e^{ij(n-N)\delta}=e^{i(n-N)\delta}$ for our representatives.
\end{proof}
By \eqref{eq:selchi}, $\partial_\chi X=X/(n\kappa)\ne0$, so the change of variable preserves multiplicity.

\subsection{Comparison of the two approximations}\label{sec:comparison}
We compare $1+v_{\rm L}$ in \eqref{lambert} with $f_b(s)$ in \eqref{param} by separating the pole of $\cot\xi$ at zero.
Take $\R s\ge0$, excluding $s=0$ for $b=1$ and using the limits in
\eqref{eq:saddlepars} at $s=0$ for $b\ge2$. Retain \eqref{eq:liftvars} and let
\begin{equation}\label{eq:earlyRed}
 z=A/\delta,\quad
 U=\xi^2,\quad H=H(U)=1-\xi\cot\xi,\quad w=zH,\quad g=1-zw .
\end{equation}
For the functions of $U$ and $w$ below let
\begin{equation}\label{eq:enc}
 Q(U)=1/\operatorname{sinc}(\sqrt U),\qquad E(w)=e^{-w}/(1-w).
\end{equation}
By \eqref{param} and \eqref{eq:earlyRed}, $B\xi/\delta=1-w$ and $s=zB$, so
\begin{align}
 \xi&=\rho g,\qquad z=\frac{1-\eta}{1-\eta w},\qquad
 B=C-w,\qquad \kappa=\frac{\rho}{1-\eta w},\label{redprof}\\
 f_b&=Q(U)E(w),\qquad
 W_\pm/s=1+\frac{\pm i\rho-\eta H}{1-\eta w} .\label{redu}
\end{align}
By \eqref{eq:cotpf},
\begin{equation}\label{eq:profileJ}
 J_*(x)=2\sum_{j\ge1}\frac1{\pi^2j^2-x},\qquad H=U J_*(U).
\end{equation}
\begin{lemma}\label{profileS}
If $d^2\le1/14$, then $|\xi|^2<1/12$ and
\begin{equation}\label{shortV}
 |H|<3d^2/8,\quad |\rho/\kappa-1|=|\eta w|<d^2/5,\quad |W_\pm/s-1\mp i\rho|<|\eta|d^2/2 .
\end{equation}
\end{lemma}
\begin{proof}
On $s+[0,\infty)$, $|\rho|\le d$ and $\xi\to0$ at infinity. If $|\xi|^2=1/12$, then \eqref{redprof}, \eqref{eq:profileJ} and $|z|\le1$ from Lemma~\ref{inverseLemma} give
\[
 |\xi|\le d(1+|H|)\le d(1+J_*(1/12)/12)<1/\sqrt{12},
\]
a contradiction. Thus $|\xi|^2<1/12$ and the same bound gives
$|H|\le|\xi|^2J_*(1/12)<3d^2/8$.
Since $2|\eta(1-\eta)|\le1$, \eqref{redprof} gives
$|\eta w|\le |H|/(2-2|H|)<d^2/5$.
Now use \eqref{redu} and $(1+d)(3/8)/(1-d^2/5)<1/2$.
\end{proof}

Subtract the quadratic term in \eqref{eq:halfparam} and \eqref{thetaexact} from both approximations.
\begin{equation}\label{Vb}
 v_{\rm L}-\frac{\rho^2}6=\frac{\Theta-\eta/2}k\quad(s=ik\theta),
 \qquad V_b(s)=f_b(s)-1-\frac{\rho^2}6 .
\end{equation}
In the saddle point formula \eqref{eq:selchi} the scale is $s=in_b\theta$.

\begin{lemma}\label{lem:quartic}
As $d\to0$,
\begin{equation}\label{KBparam}
 \mathcal T:=\frac{V_b}{\rho^4}
 =\frac{g^4(f_b-1)-Ug^2/6}{U^2}=\frac7{360}-\frac{z^2}{18}+O(U).
\end{equation}
For fixed $b$, $\xi$ and $\mathcal T$ are analytic at infinity.
\end{lemma}
\begin{proof}
Differentiating \eqref{eq:earlyRed} and \eqref{eq:enc} gives
\begin{equation}\label{eq:Hseries}
 2UH'=U-H+H^2,\qquad 2UQ'=HQ,\qquad (1-w)E'=wE .
\end{equation}
Starting with $H(0)=0$ and $Q(0)=E(0)=1$, these recursions give nonnegative
Taylor coefficients and, in particular,
\[
 H=U/3+O(U^2),\quad Q=1+U/6+7U^2/360+O(U^3),\quad E=1+w^2/2+O(w^3).
\]
Use $\xi=\rho g$ and $g=1-z^2H$ from \eqref{redprof} and \eqref{eq:earlyRed} in \eqref{redu}.
The coefficient of $U^2$ in $g^4(f_b-1)-Ug^2/6$ is
$7/360+z^2/18-z^2/9$. Since $|z|\le1$, this gives \eqref{KBparam}.
The simple pole of $s(A)$ at $\delta$ in \eqref{param} gives analyticity at infinity.
\end{proof}

\subsection{Geometry of the saddle points}\label{sec:axistwo}
Let $b\ge2$, $s=i\tau$, $\tau>0$, and write $A=a+iy$, $B=X_0+iY_0$.
By Lemma~\ref{inverseLemma}, $y>0$. With $z=A/\delta$ from \eqref{eq:earlyRed}, let $t=a/y$ and, for $a>0$,
\begin{equation}\label{mid:coords}
 x=\delta-a,\quad u=a/\delta,\quad v=1-u,\quad
 m=\frac{y}{\delta\sqrt{uv}} .
\end{equation}
For a complex variable $w$ define
\begin{equation}\label{mid:CJL}
 J(w)=\frac{\sinh^2\sqrt w}{w}
 =\sum_{j\ge0}\frac{2^{2j+1}w^j}{(2j+2)!},\qquad
 L(w)=\frac{J(w)-1}w+2J'(w).
\end{equation}

\begin{lemma}\label{lem:coords}
We have
\begin{gather}
 B=X_0(1+it),\quad D_\pm=X_0\mp y+it(X_0\pm y),\quad \delta\tau=X_0(a^2+y^2)/y,\label{hh:geo}\\
 H_*=\I G_*=t(X_0^2-y^2),\qquad
 P=|p|=|W_\pm|\exp(\R W_\pm).\label{hh:height}
\end{gather}
For $a>0$, $t=\sqrt{u/v}/m$, $\tau=X_0t(u+vm^2)$ and
\begin{align}
 m^2\big(u+v \operatorname{sinc}(2x)+uy^2L(y^2)\big)&=v J(-x^2)+u \operatorname{sinc}(2x), \label{hh:m}\\
 2X_0&=1+\frac{(u+vm^2) \operatorname{sinc}(2x)}{vJ(-x^2)+u m^2 J(y^2)} .
 \label{hh:X}
\end{align}
\end{lemma}
\begin{proof}
Use \eqref{eq:bal} and \eqref{eq:saddlepars} for \eqref{hh:geo},
then \eqref{mid:stationary} and \eqref{hh:eq} for \eqref{hh:height}.
For \eqref{hh:m} and \eqref{hh:X} use \eqref{mid:CJL} and substitute $y^2=\delta^2uvm^2$ in
$F_0(a,y)=0$ and $2aX_0=a+|A|^2\sin(2x)/D_0$ from \eqref{Are} and \eqref{param}.
\end{proof}

\begin{lemma}\label{lem:geom}
For $a>0$ both $D_\pm$ lie in the first quadrant and
\begin{gather}
 m^2-1\le\frac{(1-4u)_+}{v}(\tan x/x-1),\qquad y^2\le a\tan x,\label{eq:geomtan}\\
 X_0-y=\frac{y(\sin(2x)+2a\cos(2x))}
 {a(e^{2y}-\cos(2x))+y\sin(2x)}>0,\label{eq:quadrant}\\
 X_0\ge\max\{y,1-y\tanh y\}\ge y_c>2/\pi .\label{eq:Bmin}
 \shortintertext{For $b\ge3$,}
 m^2\le5/3,\qquad |1-z|^2\le\min\{1,\tfrac65(1-|z|^2)\}.\label{eq:ordX}
\end{gather}
\end{lemma}
\begin{proof}
By \eqref{mid:CJL}, $\sin x\ge x\cos x$ and Cauchy--Schwarz for $\cos(tx)$ on $0\le t\le1$,
\[
 0\le D:=J(-x^2)-\operatorname{sinc}(2x)\le(1-\operatorname{sinc}(2x))/2\le x^2/3 .
\]
For $m^2\ge1$, subtract $u+v\operatorname{sinc}(2x)$ in \eqref{hh:m} and use
$L(y^2)\ge1$ and $y^2\ge ux^2/v$ by \eqref{mid:CJL} and \eqref{mid:coords}. Thus
\[
 (m^2-1)\operatorname{sinc}(2x)\le vD-u(1-\operatorname{sinc}(2x))-u^2x^2/v\le (1-4u)D/v .
\]
Since $D/\operatorname{sinc}(2x)=\tan x/x-1$, this gives \eqref{eq:geomtan}.
By \eqref{eq:bal} and \eqref{eq:saddlepars}, taking imaginary parts of $D_--1=e^{-2i\xi}(D_+-1)$ gives
\eqref{eq:quadrant} by $2a\le\pi-2x$ and $\sin t>t\cos t$ for $0<t<\pi$.
Thus by \eqref{hh:geo}, $Y_0-a=t(X_0-y)>0$. By \eqref{param} and \eqref{eq:geomtan},
\[
 X_0-1+y\tanh y=2(a\tan x-y\tanh y)\cos^2x/D_0\ge0.
\]
The functions $y$ and $1-y\tanh y$ cross at $y_c$, where
$(2y_c-1)e^{2y_c}=1$. This gives \eqref{eq:Bmin}.

For $b\ge3$ convexity of the tangent gives
\begin{equation}\label{eq:tanbound}
 \tan x/x-1=\int_0^1\tan^2(tx)\dd t\le v^2(\tan\delta/\delta-1)\le 2v^2/3 .
\end{equation}
Thus \eqref{eq:geomtan} gives $m^2\le5/3$ and
$|z|^2-u=uv(m^2-1)\le\tfrac23uv^2(1-4u)_+\le\min(u,v^2/24)$.
Since $|1-z|^2=v+(|z|^2-u)$, this proves \eqref{eq:ordX}.
\end{proof}

\subsubsection{The critical point for \texorpdfstring{$b=2$}{b=2}}\label{sec:order2geo}
Here $\delta=\pi/2$. In this subsubsection $u,v$ denote
the components of $D_+$ in \eqref{eq:saddlepars}. Let
\begin{equation}\label{eq:cuspvars}
 D_+=u+iv,\quad \tau_c=y_c^2/\delta,\quad
 S=\operatorname{sinc}(2a),\quad L_a(y)=y+2F_0(a,y)/15 .
\end{equation}
Use $\sin(2x)/a=2S$ from \eqref{eq:cuspvars} in \eqref{Are} also at $a=0$. Since $(2y_c-1)e^{2y_c}=1$,
\begin{equation}\label{mid:critical}
 2/\pi<y_c<16/25,\qquad \tau_c<21/80 .
\end{equation}

\begin{lemma}\label{lem:criticalbounds}
For $\tau\ge\tau_c$ and $a\le13/32$,
\begin{gather}
 F_0(a,y)=0,\qquad u=\frac{2y(S-\cos(2a))}{e^{2y}+\cos(2a)+2yS},\label{eq:cuspimplicit}\\
 y_c\le y<13/20,\qquad |y-L_a^{\circ2}(16/25)|<1/40000,\label{eq:yiter}\\
 13a^2/45\le u\le8a^2/27 .\label{eq:uratio}
\end{gather}
\end{lemma}
\begin{proof}
Use \eqref{eq:cuspvars}, \eqref{Are} and \eqref{eq:quadrant} for \eqref{eq:cuspimplicit},
taking limits at $\tau_c$. On $I=[2/\pi,13/20]$, $F_0$ increases in $a$
by \eqref{eq:Fzero} and decreases in $y$, with
\[
 |L_a'(y)|=\big|1-\tfrac8{15}y(\cosh(2y)+S)\big|<1/20 .
\]
Since $F_0(0,y_c)=0>F_0(13/32,13/20)$, the root lies in $[y_c,13/20)$.
Now $L_a(16/25)\in I$ and $20^{-2}|y-16/25|<1/40000$ give \eqref{eq:yiter}.

Let $r=a^2$. On $I$, $55/12<1+(1+e^{2y})/(2y)<23/5$, with minimum
at $y_c$. Cancel $2y$ in \eqref{eq:cuspimplicit} and use the alternating
series for $S$ and $\cos(2a)$ to get
\[
 \frac{r(4/3-8r/15)}{23/5-2r}\le u\le
 \frac{r(4/3-13r/25)}{55/12-9r/4}.
\]
Here the upper numerator uses $8/15-8r/105\ge13/25$.
This gives \eqref{eq:uratio} for $r\le(13/32)^2$.
\end{proof}

\begin{lemma}\label{lem:criticalgeom}
For $0\le\tau\le\tau_c$,
\begin{equation}\label{eq:pre2}
 a=0,\quad 0\le y\le y_c,\quad D_+=1-y-y\tanh y,\quad
 D_-=D_++2y,\quad\delta\tau=y(y+D_+).
\end{equation}
For $\tau_c\le\tau\le2/5$,
\begin{gather}
 a<13/32,\qquad y_c\le y<13/20,\qquad v=(2+u/y)a<27/32,\label{eq:y2post}\\
 D_-=2y+u+iau/y,\qquad \delta\tau=(1+u/y)(a^2+y^2),\label{eq:u2post}\\
 v^2/15\le u\le 3v^2/40.\label{eq:v2post}
\end{gather}
Moreover,
\begin{equation}\label{eq:twoX}
 \R B\ge y_c\quad(\tau\ge0),\qquad |B|\le1\quad(0\le\tau\le2/5),\qquad
 a>2/5\quad(\tau\ge2/5).
\end{equation}
\end{lemma}
\begin{proof}
For $A=iy$, \eqref{param} gives \eqref{eq:pre2} and $y_c\le B\le1$.
For $a>0$, by \eqref{hh:geo} and \eqref{eq:cuspvars}, $B=(y+u)(1+ia/y)$ gives the identities in
\eqref{eq:y2post}--\eqref{eq:u2post}, with $\R B\ge y_c$ by \eqref{eq:Bmin}.
To locate the endpoint $\tau=2/5$, use \eqref{eq:yiter} and \eqref{eq:uratio} to obtain
\[
 \begin{aligned}
 a=2/5&:\quad \delta\tau\le(1+16\pi/675)((2/5)^2+(13/20)^2)<\pi/5,\\
 a=13/32&:\quad \delta\tau\ge(1+4a^2/9)(a^2+(3243/5000)^2)>\pi/5 .
 \end{aligned}
\]
The second line uses $F_0(13/32,3243/5000)>0$. Thus
Lemma~\ref{inverseLemma} gives the bounds on $a$.
For $0<a\le13/32$, \eqref{eq:uratio} and $2\le v/a\le2+4\pi a^2/27$
give the bounds on $u,v$. Finally,
$|B|=(y+u)\sqrt{1+(a/y)^2}<(5/7)\sqrt{1+(13\pi/64)^2}<6/7$.
\end{proof}

\subsection{Polynomial estimates}\label{scalarrules}
On $[l,r]$, $l<r$, write $f=(p,e)$ if the polynomial $p$ satisfies $|f-p|\le e$.
Identify $p$ with $(p,0)$. For $X=(2x-l-r)/(r-l)$ and the Chebyshev
polynomials $T_j(\cos t)=\cos(jt)$ let
\begin{equation}\label{eq:norms}
 p(x)=\sum_jp_jT_j(X),\qquad |p|_1=\sum_j|p_j|,\qquad \|f\|=|p|_1+e .
\end{equation}
The identity $2T_iT_j=T_{i+j}+T_{|i-j|}$ gives $|pq|_1\le|p|_1|q|_1$.
For integers $0\le j\le M$ let
\begin{equation}\label{bstar}
 p_j^*=[Y^j](1+Y)^M p\left(\frac{l+rY}{1+Y}\right),\qquad M\ge\deg p .
\end{equation}

\begin{lemma}\label{lem:poly}
For a vector $f=(p,e)$ with componentwise errors, a common $M$ in \eqref{bstar} and jointly convex $\Phi$,
\begin{equation}\label{eq:ratioBern}
 \Phi(f)\le\max_{0\le j\le M}\ \sup_{|a|\le e}
 \Phi\left(p_j^*/\tbinom Mj+a\right).
\end{equation}
In particular, for scalar real $f$,
\begin{equation}\label{eq:earlyNorm}
 f^-\le f\le f^+,\qquad f^+=\max_j p_j^*/\tbinom Mj+e,\qquad f^-=-(-f)^+ .
\end{equation}
\end{lemma}
\begin{proof}
With $t=(x-l)/(r-l)$, apply Jensen's inequality to
$p_j^*/\binom Mj+f(x)-p(x)$ with weights $\binom Mj t^j(1-t)^{M-j}$.
Their weighted mean is $f(x)$ by \eqref{bstar}.
\end{proof}

Use Chebyshev truncation $\Pi$ at degree $d_0=8$ and $M=2d_0$ unless specified.
Add errors in sums. For $f=(p,e)$ and $g=(q,h)$, since $fg-pq=(f-p)g+p(g-q)$, use
\begin{equation}\label{hh:pmul}
 (p,e)(q,h)=
 \big(\Pi(pq),\,|(1-\Pi)(pq)|_1+e(|q|_1+h)+h|p|_1\big),
\end{equation}
where any bound on $|g|$ can replace $|q|_1+h$.
Use left-to-right products, squaring for integer powers and Horner's rule.
Work with real and imaginary parts and rationalize denominators unless
complex coefficients are specified. In the latter case use
\eqref{hh:pmul} and $|f|^\pm=\sqrt{\max(0,(p\bar p)^\pm)}\pm e$
with $M=4d_0$ for $p\bar p$ in \eqref{eq:earlyNorm}.

\begin{lemma}\label{lem:residual}
Let $f=(p,e)$, $g=(s,h)$. For polynomials $q,v$, assume $|g|\ge c>0$
for division and $f^-,v^->0$ in \eqref{eq:earlyNorm} for the square root. Then
\begin{equation}\label{hh:recip}
 f/g=\bigg(q,\frac{|p-sq|_1+e+h|q|_1}{c}\bigg),\qquad
 \sqrt f=\bigg(v,\frac{|p-v^2|_1+e}{\sqrt{f^-}+v^-}\bigg).
\end{equation}
\end{lemma}
\begin{proof}
Divide $f-gq=(p-sq)+(f-p)-(g-s)q$ by $g$ and
$f-v^2=(p-v^2)+(f-p)$ by $\sqrt f+v$.
\end{proof}

In \eqref{hh:recip} take $c=g^-$ or $|g|^-$ when positive. Obtain $q,v$ by
interpolating $p/s,\sqrt p$ at $X_j=\cos(j\pi/d_0)$, $0\le j\le d_0$.
Use the coefficients retained after rounding in every residual.
Compute $p\bar p$, $p-sq$ and $p-v^2$ without truncation.

For a positive root $u$ of $\mathcal P(u;X)=0$, let $p_*$ interpolate the
fourth Newton iterate from $1$ at the same nodes. If $p_*>0$ and
$\partial_u\mathcal P\ge c>0$ on the positive axis, the mean value theorem
and \eqref{eq:norms} give
\begin{equation}\label{eq:trial}
 |u-p_*|\le\|\mathcal P(p_*;X)\|/c .
\end{equation}
Use the Taylor polynomial for iteration and the full function in \eqref{eq:trial}.
For an increasing convex polynomial negative at zero, a Newton step
from any positive point is at least the positive root.

In $\pi=16\arctan(1/5)-4\arctan(1/239)$ truncate at degree $23$
with error at most $16/(25\cdot5^{25})$ by alternation.
For $\cos x$ and $\operatorname{sinc}x$ take ten terms in $x^2$
with errors $\|x\|^{20}/20!$ and $\|x\|^{20}/21!$ by Taylor's formula
and integration. Use $\sin x=x\operatorname{sinc}x$.
For $e^x$ use degree $22$ with error $e^{\|x\|}\|x\|^{23}/23!$.
For hyperbolic functions take ten terms in $y^2$. By the term ratios
the tail is at most twice the absolute first omitted term at $\|y^2\|$.

\subsection{Bounds for the correction terms}\label{mainE}
Expand $\mathcal T=\sum_{j,\ell\ge0}c_{j\ell}U^jz^\ell$ in \eqref{KBparam}.
For $h\ge0$ a coefficientwise majorant of $U^2\mathcal T$ at $|z|\le h$ is
\begin{equation}\label{eq:majorant}
 \mathcal M=(1+h^2H)^4\big(Q(U)E(hH)-1\big)+\frac U6(1+h^2H)^2 .
\end{equation}
Indeed, by \eqref{eq:enc}, \eqref{redu} and \eqref{eq:Hseries}, $H,Q,E$ have nonnegative
Taylor coefficients. Hence $\sum_\ell |c_{j\ell}|h^\ell\le[U^{j+2}]\mathcal M$.
Also $\ell\le j+6$ for every nonzero term, since each $z$ in $w=zH$
costs one power of $U$ and $(1-zw)^4$ contributes at most four more $z$'s.

\begin{lemma}\label{allfour}
For $b\ge2$ and $\R s\ge0$,
\begin{equation}\label{eq:vtails}
 |V_b(s)|\le d^4/25 .
\end{equation}
\end{lemma}
\begin{proof}
By \eqref{KBparam} and regularity at infinity, the maximum principle
and conjugation reduce the proof to $s=i\tau$, $\tau>0$.
In \eqref{eq:earlyRed} write $z=u+i\beta$, $v=1-u$, so $U=\delta^2(1-z)^2$.
Let $t=\delta^2$, $h=5/12$ and $R=29/10$. We have
\begin{equation}\label{eq:majorregion}
 |z|^2\le u+h^2(1-4u)_+,\qquad |U|\le R,\qquad |z^2U|\le h^2R .
\end{equation}
Indeed \eqref{eq:geomtan} gives $|z|^2\le u$ for $u\ge1/4$.
For $u\le1/4$ use $\beta\le h$ if $b=2$ by \eqref{box},
and $\beta^2-uv\le\tfrac23uv^2(1-4u)$ otherwise by \eqref{eq:geomtan}
and \eqref{eq:tanbound}. Thus $|U|\le t(1+h^2)<R$.
For $b=2$ use $|z(1-z)|^2\le(uv-h^2)^2+h^2\le h^2(1+h^2)$.
For $b\ge3$ use $t\le\pi^2/9$ and
$|z(1-z)|^2\le\tfrac65 |z|^2(1-|z|^2)\le3/10$ by \eqref{eq:ordX}.

Let $P$ retain $j\le4$ in $\mathcal T$, and let $\mathcal M_{11}$ be
the Taylor polynomial of \eqref{eq:majorant} through degree $11$.
Since $|z|\le1$ and $\ell\le j+6\le2j-2$ for $j\ge10$,
\[
 \frac{|\mathcal T-P|}{|U|}
 \le\sum_{j=5}^9 R^{j-1}\sum_\ell |c_{j\ell}|h^{\min(\ell,2j-2)}
 +\frac{(\mathcal M-\mathcal M_{11})(R)}{R^3}<\frac1{500}.
\]
Here we used \eqref{eq:majorregion} to bound $|z|\sqrt{|U|}\le h\sqrt R$ for the first $\min(\ell,2j-2)$ powers of $z$.
By \eqref{eq:Hseries} the finite sum is below $1/1000$ and
$\mathcal M_{11}(R)>771/250$. For $\mathcal M(R)<777/250$,
truncate $\operatorname{sinc}(\sqrt R)$ and $\cos\sqrt R$ through index
five from below to bound $Q(R)$ and $H(R)=1-Q(R)\cos\sqrt R$ from above.
Use that $E$ increases on $[0,1)$ and truncate $e^{-x}$ at degree six
at this upper bound for $x=hH(R)<1$.

With $U=t(1-z)^2$, the sum $|P|+|U|/500$ is subharmonic in $z$.
To bound it by $1/25$, write $r=|z|^2$ and test the boundary in \eqref{eq:majorregion}
\[
 u=0,\quad 0\le r\le h^2,\qquad\text{or}\qquad
 r=u+h^2(1-4u)_+,\quad u\in[0,1/4]\ \text{or}\ [1/4,1].
\]
On each interval $p=(1/25-t(1-2u+r)/500)^2-|P|^2$ has degree at most
$18$ in the interval variable, since $\deg_z P\le18$, $z\bar z=r$ and
$z^2=2uz-r$. Take $M=18$ in \eqref{bstar}. By \eqref{eq:earlyNorm}
it suffices to check $p_j^*/\binom{18}j>0$ for $0\le t\le5/2$.
For positive terms use the tangent at $2$ and for negative terms
the chord on $[0,5/2]$. For $m\ge1$,
\[
 2^{m-1}(mt-2m+2)\le t^m\le(5/2)^{m-1}t .
\]
The resulting affine lower bounds all exceed $1/40000$ at $0$ and $5/2$.
\end{proof}

\begin{lemma}\label{lem:phase}
For $\R s\ge0$, excluding $s=0$ for $b=1$,
\begin{align}
 s f_b'(s)/f_b(s)&=B-1-s &&(D_+D_-\ne0),\label{eq:largev}\\
 \R f_b(s)&\ge0 &&(\R s=0).\label{posfb}
\end{align}
\end{lemma}
\begin{proof}
Differentiate \eqref{param} using \eqref{inverseDerivative}.
For $b\ge2$, \eqref{Vb} and \eqref{eq:vtails} give
$|f_b-1|\le\delta^2/6+\delta^4/25<1$.
For $b=1$ take $\log f_1$ real on the positive axis. By
\eqref{eq:largev} and \eqref{box},
\[
 \frac{\dd}{\dd\tau}\I\log f_1(i\tau)=\pi\R(1/A)-1\ge0\qquad(\tau>0).
\]
The endpoint values are $-\pi/2$ and $0$ by the limits of $sf_1$ at zero
and $f_1$ at infinity in \eqref{eq:atone} and \eqref{Vb}--\eqref{KBparam},
continued along quarter-circles. Conjugation gives the other half-axis.
\end{proof}

\subsection{A logarithmic estimate near \texorpdfstring{$q=1$}{q=1}}\label{sec:tree}
In \eqref{hh:factor} we need $\log F$ as $\tau\to0$.
Let $D=x\partial_x$ and let $T$ be the power series determined below.
For $|P|<1/e$ define
\begin{equation}\label{eq:treeDef}
 T(x)=xe^{T(x)},\qquad U=-T(-P),\qquad Ue^U=P,\qquad g(U)=U+U^2/2 .
\end{equation}
Iteration from zero in \eqref{eq:treeDef} gives nonnegative coefficients and the first bound below. Differentiation gives the second identity.
\begin{equation}\label{eq:treeT}
 T(x)\le r\quad(0\le x\le re^{-r},\ 0<r\le1),\qquad
 DT(x)=\frac{T(x)}{1-T(x)}\quad(0\le x<1/e).
\end{equation}
Continue $\log F$ from zero at $P=0$.

\begin{lemma}\label{lem:tree}
Let $N>0$ be arbitrary, $s=i\tau$, $\tau>0$, and $\lambda\in\mathbb C$.
If $|P|e^{(\R\lambda)_+/N}\le X_*<1/e$
and $c=1/(2-2T(X_*))$, then
\begin{align}
 \log F\bigg(\frac{NP}s e^{(\lambda-s/2)/N},e^{-s/N}\bigg)
 &=\frac N s g(U)+\frac{\lambda U}s-\frac12\log(1+U)+\mathcal R ,
 \label{eq:treeHeat}\\
 N|\mathcal R|&\le
 \frac{DT(X_*)}{2\tau}
 \left(|\lambda-cs|^2+\frac{c(2c-1)}3\tau^2\right).
 \label{eq:treeErr}
\end{align}
\end{lemma}
\begin{proof}
For $h>0$ expand at $x=0$. By \eqref{diffeqs},
\begin{align}
 G(x,h)&=-sh\log F\bigg(-\frac{x}{sh}e^{(\lambda-s/2)h},e^{-sh}\bigg),\label{eq:momlog}\\
 DG&=x\exp\bigg((\lambda-s/2)h+\int_0^1 DG(xe^{-sth},h)\dd t\bigg),\label{eq:treeRec}
\end{align}
where the integral is $(G(x,h)-G(xe^{-sh},h))/(sh)$.
For $n\ge1$, \eqref{eq:treeRec} expresses $[x^n]G$ as a positive weighted integral of $e^{zh}$,
$z=n\lambda-as$ with $a\ge0$. Indeed, the initial factor gives
$a=1/2$, the substitution in degree $j$ adds $jt$, and products add exponents.
At $h=0$ comparison of \eqref{eq:treeRec} with \eqref{eq:treeDef} gives $DG=T$ and $G=T-T^2/2$.
Since $|P|^ne^{(\R z)_+/N}\le X_*^n$, the series at $(-P,1/N)$
converges absolutely by comparison with $G(X_*,0)$.
Exponentiating $-NG/s$ recovers $F$ by \eqref{eq:momlog} and the identity theorem.

Let $r=DT$. Then $D=r(1+r)^2\partial_r$ by \eqref{eq:treeT}.
Differentiate $\log(DG/x)$ in \eqref{eq:treeRec} twice at $h=0$,
using $\partial_h-stD$ under the integral and $1/T-1=1/r$. This gives
\[
 \frac{DG_h}r=\lambda-\frac{1+r}2s,\qquad
 \frac{DG_{hh}}r=\bigg(\frac{DG_h}T\bigg)^2-sD^2G_h+\frac{s^2}3D^2T .
\]
Substitution gives $\partial_rG_{hh}=(\lambda-s/2-rs)^2+s^2(r/3+r^2/4)$.
Integrating from $r=0$ yields
\begin{equation}\label{eq:treeMom}
 G_h=\lambda T+\tfrac s2\log(1-T),\qquad
 G_{hh}=r\left(\left(\lambda-\tfrac{1+r}2s\right)^2+\tfrac{r(1+r)}6s^2\right).
\end{equation}

By \eqref{eq:momlog} and \eqref{eq:treeMom}, the terms through first order in $h$,
evaluated at $(-P,1/N)$ and multiplied by $-N/s$, give the main terms in \eqref{eq:treeHeat}.
For the remainder sum
\[
 2N^2|e^{z/N}-1-z/N|\le
 \big(2n^2(\R\lambda)^2-\R(z^2)\big)e^{(\R z)_+/N}
\]
with the same weights. By $D^2G(x,0)=DT$ we get
$2N\tau|\mathcal R|\le 2(\R\lambda)^2DT(X_*)-\R G_{hh}(X_*,0)$.
Use \eqref{eq:treeMom} with $r=DT(X_*)=2c-1$.
\end{proof}

\subsection{Centers of the saddle point disks}\label{sec:centers}
Return to $N=k-1/2$ and $s=in\theta$ in \eqref{eq:halfarg} and \eqref{eq:boundaryscale} with $\tau\ge0$, taking $\tau>0$ for $b=1$,
$\tau\ge2/5$ for $b=2$ and $k\ge6$ for $b\ge2$. With $D_\pm,\kappa$ from \eqref{eq:saddlepars} let
\begin{equation}\label{eq:phasecenter}
 \chi_0=\frac{\log D_+-\log D_-}{4i}-(n-N)\pi,\qquad
 \mathcal U_0=\frac{\chi_0+(n-N)A}{\kappa},\qquad
 \epsilon_b=\begin{cases}1/(4k)&b=1,\\1/k&b\ge2.\end{cases}
\end{equation}
For $Z\notin(-\infty,-1]$ let
\begin{equation}\label{eq:atanI}
 \mathcal I(Z)=\frac12\int_0^1\frac{\dd t}{1+Zt^2}
 =\frac1{2+Z}\int_0^1\frac{\dd t}{1-(1-2t^2)Z/(2+Z)} .
\end{equation}
For $\tau>0$, $AB=i\delta\tau$ by \eqref{eq:bal} and $A,B$ lie in the first quadrant. Thus $[D_-,D_+]$ avoids
the negative real axis and integration of $\dd z/z$ in \eqref{eq:phasecenter} gives
\begin{equation}\label{eq:scaledChi}
 \chi_0+(n-N)\pi=\frac AB\mathcal I((A/B)^2).
\end{equation}
If $c=|Z/(2+Z)|^+<1$ in the convention of \eqref{eq:earlyNorm},
use twelve geometric terms in the second integrand of \eqref{eq:atanI}
with error at most $c^{12}/(1-c)$.

\begin{lemma}\label{lem:heights}
For $v=1-\R A/\delta$,
\begin{equation}\label{eq:commonv}
 \Lambda\ge R_k\quad\Longrightarrow\quad d^2\ge7/100
 \quad\Longrightarrow\quad b\le11,\quad \delta^2v>1/16 .
\end{equation}
\end{lemma}
\begin{proof}
By \eqref{eq:latticepars}, \eqref{eq:liftvars} and $n\le k$,
$\delta^2\ge d^2\ge\Lambda/k$. Thus $\Lambda\ge R_k$ implies
$d^2\ge7/100$ by \eqref{eq:heightcut}, and the latter gives $b\le11$.
If $\delta^2v\le1/16$, then $x=\delta v\le1/4$. By \eqref{box} for $b=1$
and \eqref{eq:geomtan} otherwise,
$|1-z|^2\le v\tan x/x\le33v/32$. By \eqref{eq:earlyRed}, $|\xi|^2<1$ and
$2|zw|\le|\xi|^2$ by \eqref{eq:profileJ}. By \eqref{redprof},
\[
 1\le |1-zw|^2+|\xi|^2=(1+d^{-2})|\xi|^2
 \le (1+100/7)\frac{33}{32\cdot16}<1 .
\]
\end{proof}

\begin{lemma}\label{lem:shortcenter}
For $k>50$ and $7/2\le\Lambda\le R_k$,
\begin{gather}
 \Lambda/k\le d^2\le(k/n)^2\Lambda/k<1/14,\label{eq:smallscale}\\
 |\mathcal U_0-(k-n)+\eta/2|<d^2/2,\qquad
 |\mathcal U_0|<(1+d^2)/2 .\label{shortshift}
\end{gather}
If also $k\ge100$ and $\Lambda\ge\Lambda_0$, then
\begin{equation}\label{eq:smallUbound}
 |\chi-\chi_0|\le4/k\quad\Longrightarrow\quad
 |\mathcal U-\mathcal U_0|<1/5,\qquad |\mathcal U|<3/4 .
\end{equation}
\end{lemma}
\begin{proof}
The scale bound \eqref{eq:smallscale} follows from \eqref{eq:latticepars} and
\eqref{eq:liftvars} since $k/n\le102/101$ and $R_k/k=7/100$.
By \eqref{eq:earlyRed} and \eqref{redprof}, $A/B=z\kappa$ and $\xi/\kappa=1-w$.
Substitution in \eqref{eq:phasecenter} and \eqref{eq:scaledChi} gives
\[
 2(\mathcal U_0-(k-n))+\eta
 =(\mathbf1_{\{b=1\}}+\eta z)w+z\big(2\mathcal I((z\kappa)^2)-1\big).
\]
By \eqref{shortV} and \eqref{eq:atanI} the two terms are bounded by
$(3/8+1/5)d^2$ and $|\kappa|^2/(3(1-|\kappa|^2))<2d^2/5$.
This gives \eqref{shortshift} since $|\eta|,|1-\eta|\le1$.
For \eqref{eq:smallUbound} use \eqref{eq:selchi} and \eqref{shortV} with
$4/(k|\kappa|)\le4(1+d^2/5)/\sqrt{k\Lambda}<1/5$.
\end{proof}

\subsection{The center for \texorpdfstring{$b=1$}{b=1}}\label{sec:onecenter}
For $b=1$ write $y=\tau>0$ and denote $\I A$ by $b_0$. Thus
\begin{equation}\label{eq:oneaux}
 s=iy,\quad A=a+ib_0,\quad M=|A|,\quad X_0=\R B,\quad
 \phi=\arg A,\quad \mathcal H=B/A^2 .
\end{equation}

\begin{lemma}\label{lem:onegeometry}
For $x=M^2/\pi^2$,
\begin{gather}
 X_0\ge x\ge1-4\sin^2\phi,\qquad
 -\pi/2<\R\chi_0<-\pi/4,\qquad -1/2<\I\chi_0<0,\label{eq:signchi}\\
 \R(1/\mathcal H)\ge3(1-x),\qquad X_0\le M^2/6,\label{eq:Hinverse}\\
 \epsilon_1/|\kappa|\le 1/(4\sqrt{2k})\qquad (\Lambda\ge R_k).\label{eq:ups}
\end{gather}
\end{lemma}
\begin{proof}
Let $Z=A^2$ and $\lambda_j=\pi^2j^2$. In \eqref{eq:cotpf} all terms of
$\mathcal H=2\sum_{j\ge1}(\lambda_j-Z)^{-1}$ lie in the first quadrant. Thus
$\pi/2-3\phi=\arg\mathcal H\le-\arg(\pi^2-Z)$, or
$x\ge\cos(3\phi)/\cos\phi=1-4\sin^2\phi$. Hence
$|\pi^2-Z|\le2\pi^2\sin\phi$, so
$X_0=M^2|\mathcal H|\sin\phi\ge 2M^2\sin\phi/|\pi^2-Z|\ge x$.
By \eqref{eq:bal} and \eqref{eq:saddlepars}, $\I(D_+\overline{D_-})>0$ and
$1<|D_+/D_-|<|W_+/W_-|=e^{2b_0}$, the upper bound reducing to
$1-2X_0<2b_0\coth(2b_0)$. Now use $b_0<1$ from \eqref{box} in \eqref{eq:phasecenter}.

By Cauchy--Schwarz,
\[
 3|\mathcal H|^2\le 2\sum_{j\ge1}\frac{\lambda_j}{|\lambda_j-Z|^2}
 =\frac{\I B}{\I Z}=\frac{|\mathcal H|}{2\sin\phi}
 \le\frac{\R\mathcal H}{1-x}.
\]
This proves \eqref{eq:Hinverse}. By \eqref{eq:bal} and $1/x\ge4-4x$,
\[
 \frac{1+y^2}{|B|^2}=x+|B|^{-2}
 \ge x+9(3-4x)_+^2/100>4/7 .
\]
With \eqref{eq:latticepars} and $\Lambda=k\pi^2/(1+y^2)\ge7/2$ this gives \eqref{eq:ups}.
\end{proof}

Let
\begin{equation}\label{onepar}
 q_0=\sqrt{1-a/\pi},\qquad v=q_0^2,\qquad
 m=\frac{b_0}{a q_0},\qquad J_0=1+iq_0m=A/a .
\end{equation}
With $J,L$ from \eqref{mid:CJL} let
\begin{equation}\label{eq:earlyOneSer}
 C(a)=\frac{1-\operatorname{sinc}(2a)}{a^2},\qquad
 K(a)=\frac{\operatorname{sinc}a-\cos a}{a^2},\qquad
 S=\operatorname{sinc}a+\operatorname{sinc}(\pi v)=\frac{\operatorname{sinc}a}v .
\end{equation}

\begin{lemma}\label{lem:onecoords}
Let $Z=vS^2+m^2J(b_0^2)$. Then
\begin{gather}
 \mathcal P(t)=t\{C(a)+vtL(a^2vt)\}-SK(a),\qquad \mathcal P(m^2)=0,\label{oneimplicit}\\
 X_0=a^2\Xi,\quad \Xi=\frac{SK(a)-vm^4J'(b_0^2)}Z,\qquad
 y=a^3Y/q_0,\quad Y=\frac{|J_0|^2\Xi}{\pi m}.\label{onedata}
\end{gather}
\end{lemma}
\begin{proof}
The derivation of \eqref{hh:m}--\eqref{hh:X} applies at $\delta=\pi$ with
$(y,m)$ replaced by $(b_0,\sqrt{1-v}\,m)$. By \eqref{eq:earlyOneSer}, $\operatorname{sinc}(2\pi v)=-(1-v)S\cos a$, so
division by $a^2(1-v)^2$ gives \eqref{oneimplicit}. Hence
\[
 2X_0Z=Z-(1+vm^2)S\cos a=2a^2\big(SK(a)-vm^4J'(b_0^2)\big).
\]
Use $AB=i\pi y$ from \eqref{eq:bal} and \eqref{onepar} to obtain \eqref{onedata}.
\end{proof}

By \eqref{onepar} and \eqref{onedata}, $S_0:=q_0y=a^3Y$. Define
\begin{equation}\label{eq:scaledOne}
 \begin{aligned}
 A_*&=q_0 A/a=q_0J_0,& B_*&=q_0B/a=a\Xi(q_0+i/m),\\
 D_{*,\sigma}&=B_*+\sigma iA_*,& W_{*,\sigma}&=aD_{*,\sigma}-q_0
 \qquad(\sigma=\pm1).
 \end{aligned}
\end{equation}

\begin{lemma}\label{lem:onecorrection}
For $y>0$ and $V_1$ from \eqref{Vb},
\begin{align}
 y|V_1|&\le|\eta|^2,\label{eq:b1tail20}\\
 |V_1|&<d^4/15 &&(d^2\le1/14).\label{eq:smallVone}
\end{align}
If $\Lambda\ge R_k$, then
\begin{equation}\label{eq:firstFu}
 |f_1/\kappa|+2|f_1\mathcal U_0^2|\le y/\pi+2/(7y^{1/3}),\qquad
 |f_1\mathcal U_0+\eta(1/2-\eta/3)|\le1/(7y^{1/3}).
\end{equation}
\end{lemma}
\begin{proof}
First suppose $d^2\le1/14$. By Lemma~\ref{profileS}, $|\xi|^2<1/12$.
For $z=A/\pi$ in \eqref{eq:earlyRed}, $|z|\le1$ and $|\I z|\le|\xi|/\pi$ give $|7/360-z^2/18|<3/80$.
Take $h=1$ in \eqref{eq:majorant}, with quadratic part
$\mathcal M_2=U/3+49U^2/120$. Since $|U|\le(1/4)/3$, \eqref{KBparam} gives
\[
 |V_1|/d^4\le 3/80+\tfrac{16}3(\mathcal M-\mathcal M_2)(1/4)<1/15 .
\]
Thus $|V_1|<|\eta|^3$, proving \eqref{eq:b1tail20} in this range.

For the remaining cases of \eqref{eq:b1tail20} and for \eqref{eq:firstFu},
\eqref{onepar} together with \eqref{eq:commonv} gives $1/(4\pi)<q_0\le1$. Apply Section~\ref{scalarrules},
splitting at $3/10,1/\sqrt3$ and taking limits at $a=0$.
In \eqref{eq:earlyOneSer}--\eqref{onedata} use degree $9$ for $K,J,L,J'$
and $14$ for $C(a)$ in $a^2$ or $b_0^2$,
with errors bounded by twice the first omitted absolute term at the norm.
Since $\mathcal P'\ge C(a)$ in \eqref{oneimplicit}, \eqref{eq:trial} gives
\begin{equation}\label{eq:onefit}
 p_*^->0,\qquad \|a^2vp_*\|<1,\qquad m^2=(p_*,\|\mathcal P(p_*)\|/C(a)^-).
\end{equation}
With $A_*,B_*$ from \eqref{eq:scaledOne}, let $z=(A_*-B_*)/(A_*+B_*)$.
Then $|z|<1$ for $a>0$ since $\R(A\bar B)>0$. By \eqref{eq:scaledChi}
and tangent addition, $\chi_0=-3\pi/8+z\mathcal I(z^2)$. Let $\Omega=\chi_0/J_0$.
From \eqref{eq:bal}, \eqref{param} and \eqref{eq:phasecenter} we obtain
\begin{equation}\label{eq:oneomega}
 E:=q_0s f_1=W_{*,-}e^{i\xi-1+a(q_0-i(1-v)m)B_*},\qquad
 \mathcal U_0=i a^2Y(\Omega+a/2)/q_0 .
\end{equation}
Multiply \eqref{eq:firstFu} by $q_0a$ and \eqref{eq:b1tail20} by $q_0$.
By \eqref{onedata} and \eqref{eq:oneomega}, $q_0a f_1/\kappa=E/J_0$, $q_0a f_1\mathcal U_0=E(\Omega+a/2)$,
$\eta=q_0/(q_0+iS_0)$ and $y^{1/3}=a(Y/q_0)^{1/3}$.
Use $(Y/q_0)^+$ in the cube root and \eqref{hh:recip} for $|E/J_0|$.
Clear denominators and apply \eqref{eq:ratioBern} to the differences,
bounding moduli by the Euclidean norm of the absolute real and imaginary
Bernstein coefficients increased by their errors.
\end{proof}

\subsection{The center for \texorpdfstring{$b\ge2$}{b ≥ 2}}\label{sec:manycenter}
Take $b\ge2$, with $\tau\ge2/5$ if $b=2$. Let $A=a+iy$, $B=X_0+iY_0$ and use $z,w$ from \eqref{eq:earlyRed} and
$u,v,m$ from \eqref{mid:coords}. At $\tau=0$ for $b\ge3$ use continuous limits, with $u=0$.

\begin{lemma}\label{lem:manygeometry}
For $Z=(A/B)^2$, $p_0=|Z|$,
\begin{gather}
 X_0>4/5\ (b\ge3),\qquad u^2+2(\I z)^2\le1,\qquad |\chi_0/\kappa|\le13/24,\label{eq:geomB}\\
 \R Z\ge-p_0+5p_0^2/4\ge-1/5,\qquad
 2B\chi_0/A=2\mathcal I(Z),\label{eq:Zint}\\
 |w|\le\delta/4,\qquad
 \epsilon_b/|\kappa|<13/50\quad(\Lambda\ge R_k).\label{eq:Bshift}
\end{gather}
\end{lemma}
\begin{proof}
Take $\tau>0$ and use continuity at zero. By \eqref{eq:twoX} and
\eqref{eq:geomtan}, $m^2\le1$ for $b=2$ or $u\ge1/4$, and otherwise
$m^2\le5/3$ by \eqref{eq:ordX}. Thus $u^2+2uvm^2\le1$. By \eqref{eq:profileJ},
\[
 |w|\le|z||1-z|^2(1-\delta\cot\delta)
 \le\begin{cases}2/(3\sqrt3)&b=2,\\ \sqrt3\,\delta^2/10&b\ge3,\end{cases}
\]
using $|z|^2\le u$, $|1-z|^2\le v$ for $b=2$ and \eqref{eq:ordX},
$1-\delta\cot\delta\le3\delta^2/8$ otherwise.
Hence $|w|\le\delta/4$. When $\Lambda\ge R_k$, $B=1+s-w$ in \eqref{redprof} gives
$|B|/(k\delta)\le 1/\sqrt{kR_k}+1/(4k)<13/50$ by \eqref{eq:commonv}.

By \eqref{eq:Bmin}, $X_0\ge y_c$, and $X_0>4/5$ for $b\ge3$ by the bound
on $w$. Thus $|A|^2/a=\delta(u+vm^2)\le5X_0/2$.
By \eqref{eq:bal} and \eqref{hh:geo}, $p_0=y^2/X_0^2$ and
$\R Z+p_0=8p_0 a^2y^2/|A|^4\ge5p_0^2/4$.
Now \eqref{eq:scaledChi} gives \eqref{eq:Zint} and
$|\chi_0/\kappa|\le\frac12\int_0^1(1+t^2/4)\dd t=13/24$.
\end{proof}

\begin{lemma}\label{lem:smallgeometry}
If $b\ge3$ and $0<\sqrt u\le3/20$, then $|z|^2<3/80$, $\R w\ge0$,
$|w|\le\delta^2/12$ and
\begin{gather}
 |B-1|\le\tau,\quad 9/10<|B|\le|1+s|,\quad
 \tau^2\le3/77,\quad 1\le|f_b|\le\delta/\sin\delta,\label{sh:geom}\\
 |f_b-1|<\delta^2/4,\qquad
 |\chi_0/\kappa-z/2|<|z|\delta^2/100 .\label{sh:perturb}
\end{gather}
\end{lemma}
\begin{proof}
By \eqref{eq:geomtan} and \eqref{eq:ordX},
$|z|^2\le u\tan\delta/\delta<3/80$ and $|\xi|\le\delta$.
Let $H_0=1-\delta\cot\delta$. Since $|\xi^2-\delta^2|\le2|z|\delta^2$,
\eqref{eq:profileJ} gives
\[
 |H|\le H_0\le3\delta^2/8,\qquad
 |H-H_0|\le\frac{2|z|H_0}{1-\delta^2/\pi^2}<H_0/2.
\]
Thus $\R w\ge0$ since $\R H>0\ge\I H$, and
$|B-1|=\tau|1-H|/|1-w|\le\tau$ since $|1-H|\le1-H_0/2$.
By \eqref{param} and \eqref{redprof}, use $|B|^2=1-2\R w+|B-1|^2$, $|w|\le |z|H_0$ and $\tau=|zB|$.

By \eqref{Vb} and \eqref{eq:vtails}, $|f_b-1|\le d^2(1/6+d^2/25)<\delta^2/4$
and $\R f_b>1$ since $(1-\tau^2)/(1+\tau^2)>6d^2/25$.
Since $u$ increases with $\tau$ by Lemma~\ref{inverseLemma}, integrating
$\tau\partial_\tau\log|f_b|=-\R w\le0$ from \eqref{eq:largev}
gives $|f_b|\le f_b(0)$.
Finally, with $Z=(A/B)^2$, $|A/B|\le2\delta/9$ by \eqref{sh:geom}. By \eqref{eq:atanI} and \eqref{eq:Zint},
$|\mathcal I(Z)-1/2|\le |Z|/(6(1-|Z|))<\delta^2/100$.
\end{proof}

For $a>0$, \eqref{param} and \eqref{hh:geo} give
\begin{equation}\label{eq:phasegeom}
 \begin{aligned}
 f_b&=\frac{\delta\exp(X_0-1+iY_0v(1-m^2))}{B\sin\xi},\\
 \R(B\sin\xi)&=(\sin x+a\cos x)\cosh y-y\sin x\sinh y,\\
 \I(B\sin\xi)&=(y\cosh y-\sinh y)\cos x+a\sin x\sinh y.
 \end{aligned}
\end{equation}
To clear the common denominator in \eqref{hh:geo}, let $g=m\sqrt v$. Then
\begin{equation}\label{eq:scaledMany}
 gB=X_0(g+i\sqrt u),\qquad g\tau=X_0\sqrt u(u+vm^2).
\end{equation}

\begin{lemma}\label{lem:manycorrection}
Let $(F_b,J_b)=(25/24,3/20)$ for $b=2$ and
$(F_b,J_b)=(\delta/\sin\delta,\delta/14)$ for $b\ge3$.
If $\Lambda\ge R_k$ and $|\chi-\chi_0|\le1/k$, then
\begin{equation}\label{eq:oneshift}
 \left|kX-nf_b-\frac{s}{2(1+s)}\right|\le
 J_b+\frac{F_b}{kd}(1+1/n)+\frac3{16n}.
\end{equation}
\end{lemma}
\begin{proof}
It suffices to prove
\begin{equation}\label{hh:transfer}
 \frac{|B f_b|}{\sqrt{1+\tau^2}}\le F_b,\qquad
 \left|\frac{f_b\chi_0}{\kappa}-\frac{s}{2(1+s)}\right|\le J_b .
\end{equation}
Indeed, \eqref{eq:geomB} and \eqref{eq:Bshift} give
$|\chi/\kappa|\le13/24+13/50<5/6$.
In \eqref{eq:selchi} the change from $\chi_0$ to $\chi$ thus costs at most
$F_be^{5/(6n)}/(kd)\le F_b(1+1/n)/(kd)$ by \eqref{hh:transfer}.
At $\chi_0$, $|f_b\chi_0/\kappa|\le1/2+J_b\le13/20$.
For $t=\chi_0/(n\kappa)$ the remaining Taylor error is
\[
 n|f_b|\,|e^t-1-t|\le\frac{n|f_b|\,|t|^2}{2(1-|t|/3)}
 \le\frac{(13/24)(13/20)}{2n-13/36}<\frac3{16n}.
\]

For $b\ge3$ and $0<\sqrt u\le3/20$, \eqref{sh:geom} gives
$|Bf_b|\le F_b|1+s|$. By \eqref{redprof}, $s/(1+s)=z(1-\eta w)$. Hence \eqref{sh:perturb} gives
\[
 \left|\frac{f_b\chi_0}{\kappa}-\frac{s}{2(1+s)}\right|
 \le |z|\delta^2\left(\frac{F_b}{100}+\frac18+\frac1{24}\right)<J_b .
\]
This includes $\tau=0$ by continuity.

For the remaining range apply Section~\ref{scalarrules} once for each
$2\le b\le11$. By \eqref{eq:twoX} and \eqref{eq:commonv},
with $z_0=\sqrt v/(1+\sqrt u)$ we have
\begin{equation}\label{eq:manyrange}
 \begin{gathered}
 \begin{cases}4/(5\pi)&b=2,\\9/400&b\ge3\end{cases}
 \ \le u\le1-\frac1{16\delta^2},\qquad
 \sqrt u=\frac{1-z_0^2}{1+z_0^2},\quad \sqrt v=\frac{2z_0}{1+z_0^2}.
 \end{gathered}
\end{equation}
Take $d_0=18,12,8$ in $z_0$ for $b\le3$, $4\le b\le5$, $b\ge6$, respectively.

Form $\mathcal P(t)$ by subtracting the two sides of \eqref{hh:m} (left minus right)
and replacing $m^2$ by $t$, $y^2$ by $\delta^2uvt$.
Then $\mathcal P'\ge u+v \operatorname{sinc}(2x)>2/5$ on the positive axis, since $\operatorname{sinc}(2x)\ge \operatorname{sinc}(2\pi/3)$
for $b\ge3$ and $u+v\operatorname{sinc}(2x)=u+\sin(\pi u)/\pi$ increases from $u\ge1/4$ for $b=2$.
With $x=\delta v$ use degree nine in $y^2$ in \eqref{mid:CJL} for $J(y^2),1+y^2L(y^2)$.
The residual estimate \eqref{eq:trial} gives
\begin{equation}\label{eq:manyfit}
 p_*^->0,\qquad m^2=\big(p_*,\tfrac52\|\mathcal P(p_*)\|\big),\qquad
 \|\delta^2uvm^2\|<1 .
\end{equation}
Clear denominators by \eqref{eq:scaledMany} before forming ratios.
In \eqref{hh:transfer} use \eqref{hh:X} and \eqref{eq:phasegeom},
$\chi_0/\kappa=(A/\delta)\mathcal I((A/B)^2)$ from \eqref{eq:Zint} and the expansion
of \eqref{eq:atanI} specified after \eqref{eq:scaledChi}. Comparing squared moduli gives both bounds.
\end{proof}

\subsection{Comparison of the centers at intermediate heights}\label{sec:centercompare}
Let $k>50$ and $7/2\le\Lambda\le R_k$. Use $n=n_b$ and $s=in\theta$ in
\eqref{eq:selchi} and $s=ik\theta$ in \eqref{thetaexact}.

\begin{lemma}\label{lem:comparecenters}
If $|\mathcal U-\mathcal U_0|\le1/5$, then
\begin{equation}\label{eq:smallcompare}
 |f_b-1|<d^2/5,\qquad k|X-1-v_{\rm L}|<\frac{1+\Lambda^2/k}{15}+|\mathcal U-\mathcal U_0| .
\end{equation}
\end{lemma}
\begin{proof}
By \eqref{Vb}, \eqref{eq:smallscale}, \eqref{eq:vtails} and \eqref{eq:smallVone},
$|f_b-1|<d^2/5$ and $n|V_b|\le\Lambda^2/(15k)$, since
$n=k$ for $b=1$ and $(k/n)^3/25<1/15$ otherwise.
By \eqref{shortshift}, $|\mathcal U|<3/4$, so the exponential series in \eqref{eq:selchi} gives
$|kX-(n+\mathcal U)f_b|<1/(3n)$.
By \eqref{eq:shiftz}, \eqref{thetaexact} and \eqref{Vb}, $nf_b=n+z_n+\eta_n/2+nV_b$ and $kv_{\rm L}=z_k+\Theta$.
By \eqref{eq:drift}, $|z_n-z_k|\le d^2/12$, so
\[
 |k(X-1-v_{\rm L})-nV_b-(\mathcal U-\mathcal U_0)|
 \le d^2(1/12+1/2+3/20)+1/(3n)+|\Theta|<1/15
\]
by \eqref{shortshift}, $n\ge101/2$ and $|\Theta|\le14/(e^{14}-4)$ from \eqref{Fouriertails}.
\end{proof}

\section{The Lambert series approximation}\label{sec:modproof}
We bound the error in the Lambert series approximation to a zero of $H_k$ in \eqref{normalized}.

\begin{proposition}\label{p:lambert}
With $v_{\rm L}$ from \eqref{lambert} and $\Delta_k$ from \eqref{eq:radiusT}, let
\begin{equation}\label{eq:taylorcenter}
 P=k(1+v_{\rm L})+\Delta_k .
\end{equation}
On each Lambert arc, \eqref{eq:selzero} has a continuous solution $X$ satisfying
\begin{equation}\label{eq:sharpX}
 |kX-P|<\begin{cases} C_{\Lambda_*}/k & k\ge6,\\ 1/6 & k<6. \end{cases}
\end{equation}
\end{proposition}

Fix $q$ on a Lambert arc. For $k\ge6$ choose a lift \eqref{eq:lift}
with $\Lambda=\Lambda_*$. Use $N,\psi$ from \eqref{eq:halfarg} and $C,\rho$ from
\eqref{eq:liftvars} at the scale
\begin{equation}\label{eq:discretevars}
 s=ik\theta,\qquad h=k^{-1/2},\qquad t_j=(j-N)h,\qquad
 \beta=kX-k\ne-k,\qquad \omega=\beta+1/4.
\end{equation}
We compare the weights
\begin{equation}\label{eq:pstein}
 Y_j=\frac{k!}{j!}(k+\beta)^{j-k}\quad(j\ge0),\qquad Y_j=0\quad(j<0)
\end{equation}
with a Gaussian by applying the linear functional on summable sequences given by
\begin{equation}\label{eq:modF}
 \mathcal L(Y)=
 \frac{\sqrt C\,e^{kC\rho^2/2}}{2i\rho\widehat\psi_1}
 \frac h{\sqrt{2\pi}}\sum_{j\in\mathbb Z}
 \psi(j-N)e^{-s t_j^2/2}Y_j .
\end{equation}
For the weights \eqref{eq:pstein}, remove the Gaussian
factor $e^{z^2/2}$ from $\sum_jY_je^{t_jz}/\sum_jY_j$ and expand in $h$.
The term independent of $z$ below changes only the normalization. Write
\begin{equation}\label{eq:gaussP}
 \sum_{j\ge0}P_j(z,\omega)h^j
 =\exp\left[(h^{-2}+\beta)(e^{hz}-1)
 -(h^{-1}-h/2)z-\frac{z^2}2+\left(\frac{(\beta+1)^2}2-\frac{2-h^2}3\right)h^2\right].
\end{equation}
Using the polynomials in \eqref{eq:gaussP}, let
\begin{equation}\label{eq:gaussweights}
 B(z)=\sum_{j=0}^6 h^jP_j(z,\omega),\qquad
 G(x)=B(-\partial_x)e^{-x^2/2}.
\end{equation}
In \eqref{eq:modF}, $G$ denotes $(G(t_j))_{j\in\mathbb Z}$, with $t_k=h/2$
by \eqref{eq:discretevars}. The next two lemmas hold
for $k\ge6$ on the closed disk $k|\beta-kv_{\rm L}|\le C_\Lambda$ of
\eqref{eq:sharpX}, since $\Delta_k=0$ by \eqref{eq:radiusT}.

\begin{lemma}\label{lem:oddapprox}
We have $G(h/2)\ne0$ and $k|\mathcal L(G(h/2)Y-G)|<11C_\Lambda/60$.
\end{lemma}

\begin{lemma}\label{lem:lamfourier}
With $S_1$ from \eqref{eq:Gtheta}, $k|\mathcal L(G)-S_1(\beta-kv_{\rm L})|<4C_\Lambda/5$.
\end{lemma}

\begin{lemma}\label{lem:lamfive}
For $k<6$ let $p$ be the Taylor truncation in $q$ of $P$ from \eqref{eq:taylorcenter} through degree $12k$
and $d=4/25$. Then $\R p>d$, $|P-p|+d<1/6$ and for some $A_q\ne0$,
\begin{equation}\label{eq:smallrouche}
 |H_k(p-dz,q)-A_qz|<|A_q|\qquad (|z|=1).
\end{equation}
\end{lemma}

\begin{proof}[Proof of Proposition~\ref{p:lambert}]
For $k\ge6$, \eqref{eq:halfparam}, \eqref{thetaexact} and \eqref{Fouriertails}
give $|\beta|\le C_\Lambda/k+|\Theta|+\Lambda/6+1/2<k$
on the disk by \eqref{eq:heightcut} and \eqref{eq:Tscale}.
By \eqref{half}, \eqref{eq:discretevars} and \eqref{eq:pstein},
\[
 \sum_j\psi(j-N)e^{-s t_j^2/2}Y_j
 =\frac{ke^{-i\theta/8}}{(k+\beta)^k}H_k(k+\beta,q).
\]
By \eqref{eq:modF} and Lemma~\ref{lem:oddapprox}, $\mathcal L(G(h/2)Y)$ has the
same zeros with multiplicity. Combining this lemma with Lemma~\ref{lem:lamfourier}
on the boundary gives
\begin{equation}\label{eq:moddirect}
 k|\mathcal L(G(h/2)Y)-S_1(\beta-kv_{\rm L})|<\tfrac{59}{60}C_\Lambda<|S_1|C_\Lambda
\end{equation}
since $|S_1-1|<1/60$ by Lemma~\ref{height} and \eqref{Fouriertails}.
By \eqref{eq:moddirect}, \roc's theorem gives one simple zero in \eqref{eq:sharpX}.
For $k<6$, \eqref{eq:smallrouche} in Lemma~\ref{lem:lamfive} and \roc's theorem give one simple
zero in $|kX-p|<d$, where $|kX-P|\le |kX-p|+|p-P|<1/6$.
In both cases the disk used for \roc's theorem lies in $\R X>0$.
Its center and radius vary
continuously with $q$, even when several lifts attain $\Lambda_*$.
The unique zero in it therefore varies continuously.
\end{proof}

\subsection{The discrete Gaussian approximation}\label{sec:discrete}
For both estimates with $k\ge6$ let $y=|\Lambda/2-3/4|$ and use
\eqref{eq:halfparam}, \eqref{thetaexact} and \eqref{eq:discretevars} to write
\begin{equation}\label{eq:moderatevars}
 u=\beta-Z/6+\eta/2,\qquad
 u-\Theta=\beta-kv_{\rm L},\qquad
 \omega=u+(\Lambda/6-1/4)c .
\end{equation}
If $\Lambda\le7/2$, then $0\le y\le1$ by Lemma~\ref{height}.
By \eqref{eq:radiusT}, \eqref{Fouriertails} and convexity,
\[
 |u|\le C_\Lambda/k+|\Theta|
 \le(1+y^2)/15+(25/6)\Lambda e^{-4\Lambda}<5/37 .
\]
For $\Lambda>7/2$, \eqref{eq:heightcut} and \eqref{eq:radiusT} give
$k>50$ and $4/5<C_\Lambda<\Lambda^2/10$. Thus \eqref{eq:Tscale},
\eqref{Fouriertails} and \eqref{eq:moderatevars} give in both ranges
\begin{equation}\label{eq:modbounds}
 |u|<5/37,\qquad
 |\omega|\le\begin{cases}
 |u|+y/3 & \Lambda\le7/2,\\
 |u|+\Lambda/6-1/4<(\log k)/4 & \Lambda>7/2 .
 \end{cases}
\end{equation}

\begin{proof}[Proof of Lemma~\ref{lem:oddapprox}]
We first show $G(h/2)\ne0$ and
\begin{equation}\label{eq:oddap}
 \frac h{\sqrt{2\pi}}\sum_{j\in\mathbb Z}|G(h/2)Y_j-G(t_j)|
 \le Ah^7,\qquad
 A=\begin{cases}
 \sqrt{7(1+y^2)/5}& \Lambda\le7/2,\\
 k/4&\Lambda>7/2 .
 \end{cases}
\end{equation}
We estimate the error for $G(t_j)$ from \eqref{eq:gaussweights} in the recurrence
$jY_j=(k+\beta)Y_{j-1}$ of \eqref{eq:pstein}. For $\xi\in\mathbb R$ let $t=h^2$, $z=-i\xi$,
$B_-=(1+\beta t)B$ and $B_+=(1+hz-t/2)B+hB'(z)$.
By the convention in \eqref{eq:poisson}, $\widehat G(\xi)=\sqrt{2\pi}e^{-\xi^2/2}B(z)$, so
\begin{equation}\label{eq:defR}
 \begin{aligned}
 R(x)&=(1+hx)G(x+h/2)-(1+\beta t)G(x-h/2),\\
 f(\xi)&=\widehat R(\xi)/\sqrt{2\pi}
 =e^{-\xi^2/2}(e^{ih\xi/2}B_+(z)-e^{-ih\xi/2}B_-(z)).
 \end{aligned}
\end{equation}
Formal differentiation of \eqref{eq:gaussP} in $z$ gives $B_+=e^{hz} B_-+O(h^8)$
since the omitted terms $h^7P_7$ cancel.

By \eqref{eq:poisson} and Parseval, with $a_*=\pi/h$,
$(h\sum_j |R(jh)|^2/\sqrt\pi)^{1/2}$ is the $L^2(\dd\xi/\sqrt\pi)$ norm of
the $2a_*$-periodization of $f$ on $[-a_*,a_*]$.
Write $\|P\|_{r_1,\ldots,r_n}$ for the value at $(r_1,\ldots,r_n)$ of
the polynomial $P$ with each coefficient replaced by its modulus. Let
$N_*=\sum_\pm\|B_\pm\|_{h,a_*,|\omega|}$ in $(h,z,\omega)$.
Since $\deg_z B_\pm\le19<a_*^2/2$, $|f|\le N_*e^{-a_*|\xi|/2}$
on $|\xi|\ge a_*$.

Completing the square in the mixed term of \eqref{eq:defR}, with variance $1/2$ in \eqref{eq:gaussianmean}, gives
\begin{equation}\label{eq:gausssquare}
 e^{t/4}\int_{\mathbb R}|f|^2\frac{\dd\xi}{\sqrt\pi}
 =e^{t/4}\langle |B_+|^2+|B_-|^2\rangle_{1/2}
 -2\R\langle B_+(z+h/2)\overline{B_-(z-h/2)}\rangle_{1/2} .
\end{equation}
Indeed $e^{-\xi^2+ih\xi}=e^{-(\xi-ih/2)^2-t/4}$, and the conjugate factor
is a polynomial in $i\xi$ before the contour shift by $ih/2$.
For $0\le t\le1/6$ the series for $e^{t/4}$ has successive ratios below $1/2$.
Replacing $e^{t/4}$ on the right of \eqref{eq:gausssquare} by
$\sum_{j=0}^7(t/4)^j/j!+2(t/4)^8/8!$ gives an upper bound, since its
multiplier is nonnegative. By parity the result is even in $h$.
The cancellation after \eqref{eq:defR} makes the integral $O(h^{16})=O(t^8)$,
and the replacement changes the right side by $O(t^8)$.
Write it as $t^8Q(t,\omega,\bar\omega)$, where $\deg_{\omega,\bar\omega}Q\le14$
since $\deg_\omega B_\pm\le7$.

The nonzero translates of $f$ have total norm at most
$2N_*e^{-a_*^2/2}/\sqrt{a_*}<t^4/200$.
Indeed $|\omega|\le\sqrt{k/6}/2$ by \eqref{eq:modbounds} and $\deg_{z,\omega}B_\pm\le19$, so it suffices to
take $k=6,|\omega|=1/2$ since $k^{27/2}e^{-k\pi^2/2}$ decreases. Hence Cauchy--Schwarz gives
\begin{equation}\label{eq:R}
 \frac{h\sum_{l\in\mathbb Z}|R(lh)|^2}{t^8\sqrt\pi}
 \le \mathcal P(|\omega|):=\frac{101}{100}\left(\|Q\|_{1/6,|\omega|,|\omega|}+\frac1{400}\right).
\end{equation}

By \eqref{eq:gaussP}, \eqref{eq:gaussweights} and \eqref{eq:modbounds}, $\deg_\omega P_j\le j$ and $h|\omega|\le1/(2\sqrt6)$ give
$|e^{t/8}G(h/2)-1|\le\|e^{t/8}G(h/2)-1\|_{1/\sqrt6,1/2}<1/3$ in $(h,\omega)$.

For $E_j=G(h/2)Y_j-G(t_j)$, \eqref{eq:pstein} and \eqref{eq:defR} give
\[
 E_k=0,\qquad jE_j-(k+\beta)E_{j-1}=-kR((j-k)h).
\]
Let $\mu=|k+\beta|$ and $u_j=|E_j|$. Squaring and using
$2u_ju_{j-1}\le u_j^2+u_{j-1}^2$ for $j\le0$ gives
\begin{equation}\label{eq:Renergy}
 k^2\sum_{l\in\mathbb Z}|R(lh)|^2\ge
 \sum_{j\ge1}\big((ju_j-\mu u_{j-1})^2+((j-\mu)^2+\mu)u_{-j}^2\big).
\end{equation}
Since $u_k=0$, sum separately on either side of $k$. Let
\[
 W_j=\begin{cases}
 -\int_0^\infty e^{jy+\mu(1-e^y)}\dd y & 0\le j\le k,\\
 \int_{-\infty}^0 e^{jy+\mu(1-e^y)}\dd y & j>k .
 \end{cases}
\]
Integration gives $jW_j-\mu W_{j+1}=1$ for $j\ge0$, $j\ne k$.
Thus $\sum_{j\ge0}u_j=\sum_{j\ge1}W_j(ju_j-\mu u_{j-1})$.
In $W_j^2$ let $s=y+y'$ and use $e^y+e^{y'}\ge2e^{s/2}$.
Sum the geometric series in $j$ and use $|s|\le2|\sinh(s/2)|$ to obtain
\begin{equation}\label{eq:Wmom}
 \sum_{j\ge1}W_j^2\le\int_{\mathbb R}e^{(k+1/2)s+2\mu(1-e^{s/2})}\dd s
 =\frac{2(2k)!\,e^{2\mu}}{(2\mu)^{2k+1}}.
\end{equation}
Let $\lambda=3/25$. By \eqref{eq:discretevars} and \eqref{eq:modbounds}, $|\mu/k-1|\le(|\omega|+1/4)/k\le\lambda\sqrt{6/k}$.
Apply Stirling's bound \cite[5.11.1 and 5.11(ii)]{DLMF} and the logarithmic series to \eqref{eq:Wmom}.
With \eqref{eq:cotpf} for the second sum this gives
\[
 \sum_{j\ge1}W_j^2+\sum_{j\in\mathbb Z}\frac1{(j-\mu)^2+\mu}
 \le2\sqrt{\pi/k}\Big(e^{1/144-12\lambda}(1-\lambda)^{-13}+(1-\lambda)^{-1/2}\Big),
\]
using $\pi\coth(\pi\sqrt\mu)<2\sqrt\pi$. The bracket is below $7/3$.
By Cauchy--Schwarz in \eqref{eq:Renergy} and \eqref{eq:R}, the left side of \eqref{eq:oddap}
is at most $h^7\sqrt{7\mathcal P(|\omega|)/3}$. The moments
$\langle\xi^{2j}\rangle_{1/2}=(2j)!/(4^jj!)$ give
$\mathcal P(5/37+1/6)<3/5$, $\mathcal P(5/37+1/3)<6/5$ and $\mathcal P(5/4)<57$.
By monotonicity for $y\le1/2$ and convexity for $y\ge1/2$,
\[
 \mathcal P(5/37+y/3)\le3\max(1,2y)/5\le3(1+y^2)/5 .
\]
For $\Lambda>7/2$ we have $k>50$ and $\log k\le(7/e)k^{1/7}<5(k/50)^{1/7}$.
Since $\mathcal P$ in \eqref{eq:R} has nonnegative coefficients and degree at most $14$,
$\mathcal P((\log k)/4)\le57(k/50)^2$, giving the second bound in \eqref{eq:oddap}.

The first factor in \eqref{eq:modF} has modulus $k^{3/4}f(\Lambda)$ with
$f(\Lambda)=\sqrt\pi e^{\Lambda/2}/(2\Lambda^{3/4})$ by \eqref{psiFourier} and \eqref{eq:halfparam}.
Hence $k|\mathcal L(G(h/2)Y-G)|\le Af(\Lambda)/k^{7/4}$ by \eqref{eq:oddap}.
For $\Lambda\le7/2$,
\[
 \frac{\dd}{\dd\Lambda}\log\frac{f(\Lambda)^2}{1+y^2}=
 \frac{(\Lambda-3/2)(\Lambda-5/2)^2}{4\Lambda(1+y^2)},
\]
so the maximum of $f(\Lambda)^2/(1+y^2)$ on $[34/25,7/2]$ is attained at
an endpoint and is less than $2$. Thus
\[
 Af(\Lambda)/k^{7/4}\le\frac{\sqrt{14/5}(1+y^2)}{6^{7/4}}<11C_{\Lambda}/60 .
\]
For $\Lambda>7/2$, \eqref{eq:Tscale} gives
$Af(\Lambda)/k^{7/4}\le\sqrt\pi e^{1/4}/(8\Lambda^{3/4})<1/8<11C_\Lambda/60$.
\end{proof}

\subsection{The odd Fourier modes}\label{sec:lfour}
\begin{proof}[Proof of Lemma~\ref{lem:lamfourier}]
In \eqref{eq:modF} with $G$ from \eqref{eq:gaussweights}, the terms with even $r$
vanish because $P_r(-z,\omega)=(-1)^rP_r(z,\omega)$ by
\eqref{eq:gaussP} and $\psi$ is odd by Lemma~\ref{lem:fourier}. Since
$e^{x^2/2}e^{-z\partial_x}e^{-x^2/2}=e^{xz-z^2/2}$, the required moments
follow by applying $e^{-z^2/2}e^{zh\partial_v}$ to \eqref{thetaPoisson} at $v=0$.
Mode $\ell$ gains the factor $\exp(i\ell\rho z/h+(\eta-1)z^2/2)$.
Factoring out $i\ell\rho/h$ in its moment of $P_r$, $r=1,3,5$, leaves
\begin{equation}\label{eq:momentQ}
 Q_{r,\ell}=
 \left.\frac1x\sum_{m\ge0}\frac{((\eta-1)/2)^m}{m!}
 \,\partial_x^{2m}P_r(x,\omega)\right|_{x=i\ell\rho/h}.
\end{equation}
This is a polynomial in $x^2$ evaluated at $-\ell^2Z$ by \eqref{eq:halfparam} and \eqref{eq:discretevars}.
For $P_1=x^3/6+(\beta+1/2)x$, \eqref{thetaexact} and \eqref{eq:moderatevars} give
\begin{equation}\label{eq:earlyQone}
 Q_{1,\ell}=u-(\ell^2-1)Z/6,\qquad
 \sum_{\ell\ge1}\ell g_\ell Q_{1,\ell}=S_1(u-\Theta).
\end{equation}
Pairing opposite frequencies in \eqref{thetaPoisson} and using
\eqref{eq:Gtheta}, \eqref{eq:earlyQone} and \eqref{eq:moderatevars} gives
\begin{equation}\label{eq:oddrest}
 k\big(\mathcal L(G)-S_1(\beta-kv_{\rm L})\big)
 =\sum_{\ell\ge1}\ell g_\ell(Q_{3,\ell}+Q_{5,\ell}/k) .
\end{equation}
By \eqref{eq:modbounds}, $|u|\le5/37$. Let
$x=\Lambda-34/25>0$ by Lemma~\ref{height} and $m=6+2x(\Lambda-7/2)>0$.
For $\Lambda>7/2$ we have
$m<2\Lambda_0^2<k$ by \eqref{eq:Tscale}, and otherwise $m\le6\le k$.
For $\ell=1,3$ we use a polynomial lower bound for
$e^{4\Lambda}/230$. For all positive odd $\ell$ let
\begin{equation}\label{eq:oddbound}
 B_\ell=mQ_{3,\ell}+\xi Q_{5,\ell},\quad 0\le\xi\le1,\qquad
 E=\tfrac5{37}\sum_{i=0}^{11}(2+4x)^i/i!<e^{4\Lambda}/230 .
\end{equation}
Use the coefficient norm $\|\cdot\|=\|\cdot\|_{5/37,1}$ in $(u,c)$. Substitution of \eqref{eq:gaussP} and
\eqref{eq:momentQ} into \eqref{eq:oddbound} gives the following bound at $\xi=0,1$,
hence by convexity throughout $[0,1]$,
\[
 \|[x^j](EB_1)\|+\tfrac3{230}\|[x^j]B_3\|
 <[x^j](4Em C_\Lambda/5-3/20)\quad(0\le j\le15).
\]
Since $\deg_x B_1=4$ and $E|g_3|<1/230$ by \eqref{eq:Gtheta}, take $\xi=m/k$ and
sum in $x$. It remains to bound $E\sum_{\ell\ge5}\ell|g_\ell B_\ell|$ by $3/20$.

For $\ell\ge5$ let $z=(\ell^2-9)/16$, $H=16z\Lambda/9$, $V=z(1+x)$.
The shift $(x,u)\mapsto(x+H,u-cH/6)$ fixes $\omega$ in \eqref{eq:moderatevars} and sends
$9Z$ to $\ell^2Z$, hence by \eqref{eq:momentQ} $Q_{r,3}$ to $Q_{r,\ell}$.
As the new arguments have moduli at most $3V,V$ and $m\le6V^2$,
\[
 |B_\ell|\le V^7(6\|Q_{3,3}\|_{3,1,1}+\|Q_{5,3}\|_{3,1,1})<2\cdot10^5V^7
\]
in $(x,u,c)$, since $\deg_{x,u} Q_{r,3}\le(3r-1)/2$.
Thus $E\sum_{\ell\ge5}\ell|g_\ell B_\ell|<3/20$ by $E\le e^{4x}$ and
$\sum_{\ell\ge5}\ell z^7 e^{11x}|g_\ell|<6/200^3$ (successive ratio below $1/6$).
Dividing by $Em$ gives the required bound in \eqref{eq:oddrest}.
\end{proof}

\subsection{The first five labels}\label{sec:moderateTaylor}
\begin{proof}[Proof of Lemma~\ref{lem:lamfive}]
Since $k<6$, \eqref{eq:heightcut} on the Lambert arc gives $|\arg q|\ge\alpha_k$
by Lemma~\ref{lem:lamranges}. To estimate $P-p$, let $r=(2k-1)/(2k+1)$.
The coefficients $a_j=[z^j]\Delta_k(-z)$ satisfy
$0\le a_{j+1}\le rj a_j/(j-4)$ for $j>4$ by the binomial formula in \eqref{eq:radiusT}.
With $l=12k+1$, $\sigma_1(n)/n\le1+\log n\le n/(2k)$ for $n\ge l$.
Thus \eqref{lambert} and \eqref{eq:taylorcenter} give
\begin{equation}\label{eq:Ptaylortail}
 |P-p|\le\frac{a_l}{1-rl/(l-4)}+\frac52\int_{12}^\infty t^2e^{-t}\dd t
 <1/6-d .
\end{equation}
To bound the series on $|kX-p|=d$, let $M=3k/2$.
For this estimate we allow all lifts, including $b\ge2$.
By Lemma~\ref{height} some lift has $\Lambda>4/3$.
For $b=1$ we have $\Lambda\le7/2$ by the Lambert arc condition,
and for $b\ge2$ we have $\Lambda\le k\pi^2/4<5k/2$ by \eqref{eq:latticepars}.
By \eqref{eq:halfparam}, \eqref{thetaexact} and \eqref{Fouriertails},
$|kv_{\rm L}+1/4|\le|\Lambda/6-1/4|+1/32$, so by \eqref{eq:localized} and \eqref{eq:taylorcenter}, $|P-M/2|<M/2-1/6$.
By \eqref{eq:Ptaylortail}, $\R p>d$ and $|p|+d<M$.
Introduce a local coordinate $z$ by $kX=p-dz$. To reduce the tail in $q$ we take third differences
of the coefficients in \eqref{normalized}. For $m=4k+4$ write
\begin{equation}\label{eq:difference}
 (1-q)^3\sum_{\nu=0}^m q^{e_\nu}(dz-p)^\nu/\nu!
 =\sum_{i,j\ge0}c_{ij}q^iz^j,\qquad p_j(q)=\sum_{i\le6m}c_{ij}q^i .
\end{equation}
On $|z|=1$ the combined truncation error satisfies
\begin{equation}\label{eq:differencetail}
 \left|(1-q)^3\sum_{\nu\ge0}\frac{q^{e_\nu}(dz-p)^\nu}{\nu!}
 -\sum_{j=0}^3p_j(q)z^j\right|
 \le E:=\sum_{i>6m\ {\rm or}\ j>3}|c_{ij}|+12\,\frac{M^{m+1}}{(m+1)!}.
\end{equation}
Indeed $|1-q|^3\le8$, $|dz-p|<M$ and $M/(m+2)<1/3$.

By \eqref{eq:differencetail}, it suffices for \eqref{eq:smallrouche} to show $|p_1|>|p_0|+|p_2|+|p_3|+E$, since by \eqref{normalized}
we can then take $A_q=(-1)^k(k-1)!\,p_1(q)/(1-q)^3$.
By Cauchy--Schwarz and $1+1/6+2/24=5/4$, this follows if
\[
 g=\tfrac45|p_1|^2-|p_0|^2-6|p_2|^2-24(|p_3|^2+E^2)>0 .
\]
Write $\R q=(1-3/m)x-3/m$, so $|x|\le1$ as $\cos\alpha_k\le1-6/m$.
By \eqref{eq:difference} and \eqref{eq:norms}, $g$ is a polynomial in $x$ since $\R(q^j)=T_j(\R q)$.
It suffices to find a real polynomial $h$ with $|1-gh^2|_1<1$,
since then $gh^2>0$ throughout $[-1,1]$. At the zeros of $T_{2m}$,
$g$ is positive. Interpolate $g^{-1/2}$ there by $h$ of degree $<2m$.
Using $e^{-j/k}=(e^{-1/k})^j$ and full Chebyshev products as in
\eqref{eq:norms} gives $|1-gh^2|_1<1$.
\end{proof}

\section{Nondegenerate saddle points}\label{b1estimate}
On a saddle arc take the unique lift $q=\zeta e^{-i\theta}$ with
$\Lambda=\Lambda_*$ by Lemma~\ref{height} and \eqref{eq:heightcut}.
Use $b,\delta,N$ from \eqref{eq:lift} and \eqref{eq:halfarg}, and take
$n=n_b$, $\tau=n\theta$ and $s=i\tau$ as in \eqref{eq:boundaryscale}.
Take $\theta\ge0$ by conjugation and require $\tau\ge2/5$ if $b=2$.
Use $X,\mathcal U,\omega$ from \eqref{eq:selchi} and
$\chi_0,\mathcal U_0,\epsilon_b$ from \eqref{eq:phasecenter}.

\begin{proposition}\label{p:saddle}
On each of the following pieces, \eqref{eq:selzero} has a continuous solution $X$
satisfying
\begin{equation}\label{eq:localsharp}
 \begin{aligned}
 |\chi-\chi_0|&<\epsilon_b &&(\Lambda\ge R_k),\\
 |\mathcal U-\mathcal U_0|&<1/5 &&(k\ge100,\ \Lambda_0\le\Lambda\le R_k).
 \end{aligned}
\end{equation}
\end{proposition}

For $D_\pm=B\pm iA$ in \eqref{eq:saddlepars}, \eqref{eq:phasecenter} gives
\begin{equation}\label{hh:chi}
 L_*:=\frac{e^{i\chi_0}}{\sqrt{D_+}}
 =e^{-i(n-N)\pi}D_+^{-1/4}D_-^{-1/4},\qquad
 \frac{e^{-i\chi_0}}{\sqrt{D_-}}=e^{2\pi i(n-N)}L_* .
\end{equation}
Here $e^{2\pi i(n-N)}=-1$ for $b=1$. For $b\ge2$ the minus sign
comes from $\gamma_{-1}=-1$ by \eqref{psiFourier} and \eqref{eq:Gtheta}.
For $b\ge3$ near $\tau=0$ we remove the possibly singular factor
in \eqref{mid:sum} by setting
\begin{equation}\label{sh:f}
 \mathcal J_s=e^{s\omega^2/(2N)}\mathcal J .
\end{equation}
The multiplier relating $\mathcal J_s$ to $H_k(kX,q)$ stays continuous
and nonzero at $s=0$ by \eqref{mid:sum}, since $G_*/s$ and
$(B-1)/A=\cot\xi$ have finite limits by \eqref{param} and \eqref{mid:stationary}.
The series in \eqref{normalized} converges uniformly on compact sets of $X$.
We use three estimates for the difference
\begin{equation}\label{eq:oneSine}
 \mathcal R(\chi)=\mathcal J(\chi)/L_*-2i\sin(\chi-\chi_0).
\end{equation}
Write $\mathcal R_s$ for the same expression with $\mathcal J_s$.

\begin{lemma}\label{lem:onecomparison}
If $b=1$ and $\Lambda\ge R_k$, then $|\mathcal R|<2\sin\epsilon_1$
on $|\chi-\chi_0|\le\epsilon_1$.
\end{lemma}

\begin{lemma}\label{lem:manycomparison}
Let $b\ge2$, $\Lambda\ge R_k$ and $u=\R A/\delta$.
On $|\chi-\chi_0|\le1/k$ we have
\begin{equation}\label{hh:ctab}
 N|\mathcal R|<9/5<2N\sin(1/k).
\end{equation}
For $b\ge3$ and $\sqrt u\le3/20$ replace $\mathcal R$ by $\mathcal R_s$.
\end{lemma}

\begin{lemma}\label{lem:intercomparison}
If $k\ge100$ and $\Lambda_0\le\Lambda\le R_k$, then
$|\mathcal R|<2\sin(4/k)$ on $|\chi-\chi_0|\le4/k$,
using $\mathcal R_s$ for $\tau\le1/7$, which forces $b\ge3$.
\end{lemma}

\begin{proof}[Proof of Proposition~\ref{p:saddle}]
Use the radius $\epsilon_b$ in Lemmas~\ref{lem:onecomparison}
and~\ref{lem:manycomparison}, and $4/k$ in Lemma~\ref{lem:intercomparison}.
For either radius $\epsilon$, \eqref{eq:cotpf} gives
$|\sin(\chi-\chi_0)|\ge\sin\epsilon$ on $|\chi-\chi_0|=\epsilon$.
By \eqref{eq:oneSine}, \eqref{mid:sum} and \roc's theorem, $H_k(kX,q)$ has exactly one
zero in the $\chi$-disk, counted with multiplicity. This holds also at
$\tau=0$ by \eqref{sh:f}. The zero varies continuously on each piece
by uniqueness and continuity of the center and of $H_k(kX,q)$.

For $\Lambda\ge R_k$ and $b=1$, \eqref{box} and \eqref{eq:signchi} give
$|\chi_0+A/2|<7/4$, so $|\mathcal U|/k\le\sqrt2$ by \eqref{eq:ups}.
For $b\ge2$ at these heights, \eqref{eq:geomB} and \eqref{eq:Bshift} give
$|\mathcal U|\le13/24+13/50<5/6$. At intermediate heights
\eqref{eq:smallUbound} gives $|\mathcal U|<3/4$ and the second
bound in \eqref{eq:localsharp}. Thus $|\mathcal U|/n<\pi/2$ in all cases.
By \eqref{eq:selchi} we have $\R(X/f_b)>0$, so $X\notin(-\infty,0]$
by \eqref{posfb}.
\end{proof}

\subsection{The two leading terms}
Take $\tau>0$ and a disk $|\chi-\chi_0|\le\epsilon$ of radius $\epsilon>0$.
In the integrals \eqref{hh:int},
the saddles $W_\pm=B-1\pm iA$ contribute to $I_1$ for $b=1$
and to $I_1-I_{-1}$ for $b\ge2$ by \eqref{psiFourier} and \eqref{eq:Gtheta}.

\subsubsection{A Gaussian comparison}\label{sec:mob}
For $j=\pm1$ write $W=W_j=W_\pm$ and $D=D_j=D_\pm$ as in \eqref{eq:saddlepars}. For $r>0$ let
\begin{equation}\label{mid:arcd}
 d_1=\frac{i\sqrt s}{\sqrt D},\qquad
 \nu=\frac{rd_1}D,\qquad \alpha=\frac{W\nu}6,\qquad \lambda=nr^2 .
\end{equation}
Since $We^W=p_j$, \eqref{hh:eq} gives $G_j(W+h)-G_j(W)=h^2/2+W(e^{-h}-1+h)$.
For $|\alpha|<1$ use the arc
\begin{equation}\label{hh:arc}
 w=W+h(t),\qquad h(t)=rd_1x,\qquad x=\frac{t}{1-\alpha t},
 \qquad -1\le t\le1 .
\end{equation}
By $Dd_1^2=-s$ in \eqref{mid:arcd}, the cubic term cancels in
\begin{equation}\label{eq:mobphase}
 \Phi(t):=-\frac{G_j(W+h(t))-G_j(W)}{sr^2}
 =\frac{x^2}2-\alpha x^3+O(x^4)=\frac{t^2}2+O(t^4).
\end{equation}
Let $E(t)=x'(t)e^{\omega h(t)}$. By \eqref{mid:stationary} and \eqref{hh:int}
the arc contributes
\begin{equation}\label{hh:local}
 \frac{e^{ij\chi}}{\sqrt{D_j}}(1+E_j^0),\qquad
 1+E_j^0=\sqrt{\frac{\lambda}{2\pi}}
 \int_{-1}^1 e^{-\lambda\Phi(t)}E(t)\dd t .
\end{equation}
Let $\omega_0=\chi_0/A$ and choose $\omega_*\ge\epsilon/|A|$.
Then $|\omega-\omega_0|\le\omega_*$ by \eqref{eq:selchi}. Let
\begin{equation}\label{eq:ampChoice}
 \beta=rd_1\omega+3\alpha,\quad \beta_0=rd_1\omega_0+3\alpha,\quad
 B_0=|\beta_0|+r|d_1|\omega_* .
\end{equation}
With $A_0=|\alpha|$ let
\begin{equation}\label{eq:mobcoeff}
 c_2=\alpha\nu/2,\qquad c_3=\alpha(4\alpha^2+8\alpha\nu-\nu^2)/10 .
\end{equation}
Define
\begin{equation}\label{eq:earlyHM}
 B_2=\frac{3A_0^2+B_0^2}2,\qquad
 H=|c_2|+\frac{(6-2A_0)|c_3|+10A_0^2|c_2|+3A_0^4}
 {6-2A_0-6A_0^2-|4\alpha-\nu|}.
\end{equation}

\begin{lemma}\label{lem:mob}
Suppose $A_0\le1/3$, $4A_0+B_0\le2$, the denominator in \eqref{eq:earlyHM}
is positive and $H<1$. Then $\R\Phi(\pm1)\ge(1-H)/2$ and, for $3\le\lambda_0\le\lambda$,
\begin{equation}\label{eq:mobestimate}
\begin{aligned}
 \frac{\lambda}{\lambda_0}|E_j^0|
 &\le\frac{(2+\lambda_0|c_2|)e^{-\lambda_0/2}}{\sqrt{2\pi \lambda_0}}
 +\frac{|\beta_0^2-3\alpha^2-3c_2|+B_0^2-|\beta_0|^2}{2\lambda_0}\\
 &\quad+\frac3{\lambda_0^2}\left(\frac{1+2B_2}{(1-H)^{5/2}}-1-B_2-\frac52|c_2|\right).
\end{aligned}
\end{equation}
\end{lemma}
\begin{proof}
Write $2\Phi/t^2=1+\sum_{m\ge2}c_mt^m$ and $E=\sum_{m\ge0}b_mt^m$.
Differentiating \eqref{eq:mobphase} and $E$ using \eqref{hh:arc},
\eqref{eq:ampChoice} and $rd_1=6\alpha+\nu$ from \eqref{mid:arcd} gives
\begin{equation}\label{eq:mobdiff}
 (1-\alpha t)^2\Phi'=x+\nu x^2/2-rd_1\Phi,\qquad
 (1-\alpha t)^2 E'=(\beta-\alpha-2\alpha^2t)E .
\end{equation}
The first identity in \eqref{eq:mobdiff} gives \eqref{eq:mobcoeff} and, for $m\ge3$,
\[
 (m+3)c_{m+1}=(2(m-1)\alpha-\nu)c_m-(m+1)\alpha^2c_{m-1}
               +2\alpha^{m+1}+(m+1)\nu\alpha^m .
\]
Let $\gamma$ denote the denominator in \eqref{eq:earlyHM}. For $m\ge4$,
$(m+2)(1-A_0^2)-|2(m-1)\alpha-\nu|\ge\gamma$.
Summing the recurrence from $m=3$, combining
$\nu\alpha^3-\alpha^2c_2=\alpha^2c_2$ before taking moduli, gives
\[
 \gamma\sum_{m\ge3}|c_m|
 \le (6-2A_0)|c_3|-4A_0^2|c_2|+
 2\sum_{m\ge3}\big(A_0^{m+1}+(m+1)A_0^{m-1}|c_2|\big)
 \le\gamma(H-|c_2|).
\]
Thus $\sum_{m\ge2}|c_m|\le H$, proving the endpoint estimate.

We claim $|b_m|\le(2/3)^{m-2}B_2$ for $m\ge2$.
The second identity in \eqref{eq:mobdiff} gives
$b_0=1$, $b_1=\beta-\alpha$ and
\[
 b_{m+1}=a_mb_m-\alpha^2b_{m-1},\qquad
 a_m=\frac{(2m-1)\alpha+\beta}{m+1}\quad(m\ge1).
\]
In particular $2b_2=\beta^2-3\alpha^2$, so $|b_2|\le B_2$ by \eqref{eq:earlyHM}, and
\[
 3|b_3|\le(4A_0+B_0)B_2-A_0(3A_0-B_0)^2/2\le2B_2 .
\]
For $m\ge2$, $a_{m+1}a_m-\alpha^2$ has nonnegative coefficients in
$\alpha,\beta$. At $(A_0,B_0)$ each $a_m$ is at most $2/3$, so two steps give
\[
 |b_{m+2}|\le(4/9-A_0^2)|b_m|+\tfrac23 A_0^2|b_{m-1}|.
\]
For $m=2$ replace $4/9$ by $1/3$ since $(3A_0+B_0)(5A_0+B_0)\le4$.
Then $A_0|b_1|\le B_2$ gives $|b_4|\le(1/3-A_0^2+2A_0/3)B_2\le4B_2/9$.
Induction proves the claim, whence
\[
 \sum_{m\ge2}|b_{2m}|\le\tfrac45B_2,\qquad
 \sum_{m\ge0}|b_{2m+1}|\le\sqrt{8B_2/3}+\tfrac65B_2\le1+2B_2 .
\]

Let $v=\sqrt\lambda t$. Only the even part contributes in \eqref{hh:local}.
Each monomial of the exponential pairs with one parity of $E$, whose
coefficient sum in modulus is at most $1+2B_2$. Removing degrees zero
and two and using $|t|^m\le t^4$ for $m\ge4$ gives
\[
 \begin{aligned}
 &\left|\frac12\sum_{\sigma=\pm1}E(\sigma t)e^{v^2/2-\lambda\Phi(\sigma t)}
      -1-(b_2-c_2v^2/2)t^2\right|\\
 &\qquad\le t^4\big((1+2B_2)e^{Hv^2/2}-1-B_2-|c_2|v^2/2\big).
 \end{aligned}
\]
Let $R=\sqrt\lambda$ and $\phi(v)=e^{-v^2/2}/\sqrt{2\pi}$.
Integration against $\phi$ gives the last term in \eqref{eq:mobestimate}
since $\int_{\mathbb R}v^4e^{Hv^2/2}\phi(v)\dd v=3(1-H)^{-5/2}$.
For the lower terms, integration by parts gives
\[
 \int_{-R}^R(b_2v^2-c_2v^4/2)\phi(v)\dd v
 =(b_2-3c_2/2)\int_{-R}^R v^2\phi(v)\dd v+c_2R^3\phi(R).
\]
Use $\int_R^\infty\phi(v)\dd v\le\phi(R)/R$,
$|\beta^2-\beta_0^2|\le B_0^2-|\beta_0|^2$ and the decrease of
$R^3\phi(R)$ for $R\ge\sqrt3$.
\end{proof}

\subsubsection{The two saddle contributions}
For $j=\pm1$ let $H_j=H_\pm$ denote $H$ in \eqref{eq:earlyHM} at $W_j$.
By \eqref{hh:chi} and \eqref{hh:local} the two arcs contribute to $\mathcal J/L_*$ the sum
\[
 2i\sin(\chi-\chi_0)+e^{i(\chi-\chi_0)}E_+^0-e^{-i(\chi-\chi_0)}E_-^0 .
\]
For each odd mode $j$ in \eqref{hh:int} and any displacement $h$ let
\begin{equation}\label{mid:sigma}
 \mathcal D(w)=\frac{\I(G_*-G_j(w))}{\tau},\qquad
 \mathcal A(h)=\R(\omega_0h)+\omega_*|h|+\epsilon\mathbf1_{\{b=1\}} .
\end{equation}
For $j=\pm1$ let $h=w-W_j$, so $\mathcal D(W_j+h(t))=r^2\R\Phi(t)$
by \eqref{eq:mobphase}. By \eqref{hh:int} and \eqref{hh:chi} the contribution
of each remaining path, divided by $e^{ij\chi}/\sqrt{D_j}$ for $b\ge2$
or by $L_*$ for $b=1$, has modulus at most
\begin{equation}\label{hh:loss}
 \frac{\sqrt{n/(2\pi)}}{|d_1|}
 \int e^{-n\mathcal D(w)+\mathcal A(h)}|\dd w| .
\end{equation}
At $b=1$ we used $|e^{ij(\chi-\chi_0)}|\le e^\epsilon$.

For the scalar estimates use \eqref{eq:atanI}--\eqref{eq:scaledChi} and
the identity
\begin{equation}\label{eq:arcdirection}
 \frac{d_1}{|d_1|}=\frac{-\R D+i(|D|+\I D)}{\sqrt{2|D|(|D|+\I D)}}
\end{equation}
from \eqref{mid:arcd}.
In \eqref{eq:mobestimate} use $|c_2|=|\alpha||\nu|/2$ and \eqref{hh:recip} for moduli.
For $f=c_3$ or $f=\beta_0^2-3\alpha^2-3c_2$, if $(|f|^2)^-\le0$,
use $|f|\le\sqrt{(|f|^2)^+}$ by \eqref{eq:earlyNorm}.
After cancelling common factors, use \eqref{hh:pmul} and \eqref{hh:recip}
to enclose each algebraic term in \eqref{eq:mobestimate} by a polynomial
with a remainder. In particular, form the entire last parenthesis
with denominator $(1-H)^2\sqrt{1-H}$ before applying \eqref{eq:ratioBern}.

\subsection{Proof of Lemma~\ref{lem:onecomparison}}\label{sec:b1par}
Here $\zeta=1$, $n=k$ and $y=\tau>0$. Use $A=a+ib_0$,
$M=|A|$ and $q_0,v,m,J_0$ from \eqref{eq:oneaux} and \eqref{onepar}.

\subsubsection{The contour}\label{sec:b1arc}
By \eqref{eq:latticepars} and \eqref{eq:heightcut},
$\Lambda=k\pi^2/(1+y^2)\ge R_k\ge7/2$.
In \eqref{hh:arc} let
\begin{equation}\label{eq:onearcs}
 (K_*,r)=\begin{cases}(7(1+y^2)/(2\pi^2),1/4+9q_0/2)&v\le1/3,\\
 (1,3)&v>1/3,\end{cases}\quad\epsilon_*=1/(4K_*).
\end{equation}
Thus $K_*\le k$ and $\epsilon_1\le\epsilon_*$ by \eqref{eq:phasecenter}.
We will verify $K_*\ge1$.

We estimate \eqref{eq:oneSine} on the larger disk. In
\eqref{mid:sigma}--\eqref{hh:loss} take the radius
$\epsilon_*$ and $\omega_*=\epsilon_*/M$. For either sign
$\sigma=\pm1$ write $W=W_\sigma=x+it$ and $R=|d_1|$.
A subscript $\sigma$ denotes evaluation at $W_\sigma$.
By \eqref{hh:local} and Lemma~\ref{lem:mob} with $\lambda_0=K_*r^2$,
the two arcs contribute at most $e^{\epsilon_*}(|E_+^0|+|E_-^0|)$ to $|\mathcal R|$ and
$\mathcal D\ge D_0=r^2(1-\max_\pm H_\pm)/2$ at the endpoints.
In \eqref{hh:arc} write $h_i=h(-\sigma)$ and $h_o=h(\sigma)=u+\sigma iV_0$
with $V_0>0$. Let $w_*\pm h_*=W_\pm+h_{i,\pm}$ and $h_*=u_*+iv_*$.
To retain $\mathcal D\ge D_0$ on the joining segment let
$P(\lambda)=\mathcal D(w_*+\lambda h_*)$ for $-1\le\lambda\le1$. It suffices that
\begin{equation}\label{eq:innerjoin}
 u_*<0<v_*<\pi,\qquad P''(0)<0,\qquad
 P'(-1)>0>P'(1).
\end{equation}
By \eqref{hh:eq} and \eqref{mid:sigma} there are $C>0$ and $\phi\in\mathbb R$ with
$yP''=-2u_*v_*+C e^{-u_*\lambda}\cos(v_*\lambda+\phi)$.
Since $v_*<\pi$ and $P''(0)<0$,
the cosine is negative on a single interval there. On it
$-e^{-u_*\lambda}\cos(v_*\lambda+\phi)$ is log-concave,
so $\{P''<0\}$ is an interval. The endpoint slopes exclude an interior minimum.

Let $\partial_c$ denote the derivative in direction $c$. For $\sigma=-1$, $q_0\ge3/10$, continue horizontally to the right from
$W+h_o$. We require
\begin{equation}\label{eq:outerhor}
 K_*R\min\{\partial_1\mathcal D(W+h_o),(V_0-t)/y\}>1 .
\end{equation}
By \eqref{hh:eq} and \eqref{mid:sigma}, $\partial_1\mathcal D$ is affine
in $e^{-\R w}$ with these initial and limiting values. Since $\R\omega_0+\epsilon_*/M<0$ by \eqref{box} and \eqref{eq:signchi},
the increase of $k\mathcal D-\mathcal A$ per unit distance from the endpoint exceeds $k/(K_*R)$.

For $\sigma=1$, and also for $\sigma=-1$ when $q_0<3/10$, use vertical rays, $h=u+\sigma iV$, $V\ge V_0$. Let
\[
 T=t e^{-u},\quad c=-\sigma x e^{-u},\quad
 \ell =-\sigma(x+u)-\frac y{K_*}(\epsilon_*/M-\sigma\I\omega_0)_+ .
\]
By \eqref{hh:eq} and \eqref{mid:sigma},
$y\mathcal D=t(1-u)-T\cos V-\sigma(x+u)V-c\sin V$.
On these rays we require $V_0<\pi$, $T>0$, $0<c<2\ell$ and
\begin{equation}\label{eq:raydata}
 K_*R(\ell-c\cos V_0+T\sin V_0/2)>y .
\end{equation}
For $V\le\pi$ the mean of $\sin$ on $[V_0,V]$ is at least $\sin V_0/2$
by concavity. Since $\cos V\le\cos V_0$, \eqref{eq:raydata} gives
the same lower bound $k/(K_*R)$ for the mean slope from $V_0$ to $V$.
On the joining segment bound $e^{\R(\omega(w-B+1))}$ by its chord.
By \eqref{hh:loss} the segment and the rays up to $V=\pi$
(or to infinity if horizontal) contribute at most
\begin{equation}\label{eq:oneseg}
 \sqrt{\frac{k}{2\pi}}e^{-kD_0}
 \sum_{\sigma=\pm1}\left(\frac{|h_*|}{R_\sigma} e^{\mathcal A(h_{i,\sigma})}
           +\frac{K_*}k e^{\mathcal A(h_{o,\sigma})}\right).
\end{equation}

For $V\ge\pi$ exploit periodicity. Write $V=2\pi j+z$, $j\ge1$, $|z|\le\pi$.
Since $0<c<2\ell$ and $z^2\le\pi|z|$, completing the square gives
\[
 \ell z-c\sin z+T(1-\cos z)\ge 2Tz^2/\pi^2-\ell |z|
 \ge Tz^2/\pi^2-\pi^2\ell ^2/(T+\pi \ell).
\]
The term $2\pi j\ell$ grows linearly in $j$, while the losses are
independent of $j$ and nonnegative. Thus
\begin{equation}\label{eq:rayperiod}
 \begin{aligned}
 L_0&=\pi\ell\left(1+\frac T{T+\pi\ell}\right)-t(e^{-u}-1+u),\\
 \mathcal D-\frac{\mathcal A(h)-\mathcal A(h_o)}k
 &\ge\frac{jL_0+Tz^2/\pi^2}y .
 \end{aligned}
\end{equation}
We require $K_*L_0/y>9/2$. Using \eqref{eq:rayperiod} in \eqref{hh:loss},
integrating in $z$ and summing over $j$ gives the decay required in
Lemma~\ref{lem:gaussian} and bounds the tail by
\begin{equation}\label{eq:vertall}
 \frac{\pi e^{\mathcal A(h_o)}}{\sqrt2(e^{kL_0/y}-1)}\sqrt{\frac{|D|}{T}} .
\end{equation}

If $H_\pm<1/4$ and $K_*r^2\ge9$, the bounds for $k|\mathcal R|$ from
\eqref{eq:mobestimate}, \eqref{eq:oneseg} and \eqref{eq:vertall}
are nonincreasing for $k\ge K_*$. By concavity of the sine it suffices to bound
their sum at $k=K_*$ by $2\sin(1/4)\le2k\sin\epsilon_1$.

\subsubsection{Scalar bounds for \texorpdfstring{$b=1$}{b=1}}
Use the three $q_0$-intervals and truncations of Lemma~\ref{lem:onecorrection},
with $m^2$ from \eqref{eq:onefit} and $S_0=q_0y=a^3Y$ from \eqref{onedata}.
At $v=1/3$ check both choices in \eqref{eq:onearcs}.
For $\varphi_j(x)=\sum_{i\ge0} x^i/(i+j)!$, $0\le j\le2$, use degree $14$.
The error is at most twice the first omitted absolute term at
$\sqrt{(|x|^2)^+}<4$ by the consecutive ratios.
In \eqref{eq:onearcs} use $1/K_*=2\pi^2v/(7(v+S_0^2))$ if $v\le1/3$.
With $D_*,W_*$ denoting $D_{*,\sigma},W_{*,\sigma}$ in \eqref{eq:scaledOne},
\eqref{mid:arcd} gives
\[
 d_*=d_1/a=\sqrt{Y/|D_*|}\,d_1/|d_1|,\qquad
 \nu/r=d_*q_0/D_*,\qquad 6\alpha/r=a d_*-\nu/r .
\]
Use $D_*$ in \eqref{eq:arcdirection} and $\Omega=\chi_0/J_0$ from \eqref{eq:oneomega}.
Let $g=h_i/a$, $o=h_o/a$, using
\eqref{hh:arc} with $d_*$ in the numerator. In \eqref{eq:ampChoice} take
$\omega_*=\epsilon_*/M$ and $d_1\omega_0=d_*\Omega$.
For \eqref{eq:innerjoin} and \eqref{eq:outerhor} use
$h_*/a=iJ_0+(g_+-g_-)/2$ and
\[
 aY\partial_c\mathcal D(W+ah)=-\I\left(c(D_*h-W_*h^2\varphi_2(-ah))\right)
\]
by \eqref{hh:eq}, differentiating once more at $h=g_-+h_*/a$ for $P''(0)$.
In \eqref{eq:raydata} test both $0$ and $\epsilon_*/M-\sigma\I\omega_0$
in place of the positive part in $\ell$. Use
$V_0/a=\sigma\I o$, $t=a\I D_*/q_0$, $q_0x=\R W_*$, taking limits at $a=0$.
Before cancelling powers of $a$, use
\[
 -\sigma(x+u)-c\cos V_0+T\sin V_0=y\partial_{\sigma i}\mathcal D(W+h_o).
\]

For $1/(4\pi)\le q_0\le3/10$ factor out powers of $r$ before taking moduli in
Lemma~\ref{lem:mob}, cancelling $r^2$ in the second term of \eqref{eq:mobestimate}.
On each interval bound $e^{\epsilon_*}$ by its maximum and the exponential
tail in \eqref{eq:mobestimate} separately for each arc.
Use $|h_*|/R\le |h_*/a|^+/|d_*|^-$ in \eqref{eq:oneseg}.
In \eqref{eq:vertall} replace $\sqrt{|D|/T}$ by
$((\I D_*)e^{-u}/|D_*|)^{-1/2}$ and use $K_*L_0/y\ge9/2$ for $v>1/3$.
Apply \eqref{eq:ratioBern} to the sum at a common Bernstein index,
maximizing only after addition. The arc bounds are affine in the enclosed
terms. The path bounds are sums or maxima of products of log-convex functions
$e^x$, $t^{-p}$ and $(e^t-1)^{-1}$ with $t>0$ and $p\ge0$.
Use $t=1/K_*$ or $(\I D_*)e^{-u}/|D_*|$ for inverse powers
and $t=K_*L_0/y$ in the last factor.
This gives the segment and ray bounds, $K_*\ge1$, $H_\pm<1/4$, $K_*r^2\ge9$
and a sum below $2\sin(1/4)$ at $k=K_*$, so $|\mathcal R|<2\sin\epsilon_1$.\hfill$\square$

\subsection{Proof of Lemma~\ref{lem:manycomparison}}\label{highheat}
Take $b\ge2$, so $n=N\ge11/2$. Use $A=a+iy$, $B=X_0+iY_0$,
$u,v,m$ from \eqref{mid:coords} and $H_*,P$ from \eqref{hh:height}.
Use $u=0$ at $\tau=0$.
Unless indicated otherwise assume $\Lambda\ge R_k$ and take
$r=4/3$ in \eqref{hh:arc}.
For $\tau>0$ the saddles lie on separate contours. With $j$ ranging
over the odd residues in \eqref{mid:sum}, write
\begin{equation}\label{hh:L}
 I_{\pm1}=\frac{e^{\pm i\chi}}{\sqrt{D_\pm}}(1+E_\pm),\qquad
 E=\sum_{j\ne\pm1}|I_j/L_*|.
\end{equation}
By \eqref{mid:sum}, \eqref{hh:chi}, \eqref{eq:oneSine}, \eqref{hh:L}
and convexity of $\exp$ on $[-1/6,1/6]$,
\begin{equation}\label{hh:rouche}
 |\mathcal R|
 \le E+\max_{\pm}\left(e^{\pm1/6}|E_+|+e^{\mp1/6}|E_-|\right)
\end{equation}
for $|\chi-\chi_0|\le1/k$.

By \eqref{eq:latticepars} and \eqref{eq:heightcut},
$k\ge7(1+\tau^2)/(2\delta^2)$. Combine this bound with $k\ge6$,
giving the former weight $u^{(5-b)_+}$ with $u^0=1$.
Then \eqref{eq:commonv} gives
\begin{equation}\label{hh:T}
 b\le11,\qquad \delta^2v>1/16,\qquad
 N\ge K:=\frac{11}2+u^{(5-b)_+}\left(\frac{7(1+\tau^2)}{2\delta^2}-6\right).
\end{equation}

For $\tau>0$ let $\psi_0=\arg(B\sin\xi)$ with $\xi=\delta-A$ and $x=\delta-a$
as in \eqref{param} and \eqref{mid:coords}.
By \eqref{box}, \eqref{eq:ordX} and \eqref{eq:phasegeom}, $y<1$ and $\R(B\sin\xi)>0$. For $b\ge3$ use $y-\tanh y\le y^3/3$,
$y^2\le a\tan x$ by \eqref{eq:geomtan} and $\tan x\le\tan\delta<2\delta$ to get
\begin{equation}\label{eq:phaseangle}
 0<\psi_0<\tan\psi_0\le(y-\tanh y)/a+y\tan x\le\tfrac43 y\tan x<3\delta .
\end{equation}

\subsubsection{The central Fourier integrals}\label{hh:tail}
For $b\ge3$ assume $\sqrt u\ge3/20$. Let $j=\pm1$ and $W=W_j$.
In \eqref{hh:int} write $w=x+it$, now using $x$ for the real part of $w$.
For $\epsilon=1/k$ take $\omega_*=1/((K+1/2)|A|)$ in \eqref{mid:sigma} by \eqref{hh:T}.
The chord $[D_-,D_+]$ lies in the first quadrant by \eqref{eq:quadrant},
so $\R\omega_0>0>\I\omega_0$ by \eqref{eq:phasecenter}.
For each endpoint $\sigma=\pm1$ let $h_e=h(\sigma)$ in \eqref{hh:arc} and
$w_e=W+h_e=x_e+it_e$. By \eqref{hh:eq}, \eqref{param} and \eqref{eq:phasegeom},
\begin{equation}\label{mid:end}
 S=Y_0+j\delta-\psi_0,\quad p_j=iP e^{iS},\quad
 \varphi=\sigma(t-S),\quad \varphi_e=\sigma(t_e-S).
\end{equation}
Thus \eqref{mid:sigma} and \eqref{hh:height} give
\begin{equation}\label{eq:manydecay}
 \tau\mathcal D(w)=H_*-\I G_j(w)=H_*-xt-P e^{-x}\cos\varphi .
\end{equation}
To make the exponential term in $\mathcal D$ positive on the horizontal
part of the path, choose
\begin{equation}\label{mid:x1}
 \varphi_*=3\pi/4,\qquad x_f=-4\sigma/(4+\tau-2\sigma).
\end{equation}
From $w_e$ go vertically to $\varphi=\varphi_*$, horizontally to $x_f$,
then vertically to $\varphi=+\infty$.
Use \eqref{eq:mobestimate} on the arc. For the rest of $NE_j$ in
\eqref{hh:L} we bound $N$ times \eqref{hh:loss}.

On the first vertical segment write $z=\varphi_e-\pi/2$,
$z'=\varphi-\pi/2$ with $z\le z'\le\pi/4$. Since $\cos t\ge1-t^2/2$,
the mean of $\sin$ on $[\varphi_e,\varphi]$ is at least
$1-(z^2+zz'+z'^2)/6$. By $zz'+z'^2\le2z^2+9(z'_+)^2/8$,
\eqref{eq:manydecay} bounds the mean of $|d_1|\partial_\varphi\mathcal D$ below by
\begin{equation}\label{mid:slope}
 Q_e=\frac{|d_1|}\tau\left(-\sigma x_e+
 P e^{-x_e}\left(1-\frac{z^2}2-\frac{3\pi^2}{256}\right)\right).
\end{equation}
Since $\partial_\varphi\mathcal A\le\omega_*-\sigma\I\omega_0$ by \eqref{mid:sigma},
Lemma~\ref{lem:mob} at $h_e$ and \eqref{mid:slope} in \eqref{hh:loss} bound
the contribution to $N|E_j|$, for positive denominator, by
\begin{equation}\label{hh:vert}
 \frac{N^{3/2}}{\sqrt{2\pi}}
 \frac{\exp(\mathcal A(h_e)-N(1-H_j)r^2/2)}
 {NQ_e-|d_1|(\omega_*-\sigma\I\omega_0)}.
\end{equation}

On a vertical ray write $w=w_0+i\sigma t$, where $w_0=x+iY$
and $t\ge0$ now denotes distance from $w_0$. For any odd $j$ and any reference
point $W$ in $\mathcal A(w-W)$, reserve $e^{-t/(2\delta)}$ for integration
and reduce the remaining estimate to the first period. Choose $\varphi_0\in[0,2\pi)$
with $\I(p_j e^{-w})=Pe^{-x}\cos(t-\varphi_0)$. Let
\begin{equation}\label{mid:other}
\begin{aligned}
 c&=K(H_*-xY)/\tau,\qquad h=KPe^{-x}/\tau,\\
 \ell&=\omega_*-\sigma\I\omega_0+1/(2\delta),\qquad \lambda=-K\sigma x/\tau-\ell,\\
 Z_*&=c-h+\min\{h(1-\cos\varphi_0),\lambda\varphi_0-\pi^2\lambda^2/(16h)\}.
\end{aligned}
\end{equation}
For $\ell,\lambda>0$ and $Z_*>3/2$, \eqref{hh:eq} and \eqref{mid:sigma} give
\[
 K\mathcal D=c+(\lambda+\ell)t-h\cos(t-\varphi_0)\ge Z_*+\ell t .
\]
Indeed $\lambda t-h\cos(t-\varphi_0)$ attains its minimum on $[0,\varphi_0]$,
either at zero or with $0\le\varphi_0-t\le\pi/2$. In the latter case
complete the square using $1-\cos x\ge4x^2/\pi^2$ there.
Thus $N^{3/2}e^{-N\mathcal D}$ decreases for $N\ge K$.
Combining this with
\[
 \mathcal A(w-W)-\mathcal A(w_0-W)\le(\ell-1/(2\delta))t
\]
gives
\begin{equation}\label{eq:rays}
 N^{3/2}e^{-N\mathcal D+\mathcal A(w-W)}
 \le K^{3/2}e^{\mathcal A(w_0-W)-Z_*-t/(2\delta)} .
\end{equation}
In particular the ends meet the contour conditions of Lemma~\ref{lem:gaussian}.

On the horizontal segment of \eqref{mid:x1} let $Y=S+\sigma\varphi_*$
and $z_\iota=x_\iota+iY$ for $\iota=e,f$. Let
\[
 A_\iota=K\big(H_*-x_\iota Y+Pe^{3v/4}(1-3v/4-x_\iota)/\sqrt2\big)/\tau .
\]
In \eqref{eq:manydecay} bound $e^{-x}$ from below by its tangent at $-3v/4$.
Then $K\mathcal D$ lies above the chord joining $A_e,A_f>3/2$.
Take $N=K$ in the upper bound
and integrate the chord of the resulting convex exponential.
Adding the ray bound \eqref{eq:rays} at $w_0=z_f$, $\varphi_0=5\pi/4$,
bounds the contribution of the horizontal segment and the final ray to $N|E_j|$ by
\begin{equation}\label{hh:rect}
 \frac{K^{3/2}}{|d_1|\sqrt{2\pi}}\left(
 \frac{|x_f-x_e|}2\sum_{\iota=e,f}e^{\mathcal A(z_\iota-W)-A_\iota}
 +2\delta e^{\mathcal A(z_f-W)-Z_*}\right).
\end{equation}

\subsubsection{The other Fourier terms}\label{hh:sec}
For $b=2$ we have $E=0$ in \eqref{hh:L}. For $b\ge3$ and $\sqrt u\ge3/20$, the remaining
phases $j\delta$ for $j\not\equiv\pm1\pmod{2b}$ lie at least
$3\delta$ from zero modulo $2\pi$, allowing a
common contour. Let $W=B-1$ and join the rays
\[
 x_*=(2-\delta^2\sqrt v)y,\qquad w=W+\sigma(-x_*+it),\qquad
 \sigma=\pm1,\quad t\ge0
\]
by the segment at $t=0$. On each ray take the representatives
$j=\sigma(3+2l)$, $0\le l\le b-3$. By \eqref{mid:end},
$\varphi_0=(3+2l)\delta-\sigma\psi_0$.
Let $Z_\sigma$ be $Z_*$ in \eqref{mid:other} with $\varphi_0$ replaced by
$3\delta-\sigma\psi_0$ and $\cos\varphi_0$ by $\cos(3\delta-\psi_0)$.
Then $Z_\sigma\le Z_*$ on the corresponding ray since \eqref{eq:phaseangle} implies
$3\delta-\psi_0\le\varphi_0\le2\pi-3\delta+\psi_0$.
With $Q=\sqrt{K/(2\pi\tau)}\,|D_+D_-|^{1/4}$, \eqref{hh:int} and \eqref{hh:chi} give
\begin{equation}\label{hh:sectab}
 NE\le (b-2)KQ(x_*+2\delta)
 \sum_{\sigma=\pm1}e^{\mathcal A(-\sigma x_*)-Z_\sigma}.
\end{equation}
Indeed, integration of \eqref{eq:rays} gives the term with $2\delta$.
On the segment $w=W+x$, $|x|\le x_*$, replace $\mathcal A(x)$ by $x\R\omega_0+\omega_* x_*$.
The resulting bound $f(x)=e^{-N\mathcal D(W+x)+x\R\omega_0+\omega_*x_*}$
for the modulus of the exponential in \eqref{hh:int} satisfies
\[
 f''/f=((\log f)')^2-(\log f)'+NY_0/\tau+\R\omega_0>0
\]
since $Y_0/\tau=1/(u+vm^2)\ge3/5$ by \eqref{hh:geo} and \eqref{eq:geomtan}.
Integrating the chord with the endpoint bounds from \eqref{eq:rays} gives the term with $x_*$.

\subsubsection{Small \texorpdfstring{$\tau$}{τ} for \texorpdfstring{$b\ge3$}{b ≥ 3}}
\label{sec:smallheat}
For $b\ge3$ and $\sqrt u\le3/20$ we apply Lemma~\ref{lem:tree}
to each frequency in $\mathcal J_s$. We allow all $\Lambda\ge\Lambda_0$.
Take $\tau>0$ and $|\chi-\chi_0|\le\epsilon$, with $\epsilon=1/k$ or,
for $k\ge100$, $\epsilon=4/k$.
In either case $\epsilon\sqrt{k/\Lambda_0}\le1/\sqrt{21}$ by \eqref{eq:heightcut}.
For $z,w$ in \eqref{eq:earlyRed}, Lemma~\ref{lem:smallgeometry} gives
$|z|^2<3/80$ and $\R w\ge0$.
Let $\lambda=\chi/\kappa=s\omega$ by \eqref{param} and \eqref{eq:selchi}.
For $0\le c\le4/5$ we have $|1/2-cB|\le |1/2-c|+c\tau\le1/2$.
By \eqref{sh:geom}, \eqref{sh:perturb} and \eqref{eq:latticepars}, $|\lambda-cs|\le 1/\sqrt{21}+|z|(1/2+\delta^2/100)<1/3$.

Now $\tau\le P=\tau|f_b|<6/25$ by \eqref{param} and \eqref{sh:geom}.
With $T,g$ from \eqref{eq:treeDef} and
$X_*=Pe^{1/(3N)}<\tfrac38e^{-3/8}$, let $U_j=-T(-p_j)$.
By \eqref{eq:treeT}, $|U_j|\le T(X_*)<3/8$. Since $|W_\pm|\le\tau+\delta/5<1$
by \eqref{sh:geom}, \roc's theorem for $Ue^U=p_j$ on $|U|=1$
gives $U_{\pm1}=W_\pm$.
Apply Lemma~\ref{lem:tree} with $p_j$ in place of $P$, the bound $X_*$
and $\lambda=\chi/\kappa$. By \eqref{eq:treeHeat}, \eqref{hh:factor}
and \eqref{sh:f}, the $j$th
term of $\mathcal J_s$ is
\begin{equation}\label{sh:ij}
 \frac{\gamma_j}{\sqrt{1+U_j}}
 \exp\left(\frac N s(g(U_j)-G_*)+(U_j-B+1)\omega
                    -ij\delta N+\mathcal R_j\right),\qquad N|\mathcal R_j|<1/5 .
\end{equation}
Indeed, in \eqref{eq:treeErr} we have
\[
 c\le4/5,\qquad DT(X_*)/\tau\le\tfrac85(\delta/\sin\delta)e^{3/8+2/33}<3 .
\]
For $j=\pm1$ the exponents in \eqref{sh:ij} are $\pm i\chi+\mathcal R_j$ by \eqref{mid:stationary}.
By \eqref{hh:chi}, after division by $L_*$ the sum of these terms differs from
$2i\sin(\chi-\chi_0)$ by at most
$2\cosh(1/6)(e^{1/(5N)}-1)<4/(9N)$.

To compare $\I g(U_j)$ for different $j$, vary the angle continuously.
For $\varphi\in\mathbb R$ let $U=-T(-pe^{i\varphi})$, $x=\R U$, $\Phi=\I g(U)/P$.
As $Ue^U=pe^{i\varphi}$, $U$ winds once about zero as $\varphi$ runs
from $0$ to $2\pi$, and a continuous argument satisfies $(\arg U)'=\R(1+U)^{-1}>0$.
Thus $\Phi'=x/P$ vanishes only at $U=\pm iP$, where $\Phi=\pm1$.
Integrating $2x(1+x)e^{-2x}$ gives $1-(1+x)^2e^{-2x}\le x^2\max(1,e^{-2x})$, so
\[
 1-\Phi^2=(1+x)^2(\Phi')^2+1-(1+x)^2e^{-2x}
 \le\big((1+x)^2+\max(P^2,|U|^2)\big)(\Phi')^2\le\tfrac32(\Phi')^2 ,
\]
using $|U|<3/8$ for $x\le0$ and $xe^x\le P<6/25$, hence $x<1/5$, for $x>0$.

Let $M=7k/(2\Lambda_0)$, equal to $M_k$ for $k<100$, and $t=3/(2\sqrt M)\le\sqrt{2/3}\,\delta$ by \eqref{eq:heightcut}.
By \eqref{mid:stationary}, \eqref{hh:height} and \eqref{redprof},
$\Phi(\pm\delta)=H_*/P>0$ and $\Phi'(\delta)=(-\R w-y)/P<0$,
so the maximum lies in $[-\delta,\delta]$. Integrating
$|(\arccos\Phi)'|\ge\sqrt{2/3}$ from it to both endpoints gives
$\alpha:=\arccos\Phi(\delta)\ge t$. Along either arc from the maximum
to the minimum, every other odd residue $j\delta$ lies at least $2\delta$
beyond the endpoint $\pm\delta$. Hence $\arccos\Phi(j\delta)\ge \alpha+2t$
for $j\not\equiv\pm1\pmod{2b}$.
Thus
\[
 \Phi(\delta)-\Phi(j\delta)\ge2\sin t\sin(\alpha+t)
 \ge\sin^2(2t)\ge\frac9M\left(1-\frac3{2M}\right)^2 ,
\]
by $\sin x\ge x-x^3/6$ for $x\ge0$ and
\[
 \sin(\alpha+t)\ge\min(\sin(2t),\cos t)\ge\sin(2t)\cos t .
\]

Since $|D_+D_-|\le |B|^2+|A|^2<5/4$ and $|U_j|\le Pe^{3/8}<9\tau/5$,
\eqref{sh:geom}--\eqref{sh:perturb} give
\[
 \left|\frac{e^{(U_j-B+1)\omega+\mathcal R_j}}{L_*\sqrt{1+U_j}}\right|
 \le\sqrt2 e^{14/15+1/(5N)}<4.
\]
Since $P\ge\tau$, $b-2\le b^2/8<3M/8$ and $N/k\ge1-1/(2M)$,
the other terms in \eqref{sh:ij} multiplied by $N/L_*$ total at most
\[
 4(b-2)N e^{-N\sin^2(2t)}\le\tfrac32 k^2e^{-(9-63/(2M))k/M}<4/3 .
\]
Indeed \eqref{eq:heightcut} gives $M\ge M_k$ and
$k/M\ge\log k/\log M_k$ since $r/\log r$ increases for $r\ge6$.
On $6\le r\le50$, $9-63/(2r)>2\log r+\log(9/8)$ by concavity in
$\log r$ and the endpoint values.

Thus the left side of \eqref{hh:ctab} with $\mathcal R_s$ in place of $\mathcal R$ is bounded by $4/9+4/3<9/5$ throughout
$|\chi-\chi_0|\le\epsilon$, including $\tau=0$ by \eqref{sh:f}.

\subsubsection{Bounds on the scalar parameters}\label{hh:parameters}
It remains to prove \eqref{hh:ctab} for $b=2$ and for $3\le b\le11$
with $\sqrt u\ge3/20$, taking $\Lambda\ge R_k$ and $\epsilon=1/k$.
Use \eqref{eq:manyrange} and \eqref{eq:manyfit} with the degrees in
Lemma~\ref{lem:manycorrection}. For $g=m\sqrt v$ as in \eqref{eq:scaledMany},
use $gD_j=gB+ijgA$, $gW_j=gD_j-g$ for $j=\pm1$.
Compute the reciprocal in \eqref{hh:T} as
\begin{equation}\label{eq:recipK}
 \frac1K=\frac{2\delta^2g^2}{11\delta^2g^2+
 u^{(5-b)_+}\big(7(g^2+(g\tau)^2)-12\delta^2g^2\big)} .
\end{equation}
Use \eqref{eq:arcdirection}, \eqref{eq:atanI} and \eqref{eq:scaledChi}
with $|d_1|=\sqrt{\tau/|D|}$,
$\omega_0=\mathcal I((A/B)^2)/B$ by \eqref{eq:Zint}
and $\psi_0=2\tan\psi_0\,\mathcal I(\tan^2\psi_0)$ using \eqref{eq:phasegeom}.
In \eqref{eq:ampChoice} use $\omega_*=1/((K+1/2)|A|)$.
Factor out powers of $d_1$ before taking moduli and use
\eqref{hh:pmul} and \eqref{hh:recip} with complex coefficients.
Lemma~\ref{lem:mob} applies with $\lambda_0=11r^2/2$ and $H_\pm<1/2$.

By \eqref{param} and \eqref{mid:end}, $P/\tau=|f_b|$ and
$\varphi_e=\sigma(\I h_e+\psi_0-j(\delta-a))$.
Use $|x_f-x_e|^+$ in \eqref{hh:rect}. For real $x'$, \eqref{hh:geo},
\eqref{hh:height} and \eqref{eq:phasegeom} give
\[
 \frac{H_*-x'Y_0}\tau=\frac{(X_0^2-y^2)/X_0-x'}{u+vm^2},\qquad
 \cos(3\delta-\psi_0)=\frac{\R(e^{-3i\delta}B\sin\xi)}{|B\sin\xi|}.
\]
In \eqref{mid:slope} and \eqref{hh:vert} we get $\varphi_e<\varphi_*$, $Q_e>0$
and a positive denominator at $N=11/2$, where the bound is largest.
All rays give $\lambda,\ell>0$, $Z_*>3/2$ in \eqref{mid:other}
and the horizontal segments give $A_e,A_f>3/2$ in \eqref{hh:rect}.

For each $j=\pm1$ bound $N|E_j|$ by $11/2$ times the right side of
\eqref{eq:mobestimate} plus, for each $\sigma=\pm1$, the bounds
\eqref{hh:vert} at $N=11/2$ and \eqref{hh:rect}.
For $b\ge3$ bound $NE$ by \eqref{hh:sectab}.
Factor $K$ out of both alternatives in \eqref{mid:other} for $Z_*$
using \eqref{eq:recipK}. For the path bounds use $|d_1|$,
the denominator of \eqref{hh:vert}, $1/K$ and $1/(Q(x_*+2\delta))$
as positive variables. Each bound is a sum or maximum of log-convex
functions $e^x\prod_i y_i^{-p_i}$ with $y_i>0$, $p_i\ge0$.
Combine these with the polynomial bounds for \eqref{eq:mobestimate}
in $N$ times \eqref{hh:rouche}. Apply \eqref{eq:ratioBern} at a common
Bernstein index and maximize only after summation.
For each $b$ the resulting upper bound for $N$ times the right
side of \eqref{hh:rouche} is below $9/5$, proving \eqref{hh:ctab}.\hfill$\square$

\subsection{Proof of Lemma~\ref{lem:intercomparison}}\label{sec:periods}
Take $\Lambda_0\le\Lambda\le R_k$, $k\ge100$ and $|\chi-\chi_0|\le4/k$.
Use $d=|\rho|$ from \eqref{eq:liftvars} and $z,H$ from \eqref{eq:earlyRed}.
By \eqref{eq:smallscale},
\begin{equation}\label{eq:thin}
 n\ge199k/200,\qquad nd^2\ge(199/200)\Lambda,\qquad d\le4/15 .
\end{equation}
For $\tau\le1/7$ we have $b\ge3$ by \eqref{eq:thin}. Also
$u=\R z\le\tau^2+|z|^2|H|<9/400$ by \eqref{redprof}, since
$|H|\le1/30$ by \eqref{shortV} and $|z|\le(30/29)\tau$.
Thus Section~\ref{sec:smallheat}
gives \eqref{hh:ctab} for $\mathcal R_s$ on $|\chi-\chi_0|\le4/k$,
with $9/5<2N\sin(4/k)$.

For $\tau\ge1/7$ the quadratic term at each saddle already gives
decay in the vertical direction. For each $\sigma=\pm1$ write
$V=W_\sigma/s=c+i\sigma\lambda$ with $c,\lambda\in\mathbb R$
and let $L=D_\sigma/s=V+1/s$ as in \eqref{eq:saddlepars}.
From \eqref{shortV} and \eqref{eq:thin},
\begin{equation}\label{eq:periodV}
 c>7/10,\qquad \frac{13d^2}{15\delta}\le \lambda \le\frac{17d^2}{15\delta}<\frac13,
 \qquad |V|\le |L|\le25/3 .
\end{equation}
Indeed $|c-1|\le d\sqrt{1+d^2/4}$ by Cauchy--Schwarz and $\tau \lambda <1/2$.
By \eqref{eq:scaledChi} and \eqref{eq:smallUbound},
\begin{equation}\label{eq:periodomega}
 |\omega|\le \frac35+\frac1{5\tau}\le\min(2,\sqrt{|L|},2/\delta) .
\end{equation}
Here $\delta/\tau\le(4/15)\sqrt{50}<2$, with $\tau>11$ at $b=1$, and
\[
 |\omega_0|\le\frac{1}{2|B|(1-|\kappa|^2)}+\frac{(n-N)\delta}{|A|},
 \quad |\omega-\omega_0|=\frac{|\mathcal U-\mathcal U_0|}{\tau},\quad
 |L|\ge\max(7/10,1/\tau-1/3).
\]

Since $p_j e^{-w-2i\delta}=p_{j-2}e^{-w}$ by \eqref{hh:eq}, vertical translations let us
sum the contributions of successive frequencies geometrically.
For $j=1,3,\ldots,2b-1$ in \eqref{hh:int} take the segments
\[
 w=W_\sigma+i\sigma(\Delta+h),\quad |h|\le\pi,\qquad
 \Delta\in 2\delta\mathbb Z_{\ge0},\quad \Delta\equiv(\sigma j-1)\delta\pmod{2\pi}.
\]
For each $j$ and sign the segments form a ray. Join the initial points by
$w=B-1+i(j\delta-\pi)+it\xi$, taking $t$ from $1$ to $-1$.
Orient the contour from the lower ray to the upper ray.
Since $p_j e^{-w}=W_\sigma e^{-i\sigma h}$ on the rays, \eqref{mid:stationary}
and \eqref{mid:sigma} give
\begin{equation}\label{eq:periodloss}
 \mathcal D(w)=\lambda \Delta+c(1-\cos h)+\lambda (h-\sin h).
\end{equation}
Upon dividing by $e^{i(\sigma-j)n\delta+i\sigma\chi}/\sqrt{D_\sigma}$ the integrand in \eqref{hh:int} has modulus
\[
 \sqrt{\frac{n|L|}{2\pi}}\,
 e^{-n\mathcal D-\sigma(\Delta+h)\I\omega}\dd h .
\]
As $j$ varies, each $\Delta$ occurs once for each sign. By \eqref{eq:thin},
\eqref{eq:periodV} and \eqref{eq:heightcut},
$n\delta\lambda\ge13nd^2/15\ge(5/4)\log k$.
By \eqref{eq:periodomega} each step $2\delta$ costs a factor at most
$e^{4-2n\delta\lambda}\le e^4k^{-5/2}<1/(16k)$.
This gives the decay required in Lemma~\ref{lem:gaussian}.

Let $h_0=4/5$. For $|h|\le h_0$, Taylor's formula in
\eqref{eq:periodloss} gives $\mathcal D-\lambda \Delta\ge h^2/4$.
For $h_0\le|h|\le\pi$, the minimum of
$7(1-\cos h)/10-(|h|-\sin|h|)/3$ is at an endpoint, so
$\mathcal D-\lambda \Delta-2\pi/n>3/25$.
Integrating at $\Delta=0$ gives an absolute bound
$\sqrt{2|L|}e^{4/n}+8\sqrt n e^{-3n/25}<9/2$.
For each sign the sum over $\Delta>0$ in this normalization is below $1/(3k)$.

On each joining segment the endpoint values of $\mathcal D$ exceed $7/5-\pi/3$ and
$\partial_t^2\mathcal D\le|\xi|^2\max_\pm|W_\pm/s|<1/9$
since $\I(\xi^2)\le0$ and $|e^{-w}|$ is largest at an endpoint.
Thus $\mathcal D>1/4$ by comparison with the chord.
After division by $L_*$ all $b<2\sqrt k$ segments together cost
at most $3k e^{7-n/4}<1/(100k)$.

For $\Delta=0$ rotate $[-h_0,h_0]$ to argument $-\arg L/2$ so that $Lh^2\ge0$.
On the joining circular arcs $|V|\le10c/9$ by \eqref{eq:periodV}, so
\[
 \mathcal D-2h_0/n\ge
 ch_0^2/2-|V|(e^{h_0}-1-h_0-h_0^2/2)-2h_0/n>3/25 .
\]
The arcs and the portions $h_0\le|h|\le\pi$ together contribute less than
$8\sqrt n e^{-3n/25}<1/(16k)$.
With $x=\sqrt{nL}\,h$ and $Y=h_0\sqrt{|L|}\in[2/3,5/2]$, the normalized integral is
\[
 \int_{|x|\le Y\sqrt n} e^{P(x)}\frac{e^{-x^2/2}}{\sqrt{2\pi}}\dd x,\qquad
 P=i\sigma\omega h+nV(e^{-i\sigma h}-1+i\sigma h+h^2/2).
\]
Let $r=|x|/(Y\sqrt n)\le1$ and write $P=P_e+P_o$ for its even and odd parts.
By \eqref{eq:periodV} and \eqref{eq:periodomega},
$n|Vh^2|\le x^2$ and $|\omega|\le\sqrt{|L|}$. Hence
$|P_e|\le r^2 x^2/36$ and $|P_o|\le r(Y+5x^2/36)$
by the series for $\cosh,\sinh$ at $h_0=4/5$. The even part of $e^P$ is $e^{P_e}\cosh P_o$, and
\[
 |e^{P_e}\cosh P_o-1|\le
 r^2(e^{x^2/36}\cosh(Y+5x^2/36)-1)
\]
by nonnegative coefficients. Using $\int_\mathbb R x^2e^{-x^2/3}\dd x/\sqrt{2\pi}=(3/2)^{3/2}<2$,
the integral differs from $1$ by at most
\[
 \frac{e^Y+e^{-Y}/2-1}{nY^2}+e^{-nY^2/2}<\frac{14}{5n}
\]
by convexity of the quotient from its Laurent series.
Including the arcs and the portions $h_0\le|h|\le\pi$ gives an error below $3/k$ per sign.

For $b\ge2$, \eqref{psiFourier}, \eqref{eq:Gtheta} and \eqref{eq:boundaryscale}
show that $j\mapsto j+2b$ preserves $\gamma_j e^{-ij\delta n}$.
Thus the two leading terms give the sine by \eqref{hh:chi}, and \eqref{eq:oneSine} gives
\begin{equation*}
 |\mathcal R|
 <\frac{2e^{4/k}}k(3+1/3)+\frac1{100k}<2\sin(4/k).\tag*{$\square$}
\end{equation*}

\section{A degenerate saddle point}\label{cusp2}
Let $k\ge6$, $q=-e^{-i\theta}$ and $N=k-1/2$ as in \eqref{eq:halfarg}. In \eqref{eq:boundaryscale}
take $b=2$, $\delta=\pi/2$, $n=N$, $\tau=N\theta$ and $s=i\tau$.
By conjugation take $\tau\ge0$. Use $A=a+iy$, $X_0=\R B$, $D_+=u+iv$
and $\tau_c$ from \eqref{param}, \eqref{hh:geo} and \eqref{eq:cuspvars}.
For $\chi\in\mathbb C$ let $kX=Nf_2(s)e^{B\chi/(N\delta)}$
as in \eqref{eq:selchi}.

\begin{proposition}\label{p:cusp}
On $0\le\tau\le2/5$, \eqref{eq:selzero} has a continuous solution $X$ satisfying
\begin{equation}\label{eq:cuspmeasure}
 -\frac13<\R(B\chi)<\frac35,\qquad
 |\chi|\le\begin{cases}
 6/25 & 0\le\tau\le3/16,\\
 (N/7)^{1/3} & 3/16<\tau\le2/5 .
 \end{cases}
\end{equation}
\end{proposition}

Throughout this interval $k\theta<1$, so $\Lambda>k\pi^2/8>R_k$ by
\eqref{eq:latticepars} and \eqref{eq:heightcut}.
For $\tau>0$ take $\omega=\chi/A$ in \eqref{hh:int}. By \eqref{psiFourier}
and \eqref{eq:Gtheta}, $\gamma_{\pm1}=\pm1$. Hence \eqref{mid:sum} gives
\begin{equation}\label{eq:b2zero}
 \mathcal Z_\pm=e^{\mp i\chi}I_{\pm1},\qquad
 H_k(kX,q)=0\quad\Longleftrightarrow\quad e^{2i\chi}\mathcal Z_+=\mathcal Z_- .
\end{equation}
At $\tau_c$, \eqref{eq:pre2} gives $D_+=0$.
To replace $\log D_+$ in \eqref{eq:phasecenter}, we use a cubic approximation
near $\tau_c$. For $0\le\tau\le3/16$ let $M=D_+$ and $R=1/25$.
For $3/16\le\tau\le2/5$ let
\begin{align}
 Z&=\frac{D_+}{2D_+-5},\quad c=\frac{12+11Z}{144},\quad
 d=\frac{9+35Z}{2160},\quad\beta=1-D_++6D_+c,\label{mid:cz}\\
 h&=(\tau/N)^{1/3},\qquad \epsilon=h(i/\beta)^{1/3},\qquad
 p=D_+/(\beta\epsilon),\label{mid:epsilon}\\
 H(p)&=p+\frac1{2(1+p+p^2)},\qquad M=\beta\epsilon H(p),\qquad R=1/3 .
 \label{mid:cubicH}
\end{align}
On each interval use the disk with center and radius given by
\begin{equation}\label{eq:b2center}
 \chi_{\mathrm c}=\frac{\log M-\log D_-}{4i},\qquad
 |\chi-\chi_{\mathrm c}|<R .
\end{equation}

\begin{lemma}\label{lem:b2disk}
The disks vary continuously on their respective intervals. At $\tau=3/16$
the first disk lies in the second. The bounds \eqref{eq:cuspmeasure} hold
in \eqref{eq:b2center}, using the first disk at $\tau=3/16$.
\end{lemma}
\begin{lemma}\label{lem:b2gauss}
For $\tau>0$ both $\mathcal Z_\pm$ are nonzero on each closed disk $|\chi-\chi_{\mathrm c}|\le R$ and
\begin{equation}\label{eq:b2rouche}
 \left|\log(e^{2i\chi_{\mathrm c}}\mathcal Z_+/\mathcal Z_-)\right|<2R .
\end{equation}
\end{lemma}
\begin{proof}[Proof of Proposition~\ref{p:cusp}]
For $\tau>0$, \eqref{hh:factor} gives holomorphy of $\mathcal Z_\pm$ in $\chi$.
By Lemma~\ref{lem:b2gauss} and \eqref{eq:b2rouche}, \eqref{eq:b2zero} is equivalent on each disk to
\[
 2i(\chi-\chi_{\mathrm c})+\log(e^{2i\chi_{\mathrm c}}\mathcal Z_+/\mathcal Z_-)=0,
\]
since the left side has modulus below $4R<2\pi$. The logarithm is holomorphic and smaller than the linear term on the circle.
Thus \roc's theorem gives one simple zero per disk. By Lemma~\ref{lem:b2disk}
it varies continuously, agrees on the two disks at $3/16$ by inclusion,
and satisfies \eqref{eq:cuspmeasure}. Also $|B\chi|/(N\delta)\le|\chi|/(N\delta)<1$
by \eqref{eq:twoX}, so \eqref{eq:selchi} and \eqref{posfb} give $X\notin(-\infty,0]$.

At $\tau=0$, \eqref{param}, \eqref{eq:pre2} and \eqref{eq:b2center} give
$\chi_{\mathrm c}=0$ and $kX=N\delta e^{\chi/(N\delta)}$.
By \eqref{Fdef}, $F(z,-1)=\cos z+\sin z$, so \eqref{normalized} gives
a simple zero at $\chi=0$. By \roc's theorem a zero tends to $0$ as
$\tau\downarrow0$. Uniqueness in the first disk gives continuity at $0$.
\end{proof}

\subsection{Proof of Lemma~\ref{lem:b2disk}}\label{sec:b2post}
For $0\le\tau\le3/16$, \eqref{eq:pre2} gives $y<1/3$ and $B>8/9$,
since $y(1-y\tanh y)>3\pi/32$ at $y=1/3$. Hence \eqref{eq:b2center} gives
\begin{equation}\label{eq:b2smallcenter}
 \chi_{\mathrm c}=\tfrac i2\operatorname{arctanh}(y/B),\qquad
 |\chi_{\mathrm c}|\le y,\quad |\chi_{\mathrm c}|<1/5 .
\end{equation}
Thus $|\R(B\chi)|\le|\chi|<6/25$ on the first disk.
We now take $3/16\le\tau\le2/5$.

\subsubsection{The factor replacing \texorpdfstring{$D_+$}{D+}}
Let $\vartheta=\arctan 3$, $x=|p|$ and $Q=1+p+p^2$. By \eqref{mid:cubicH},
\begin{equation}\label{eq:b2Hderiv}
 H=p+\frac1{2Q},\qquad 1-\frac{pH'}H=\frac{Q+p(1+2p)}{Q(2pQ+1)} .
\end{equation}
We claim
\begin{align}
 |H-p|&\le\tfrac12 &&(|\arg p|\le\vartheta),\label{eq:Hd}\\
 |1-pH'/H|\le1,\qquad -\pi/6&\le\arg H\le0
 &&(\arg p=-\pi/6),\label{mid:preH}\\
 |1-pH'/H|\le\tfrac43,\qquad \I H&\ge\tfrac25\I p,\qquad
 \arg H\le\arg p+\tfrac18
 &&(0\le\arg p\le\vartheta).\label{mid:postH}
\end{align}
On the rays $\arg p=-\pi/6,\vartheta$, use \eqref{eq:b2Hderiv} to square the modulus bounds
and test each endpoint $\alpha$ of the angle bounds by the sign of
$\I(e^{-i\alpha}H)$, replacing $1/8$ by $\arctan(1/8)$.
After clearing denominators, all differences have nonnegative coefficients
in \eqref{bstar} on $[0,1]$ with $M$ equal to the polynomial degree,
and in powers of $x-1$ for $x\ge1$. As $H-p=O(p^{-2})$ and $H>0$ for $p>0$,
the maximum principle applied to $\I(2p/5-H)$ gives
$\I H\ge 2\I p/5$ in the upper sector.
Thus $H$ has no zeros there or in the reflected sector. Apply the
maximum principle to $\arg(H/p)$ in the upper sector and to
$|1-pH'/H|,|H-p|$ in the union of both sectors, using $H(0)=1/2$.

For $3/16\le\tau\le\tau_c$, \eqref{eq:pre2} and \eqref{mid:cz}--\eqref{mid:epsilon} give
\begin{equation}\label{mid:precubic}
\begin{gathered}
 21/64<y\le y_c,\quad 0\le D_+<4/7,\quad -4/27< Z\le0,\quad \beta>2/3,\\
 1/14<c\le1/12,\quad 0<d\le1/240,\quad p\in e^{-i\pi/6}[0,\infty) .
\end{gathered}
\end{equation}
For $\tau_c<\tau\le2/5$, \eqref{eq:y2post} and \eqref{eq:v2post} give
$25+5v^2/2\le|2D_+-5|^2<27$. Hence
\begin{equation}\label{eq:b2Zpost}
 |Z|<1/6,\qquad \frac3{50}\le\frac{\R Z}{v^2}\le\frac1{14},\qquad
 \frac5{27}\le-\frac{\I Z}v=\frac5{|2D_+-5|^2}\le\frac15 .
\end{equation}
Substitution in \eqref{mid:cz} gives
\begin{equation}\label{eq:boundsb2}
 \begin{gathered}
 1/12\le\R c\le |c|<4/45,\quad |\I c|<1/72,\quad |d|<1/168,\\
 1\le\R\beta\le|\beta|<23/20,\qquad
 v/3\le-\I\beta/\R\beta\le v/2-v^3/30 .
 \end{gathered}
\end{equation}
By \eqref{mid:epsilon}, \eqref{eq:v2post} and \eqref{eq:boundsb2},
\begin{equation}\label{mid:argp}
 \pi/3\le\arg p\le\pi/3-\arctan(v/15)+\tfrac23\arctan(v/2-v^3/30)<\vartheta ,
\end{equation}
since $\arg p=\pi/3-\arctan(u/v)-2\arg(\beta)/3$
and the upper bound increases up to $v=27/32$.
By \eqref{mid:preH}--\eqref{mid:postH}, \eqref{mid:precubic}
and \eqref{eq:boundsb2}--\eqref{mid:argp},
$0\le\arg(\beta\epsilon)+\arg H<\pi$. Thus \eqref{mid:cubicH}--\eqref{eq:b2center} give
\begin{equation}\label{eq:b2centerr}
 e^{2i\chi_{\mathrm c}}\sqrt{D_-}=\sqrt M=\sqrt{\beta\epsilon}\sqrt{H(p)} .
\end{equation}
Thus $\chi_{\mathrm c}$ is continuous, including at $p=0$.
At $\tau=3/16$, \eqref{eq:pre2}, \eqref{mid:cz} and \eqref{mid:precubic} give
$D_+=B-y>5/9$ and $0<\beta<1$. Since $h<1/3$,
$|p|>1$ by \eqref{mid:epsilon}. Thus \eqref{mid:cubicH} and \eqref{eq:Hd} give
$|M/D_+-1|\le1/(2|p|)<1/2$. By \eqref{eq:b2center} the centers are at distance
$\tfrac14|\log(M/D_+)|\le\tfrac14\log 2<1/3-1/25$, proving inclusion.

\subsubsection{The size of the disk}
For $|\chi-\chi_{\mathrm c}|\le R$ we claim
\begin{equation}\label{eq:pretab}
 (|\epsilon|,h|\omega|,|\epsilon\omega|,|D_+/\beta|)
 \le\begin{cases}
 (3/8,13/25,3/5,6/7)& \tau\le\tau_c,\\
 (1/\sqrt6,12/25,12/25,10/13)& \tau>\tau_c.
 \end{cases}
\end{equation}
By \eqref{eq:selchi} and \eqref{mid:epsilon}, this implies
$|\chi|^6/N^2\le\delta^3\tau(h|\omega|)^6<1/49$, since
$|A|^2\le\delta\tau$ by \eqref{eq:pre2} and \eqref{eq:u2post},
and $\tau_c<21/80$ by \eqref{mid:critical}.

Let $*$ denote evaluation at $N=11/2$ and $\lambda=h/h_*$.
For fixed $\tau$, \eqref{mid:epsilon}--\eqref{eq:b2center} give
$\epsilon=\lambda\epsilon_*$, $p=p_*/\lambda$ and
$4ih\partial_h\chi_{\mathrm c}=1-pH'/H$. Integrating
\eqref{mid:preH}--\eqref{mid:postH} gives
\begin{equation}\label{eq:b2scale}
 G=\begin{cases}1/4&\tau\le\tau_c,\\1/3&\tau>\tau_c,\end{cases}
 \qquad |\chi_{\mathrm c}-\chi_{\mathrm c,*}|\le-G\log\lambda .
\end{equation}
Since $G\le R$ and $-\lambda\log\lambda\le1-\lambda$,
$\lambda|\chi|\le|\chi_{\mathrm c,*}|+R$.
Thus it suffices to prove \eqref{eq:pretab} at $N=11/2$.
Apply Section~\ref{scalarrules} with complex coefficients and convexity
as in \eqref{eq:ratioBern}, on $21/64\le y\le16/25$ in \eqref{eq:pre2}
and $0\le a\le13/32$ in \eqref{eq:cuspimplicit}, \eqref{eq:yiter}
and \eqref{eq:u2post}. By \eqref{eq:b2center} bound $h_*|\omega|$ by
$|h_*\chi_{\mathrm c,*}/A|+R|h_*/A|$.
For $|\epsilon_*\omega|=h_*|\omega|/|\beta|^{1/3}$ use
\eqref{mid:precubic} and \eqref{eq:boundsb2}.
In \eqref{mid:epsilon}--\eqref{eq:b2center} use $M=D_++\beta\epsilon/(2Q)$.
For $f=\tau/N,s/(N\beta)$ or $M/D_-$, write $f=(P,e)$ as in \eqref{eq:norms}.
Let $P_0$ be the constant Chebyshev coefficient and $r=(f-P_0)/(f+P_0)$.
Since $|\arg P_0|<2\pi/3$ and $|\arg(f/P_0)|\le2\arctan |r|^+<\pi/3$ by
$|r|^+<1/\sqrt3$, the principal logarithm satisfies
$\log f=\log P_0+2\operatorname{arctanh}r$.
Replace $2\operatorname{arctanh}r$ by $2\sum_{j=0}^3r^{2j+1}/(2j+1)$
with error at most $(|r|^+)^9/3$. Use $f^{1/3}=\exp((\log f)/3)$.

\subsubsection{The modulus bound}\label{cuspBounds}
It remains to bound $\R(B\chi)$ on the second disk.
Let $t=a/y$ and $r=|D_-|/|M|$. By \eqref{hh:geo} and \eqref{eq:b2center},
\begin{equation}\label{eq:b2real}
 4\R(B\chi_{\mathrm c})=X_0(\arg M-\arg D_--t\log r),\qquad
 |\R(B(\chi-\chi_{\mathrm c}))|\le |B|/3.
\end{equation}
Up to $\tau_c$, \eqref{eq:pre2}, \eqref{mid:precubic} and \eqref{mid:preH} give
$t=0$, $0<B<1$, $D_->0$ and $0\le\arg M\le\pi/6$. Thus
$-1/3<\R(B\chi)<1/3+\pi/24<3/5$.

After $\tau_c$, \eqref{eq:y2post}--\eqref{eq:v2post} give
$t<2/3$, $X_0<5/7$, $|B|<6/7$ and $0\le\arg D_-<1/30$.
By \eqref{eq:Hd}, \eqref{eq:boundsb2} and \eqref{eq:pretab},
$|M|\le|D_+|+|\beta\epsilon|/2<|D_-|$, so $r>1$. By \eqref{hh:geo},
\[
 |D_+|^2-t^2|D_-|^2=(1-t^4)(X_0-y)^2\ge0 .
\]
Hence \eqref{mid:epsilon}--\eqref{mid:cubicH}, \eqref{mid:postH} and \eqref{mid:argp} give
\[
 \arg H\ge\frac{\I H}{|H|}
 \ge\frac{2|D_+|\sin(\arg p)}{5|M|}\ge tr/3 .
\]
Since \eqref{eq:boundsb2} gives $\arg(\beta\epsilon)\ge\pi/6-v/3>1/5$
and $r/3-\log r\ge1-\log3$, \eqref{mid:postH} yields
\[
 0<\arg M-\arg D_--t\log r
 \le\arg M\le\arg D_++1/8\le\pi/2+1/8 .
\]
Now \eqref{eq:b2real} gives $-2/7<\R(B\chi)<(5/28)(\pi/2+1/8)+2/7<3/5$.\hfill$\square$

\subsection{Proof of Lemma~\ref{lem:b2gauss}}\label{sec:b2heat}
For $0<\tau\le3/16$, \eqref{eq:saddlepars} and \eqref{eq:pre2} give
$|W_\pm|\le y+y\tanh y<4/9$ and $\kappa=y/\tau\ge\delta$.
In Lemma~\ref{lem:tree} take $P=W_\pm e^{W_\pm}$ and
$\lambda=\chi/\kappa=s\omega$. By \eqref{eq:b2smallcenter},
$\chi_{\mathrm c}/\kappa$ lies between $s/2$ and $s$. Thus on \eqref{eq:b2center},
$|\lambda-cs|\le\tau/2+R/\delta<\tau/2+1/30$ for $1/2\le c\le1$.
Let $X_*=|P|e^{1/(30N)}$. By \eqref{hh:height}, $|P|=|W_+e^{W_+}|$, so
\[
 X_*\le \tfrac49 e^{-4/9+1/165}<\tfrac12 e^{-1/2},\qquad
 X_*/\tau\le\delta e^{1/165}/B<2 .
\]
By \eqref{eq:treeT}, $T(X_*)\le1/2$ and $DT(X_*)/\tau\le4\sqrt e$.
Since $W_\pm=-T(-P)$, the terms $Ng(W_\pm)/s+\omega W_\pm$ in
\eqref{eq:treeHeat} cancel the saddle exponents in \eqref{hh:factor}
by \eqref{mid:stationary}. Denoting the two remainders by $\mathcal R_\pm$,
we obtain from \eqref{eq:treeErr}
\[
 \sqrt{D_\pm}\,\mathcal Z_\pm=e^{-s\omega^2/(2N)+\mathcal R_\pm},\qquad
 N|\mathcal R_\pm|\le 2\sqrt e\,((\tau/2+1/30)^2+\tau^2/3)<1/10 .
\]
By \eqref{eq:b2center}, $e^{2i\chi_{\mathrm c}}=\sqrt{D_+/D_-}$.
Thus the logarithm in \eqref{eq:b2rouche} is $\mathcal R_+-\mathcal R_-$,
of modulus below $2R$.

For $3/16\le\tau\le2/5$ take $W=W_\pm$ and let $w=W+\Delta$ in \eqref{hh:int}.
Using \eqref{hh:eq} and \eqref{mid:stationary} with the contour ends in
\eqref{eq:boundaryGaussian} gives
\begin{align}
 K(\Delta)&=\Delta^2/2+W(e^{-\Delta}-1+\Delta),\label{mid:Kheat}\\
 \mathcal Z_\pm&=\frac{\sqrt{N/s}}{i\sqrt{2\pi}}
       \int_{\Gamma_{\pm1}-W_\pm} \exp\bigg(\frac Ns K(\Delta)+\omega\Delta\bigg)\,\dd\Delta .
 \label{eq:b2bigint}
\end{align}
By \eqref{mid:Kheat}, $K''(0)=D_\pm$. When $D_+=0$, $K'''(0)=1$,
so we retain the cubic term at $W_+$.
\subsubsection{The Gaussian approximation at \texorpdfstring{$W_-$}{W-}}
Let $W=W_-=D_--1$ and $d_-=i\sqrt{s/(ND_-)}$.
Since $y(1-\tanh y)$ increases up to $y_c$,
\eqref{eq:pre2}--\eqref{eq:u2post}, \eqref{eq:uratio} and \eqref{mid:precubic} give
\begin{equation}\label{eq:b2minus}
 11/9<|D_-|<27/20,\qquad 0\le\arg D_-<1/40,\qquad |W|^2<1/8.
\end{equation}
By \eqref{mid:critical} and \eqref{mid:epsilon}, $h<4/11$ up to $\tau_c$
and $h<3/7$ thereafter. Together with \eqref{eq:pretab} this gives
\begin{equation}\label{eq:b2minuswidth}
 |W/D_-|<4/15,\qquad |d_-|^2\le4/(55|D_-|)<1/16,\qquad |d_-\omega|<2/7.
\end{equation}
In \eqref{eq:b2bigint} take $\Delta=d_-t$ for $|t|\le2/|d_-|$.
After removing the standard Gaussian density from $\sqrt{D_-}\mathcal Z_-$,
\eqref{mid:Kheat} leaves the exponent
\[
 d_-\omega t-\frac W{D_-}\sum_{j\ge3}\frac{(-d_-)^{j-2}t^j}{j!}.
\]
For $\rho>0$ let
\[
 \mathcal B_{\rho}(t)=\frac4{15\rho^2}(e^{\rho t}-1-\rho t-(\rho t)^2/2)
 \le t^2/6\qquad(|\rho t|\le2).
\]
By \eqref{eq:b2minuswidth}, $e^{2t/7+\mathcal B_{|d_-|}(t)}$ majorizes the
exponential coefficientwise. For $x=\mathcal B_{|d_-|}(t)$, convexity in
Taylor's integral remainder gives $e^x\le1+x+x^2(2+e^{t^2/6})/6$.
The even coefficients increase
with $|d_-|$. Let $V=\mathcal B_{1/4}(t)$ and use variance $1$ in \eqref{eq:gaussianmean}. On $|t|\le2/|d_-|$ the odd terms integrate to
zero. The integral of the remaining terms after removing the constant
is bounded in modulus by
\begin{equation}\label{eq:b2moment}
 \langle e^{2t/7}(1+V+V^2(2+e^{t^2/6})/6)\rangle_1-1<59/1000
\end{equation}
by differentiating $\langle e^{at+\lambda t^2/2}\rangle_1=e^{a^2/(2-2\lambda)}/\sqrt{1-\lambda}$
for $a\in\mathbb R$ and $\lambda<1$.

Write $2d_-/|d_-|=-x_0+iy_0$, so $11/8<x_0,y_0<3/2$ by \eqref{eq:b2minus}.
Continue along $\Delta=\mp x_0\pm it$, $t\ge y_0$. By \eqref{mid:Kheat},
\[
 -\I K\ge t-\tfrac85\mathbf1_{t\ge\pi}.
\]
On the upper end use $\sin t\ge0$ and $e^{x_0}\cos t\le1+x_0$
up to $\pi$, then $|W|e^{x_0}<8/5$. On the lower end use
$-\I K\ge x_0t-|W|(1/2+e^{-x_0})$.
By \eqref{mid:epsilon} and \eqref{eq:pretab}, $h^3|\omega|<1/11$, so
$-\I K-h^3|\omega|(x_0+t)>t/5+1/3$.
The Gaussian mass on $|t|>2/|d_-|\ge8$ is below $10^{-12}$.
Adding the two vertical rays in $\sqrt{D_-}\mathcal Z_-$ gives a total tail bound
\[
 10^{-12}+\frac2{|d_-|\sqrt{2\pi}}\int_{y_0}^\infty e^{-(t/5+1/3)/h^3}\dd t
 \le10^{-12}+\frac{10h^3e^{-3/(5h^3)}}{|d_-|\sqrt{2\pi}}<10^{-3}.
\]
Combining this with \eqref{eq:b2moment} gives
\begin{equation}\label{eq:regularpart}
 |\sqrt{D_-}\,\mathcal Z_--1|<3/50 .
\end{equation}
\subsubsection{A logarithmic estimate for the cubic integral}\label{sec:tiltcubic}
Let $\Gamma_A$ run from infinity on the ray of argument $-\pi/3$ to zero
and out along the ray of argument $\pi/3$. For independent variables $p,w\in\mathbb C$ let $w_0=1/4$ and
\begin{equation}\label{mid:cubicJ}
 J(p,w)=\frac1{i\sqrt{2\pi}}\int_{\Gamma_A}
          \exp(t^3/6+pt^2/2+wt)\,\dd t,\qquad J_0(p)=J(p,w_0).
\end{equation}
Use $H$ from \eqref{mid:cubicH}, $Q=1+p+p^2$, $\vartheta=\arctan 3$ and $x=|p|$.
\begin{lemma}\label{lem:tiltcubic}
Choose the logarithm real at $(0,w_0)$ and include $p=0$ in both sectors. Then
\begin{equation}\label{eq:tiltlog}
 |\log(J(p,w)\sqrt{H(p)})|<
 \begin{cases}
 1/2&|\arg p|\le\pi/4,\quad |w-w_0|\le5/11,\\
 4/9&|\arg p|\le\vartheta,\quad |w-w_0|\le1/3 .
 \end{cases}
\end{equation}
\end{lemma}

\begin{proof}
Let $Y(z)=2^{1/3}\operatorname{Ai}(-2^{1/3}z)$. Substituting $t=\xi-p$
in \eqref{mid:cubicJ} and applying \cite[9.5.4]{DLMF} gives
\begin{equation}\label{eq:cubicAiry}
 J(p,w)=\sqrt{2\pi}\,e^{p^3/3-pw}Y(w-p^2/2).
\end{equation}
By $Y''(z)=-2zY(z)$ and \cite[9.2.1, 9.2.3--9.2.4]{DLMF},
\begin{equation}\label{eq:b2Yseries}
 Y(z)=\sum_{j\ge0} c_jz^j,\quad
 c_j=\frac{6^{(j+1)/3}}{3\Gamma((2-j)/3)}\ (j=0,1),\quad
 c_2=0,\quad c_{j+3}=\frac{-2c_j}{(j+2)(j+3)} .
\end{equation}
Bound $c_0,c_1$ by shifting the gamma arguments up by two and using
Stirling's bounds for $\log\Gamma$ through the inverse third and fifth powers
\cite[5.11.1, 5.11(ii)]{DLMF}.

By \eqref{eq:b2Yseries}, $Y(w_0)>0$. Near $p=0$ let
$L=\log(J_0\sqrt H)$ and $L_1=J_w(p,w_0)/J_0(p)$.
Write the zeros of $Y$ as $w_0+a_j>0$ \cite[9.9(i)]{DLMF} and let
$S_m=\sum_j a_j^{-m}$ for $m\ge2$. Since \eqref{eq:b2Yseries} gives
order $3/2$, Hadamard factorization \cite[Ch.~5, Theorem~5.1]{SS} and
\eqref{eq:cubicAiry} give
\begin{equation}\label{eq:b2Had}
 [z^m]\log J(p,w_0+z)=-\frac1m\sum_j(a_j+p^2/2)^{-m}\quad(m\ge2).
\end{equation}
At $p=0$, use $Y''=-2zY$ and \eqref{eq:b2Yseries} through $c_7$,
bounding each tail by the first omitted term in its residue class. This gives
\begin{equation}\label{eq:b2sums}
 S_2=1/2+L_1(0)^2<49/50,\qquad S_3=1-L_1(0)S_2<13/40 .
\end{equation}
Since $a_j>-1/4$ and $S_2<1$, every $a_j>1$.
In the two cases of \eqref{eq:tiltlog} let $(\rho,t)=(5/11,5/11),(1/3,5/9)$,
respectively. Then $\rho/|a_j+p^2/2|\le t/a_j<1$
since $\sin(2\vartheta)=3/5$. Thus $J$ has no zeros on the respective disks
and $L,L_1$ extend to the wider sector.
Let $P=S_2$ in the first case and $P=\sum_j|a_j+p^2/2|^{-2}$ in the second.
Since $S_m\le S_3^{m/3}$ for $m\ge3$, summing \eqref{eq:b2Had}
for $|z|\le\rho$ with $\lambda=tS_3^{1/3}$ gives
\begin{equation}\label{eq:airycenter}
 |\log(J(p,w_0+z)\sqrt H)|\le |L|+\rho|L_1|+\rho^2P/2-\log(1-\lambda)-\lambda-\lambda^2/2 .
\end{equation}
Both right sides are subharmonic on the wider sector and $P\le25/9$ there.
As $\R p\ge x/\sqrt{10}$, moving $\Gamma_A$ in \eqref{mid:cubicJ} to the imaginary
axis for $x>0$ and scaling by $x^{-1/2}$ gives $\sqrt p\,J_0\to1$ and $L_1\to0$
by dominated convergence. Thus $L\to0$ by continuation from the positive axis,
and in the second case $P\to0$ by dominated convergence.
The maximum principle and conjugation reduce both bounds to $\arg p=\vartheta$.
For $y=x^2/(2a_j)$ we have
$(1+5y/2)(1-8y/5+y^2)=1+5y(y-3/5)^2/2$.
Thus $P\le S_2+5x^2S_3/4$ in the second case.
On $[0,11/9]$ and $[11/9,2]$ apply Section~\ref{scalarrules} with $d_0=6$, complex coefficients
and $z=w_0-p^2/2$. Take the midpoints and half-widths
of the bounds on $c_0,c_1$ as values and errors.
For $Y(z),Y'(z)$ retain $j\le16$ in \eqref{eq:b2Yseries}.
In each residue class modulo $3$, bound the tail by $11/10$ times the first
omitted absolute term at $\|z\|$, since $\|z\|<9/4$.
By \eqref{eq:cubicAiry} and \eqref{eq:b2Hderiv}, use $L_1=(Y'-pY)/Y$ and
\[
 \tanh L=\frac{J_0^2(pQ+1/2)-Q}{J_0^2(pQ+1/2)+Q}.
\]
For $f=(B,e)$ among $\tanh L,L_1,x$, let $f_j=e+|B_j^*|/\binom{12}j$
with $M=12$ in \eqref{bstar}. We obtain $(\tanh L)_j<1$,
so $L=\operatorname{arctanh}(\tanh L)$ by continuation from $p=0$.
Take $P_j=S_2$ in the first case and $P_j=S_2+5x_j^2S_3/4$ in the second.
By \eqref{eq:b2sums} and \eqref{eq:ratioBern}, the right side of \eqref{eq:airycenter}
is bounded by
\[
 \max_{0\le j\le12}\{\operatorname{arctanh}((\tanh L)_j)+\rho(L_1)_j+\rho^2P_j/2\}
 -\log(1-\lambda)-\lambda-\lambda^2/2,
\]
which is below $1/2$ and $4/9$, respectively.

For $x\ge2$ on the same ray let $r=pL_1+1/4-1/(2p)$.
Differentiating \eqref{eq:cubicAiry} in $p$ gives
\begin{equation}\label{eq:b2Riccati}
 -(\log(J_0\sqrt p))'=r,\qquad
 r'=2p^2r+(r-1/4+1/p)^2+1/(4p^2).
\end{equation}
Reevaluating \eqref{eq:b2Yseries} for $Y,Y'$ at $x=2$ alone, with the same
truncation and tail bounds, gives $|r|<1/8$. Since
$|1/p-1/4|^2\le\min(1/4,1/16+1/x^2)$ and $2\cos(3\vartheta)<-3/2$,
\eqref{eq:b2Riccati} gives, while $|r|\le1/8$,
\[
 \partial_x|r|\le-\tfrac32x^2|r|+13/64+5/(4x^2).
\]
The right side is negative at $|r|=1/8$. Thus the inequality persists and
integrating after division by $x^2$ gives
\[
 \int_2^\infty|r|\dd x\le\tfrac23(1/32+13/128+5/96)<1/8.
\]
By \eqref{eq:b2Riccati}, \eqref{eq:b2Hderiv} and $|Q|^2\ge x^4-3x^2/5\ge9$,
$|L|\le1/8+\tfrac12\log(12/11)$.
Substitute $|L_1|\le(1/8+|1/(2p)-1/4|)/x<1/4$ and, in the second case,
$P\le25/9$ into \eqref{eq:airycenter} to obtain \eqref{eq:tiltlog}.
\end{proof}
\subsubsection{The cubic substitution}
Take $W=W_+$ in \eqref{mid:Kheat}. With $c,d,\beta$ from \eqref{mid:cz} let
\begin{equation}\label{eq:phicubic2}
 \phi(z)=z+cz^2+dz^3,\qquad 6[z^3]K(\phi(z))=\beta .
\end{equation}
The coefficients of $z^4,z^5$ in $K(\phi(z))$ vanish to second order at $D_+=0$.
By \eqref{mid:epsilon}, $z=\epsilon t$ gives
\begin{equation}\label{mid:RT}
 \mathcal R(z)=\frac{K(\phi(z))-D_+z^2/2-\beta z^3/6}{\beta},\qquad
 \frac Ns K(\phi(\epsilon t))=\frac{pt^2}2+\frac{t^3}6+
 \frac{\mathcal R(\epsilon t)}{\epsilon^3}.
\end{equation}
The prefactor in \eqref{eq:b2bigint} becomes
$\epsilon\sqrt{N/s}=(\beta\epsilon)^{-1/2}$.
Let
\begin{equation}\label{mid:tilt}
 \gamma=3d-2c^2,\quad
 w=\epsilon(2c+\omega),\quad \sigma=\epsilon^2(\omega c+\gamma).
\end{equation}
By \eqref{eq:phicubic2}, the linear and quadratic terms of
$\omega\phi(\epsilon t)+\log\phi'(\epsilon t)$ are $wt+\sigma t^2$.
By \eqref{eq:cubicAiry}, shifting the second argument gives
\begin{equation}\label{eq:b2shift}
 J(p+2\sigma,w)=e^{-2\sigma w+2p\sigma^2+8\sigma^3/3} J(p,w-2p\sigma-2\sigma^2).
\end{equation}
\begin{lemma}\label{lem:b2post}
For $|\chi-\chi_{\mathrm c}|\le R$,
\begin{equation}\label{eq:b2tiltbound}
 |w-2p\sigma-2\sigma^2-w_0|\le
 \begin{cases}
 5/11 & 3/16\le\tau\le\tau_c,\\
 1/3 & \tau_c<\tau\le2/5 .
 \end{cases}
\end{equation}
\end{lemma}
\begin{proof}
By \eqref{mid:cz} and \eqref{mid:tilt}, $51840\gamma=-72+1200Z-605Z^2$,
so $|\gamma|<1/175$ by \eqref{mid:precubic} and \eqref{eq:b2Zpost}.
Now \eqref{mid:epsilon}, \eqref{eq:pretab} and \eqref{mid:tilt} give
\begin{equation}\label{eq:b2coeff}
 (|w|,|\sigma|,2|p\sigma|)\le
 \begin{cases}
 (2/3,1/50,1/10)&\tau\le\tau_c,\\
 (5/9,1/54,1/14)&\tau>\tau_c .
 \end{cases}
\end{equation}
Use $\lambda=h/h_*$ and $G$ from \eqref{eq:b2scale}, with $*$ denoting $N=11/2$.
Let $V=\epsilon_*(1-2cD_+/\beta)/A$ and
$\mu=2\epsilon_*(c-D_+\gamma/\beta)+V\chi_{\mathrm c,*}$.
Then \eqref{mid:epsilon} and \eqref{mid:tilt} give
\[
 w-2p\sigma=\lambda\big(\mu+V(\chi-\chi_{\mathrm c,*})\big).
\]
Since $-\lambda\log\lambda-\lambda/2\le e^{-3/2}<1/4$ and
$-\lambda\log\lambda\le1-\lambda$, \eqref{eq:b2scale} and \eqref{eq:b2coeff} give
\[
 |w-2p\sigma-2\sigma^2-w_0|
 \le 1/800+|\lambda\mu-1/4|+|V|\big(\lambda R+G\min(1-\lambda,1/4+\lambda/2)\big).
\]
The right side is convex on each half of $[0,1]$,
so it suffices to check $\lambda=0,1/2,1$.
Apply \eqref{eq:ratioBern} to $\mu,V$ on the two intervals used for \eqref{eq:pretab}.
\end{proof}

\subsubsection{The cubic comparison at \texorpdfstring{$W_+$}{W+}}\label{sec:b2cubic}
With $W=W_+=D_+-1$, compare $(\beta\epsilon)^{1/2}\mathcal Z_+$ in
\eqref{eq:b2bigint} with $J(p+2\sigma,w)$ in \eqref{mid:cubicJ}.
Use $\Delta=\phi(\epsilon t)$ as in \eqref{mid:RT}. For both integrals take
\begin{equation}\label{mid:deform}
 \alpha=\begin{cases}\pi/3&\tau\le\tau_c,\\
 \pi/4+\tfrac12\arg p&\tau>\tau_c ,
 \end{cases}
 \qquad \arg t=\pi/3,\ -\alpha .
\end{equation}
The lower ray runs toward zero. After $\tau_c$ it satisfies $\R(pt^2)=0$ and
$5\pi/12\le\alpha\le\pi/4+\vartheta/2$ by \eqref{mid:argp}.
Thus $-\cos(3\alpha)/6>1/13$ and the rays are admissible for $J$.
Let $z=\epsilon t$ and $m=2/|\epsilon|$. For $\mathcal Z_+$ stop at $|t|=m$.
Let
\begin{equation}\label{mid:EU}
\begin{aligned}
 E&=t^3/6+(p/2+\sigma)t^2+wt,\\
 U&=\mathcal R(z)/\epsilon^3+\omega dz^3+\log\phi'(z)-2cz-\gamma z^2 .
\end{aligned}
\end{equation}

By \eqref{mid:RT} and \eqref{mid:tilt}, the integrands apart from $\dd t/(i\sqrt{2\pi})$
are $e^{E+U}$ and $e^E$, respectively.
By \eqref{mid:epsilon}, \eqref{eq:boundsb2} and \eqref{mid:deform}, the lower
angle after $\tau_c$ is $-\pi/4+\tfrac12\arctan(u/v)$. Thus
\begin{equation}\label{eq:b2angles}
 90^\circ\le\arg z\le98^\circ\quad(\text{upper ray}),\qquad
 -45^\circ\le\arg z\le-30^\circ\quad(\text{lower ray}).
\end{equation}
By \eqref{mid:precubic} and \eqref{eq:boundsb2}, $\I c\le0$,
$\R(2cz)\ge-1/16$ and $2\sin(8^\circ)+8|c|+24|d|<7/6$ for $|z|\le2$ on these rays.
Hence \eqref{eq:phicubic2} gives
\begin{equation}\label{eq:b2phideriv}
 \R\phi'(z)>5/6,\qquad \R(z\phi'(\lambda z))\ge-7/6\quad(0\le\lambda\le1).
\end{equation}

By \eqref{mid:Kheat}, $K'+K=D_+\Delta+\Delta^2/2$.
Using this identity with \eqref{mid:cz} and \eqref{eq:phicubic2} in \eqref{mid:RT} gives
\[
\begin{aligned}
 \beta(\mathcal R'+\phi'\mathcal R)
 &=\frac{Z^2 z^3}{10368(1-2Z)}
   \left(72-605Z+\frac{81-220Z}{12}z\right)\\
 &\quad+z^5\left(c^3+\frac{123+2Z}{720}D_+d+
 \tfrac72d(d+c^2)z+4cd^2z^2+\tfrac32d^3z^3\right).
\end{aligned}
\]
By \eqref{mid:cz} and $|Z|<1/6$ from \eqref{mid:precubic} and \eqref{eq:b2Zpost},
$|(1-2Z)\beta|=|1+Z/2-55Z^2/24|>17/20$.
Thus by \eqref{mid:precubic}, \eqref{eq:boundsb2} and \eqref{eq:pretab},
\[
 |\mathcal R'+\phi'\mathcal R|\le |z|^3/1500+|z|^5/440.
\]
By \eqref{eq:b2phideriv}, $|e^{\phi(\lambda z)-\phi(z)}|\le\lambda^{-7/6}$.
Integrating $(e^\phi\mathcal R)'$ along the radius gives
\begin{equation}\label{eq:b2polyerr}
 |\mathcal R(z)|\le\frac{|z|^4+2|z|^6}{4200}.
\end{equation}
By \eqref{mid:tilt} and \eqref{eq:phicubic2},
\[
 (\log\phi'-2cz-\gamma z^2)'=-z^2(6cd+4c\gamma+6d\gamma z)/\phi'.
\]
Thus $|\gamma|<1/175$ and \eqref{eq:b2phideriv} bound the logarithmic remainder by $|z|^3/400$.
By \eqref{eq:pretab}, \eqref{mid:EU} and \eqref{eq:b2polyerr},
\begin{equation}\label{eq:radialerr}
 |U|\le\frac{|\epsilon||t|^3}{4200}(7+|t|+2|\epsilon|^2 |t|^3)
 \le |t|^3/200,
\end{equation}
using $|\epsilon|^2(|\omega d|+1/400)<1/600$ and $|z|\le2$.

On the lower ray after $\tau_c$, \eqref{eq:b2tiltbound}--\eqref{eq:b2coeff} and \eqref{mid:deform} give
\[
 \R(we^{-i\alpha})\le\tfrac14\cos(5\pi/12)+\tfrac13+\tfrac1{14}
                       +2/54^2<19/40 .
\]
Since $\R(pt^2)\le0$ on both rays, \eqref{eq:b2coeff} and \eqref{mid:EU} give
\begin{equation}\label{mid:radial}
 \ell=\begin{cases}19&\text{lower ray after }\tau_c,\\9&\text{otherwise},\end{cases}
 \qquad \R E+|t|^3/200\le 9/8-|t|^3/\ell.
\end{equation}
Indeed, the maxima of both cubics on $r\ge0$
\[
 \tfrac{19}{40}r+\tfrac{r^2}{50}
   -\big(\tfrac1{13}-\tfrac1{200}-\tfrac1{19}\big)r^3,\qquad
 \tfrac23r+\tfrac{r^2}{50}
   -\big(\tfrac16-\tfrac1{200}-\tfrac19\big)r^3
\]
are below $9/8$ by differentiation.

At $|z|=2$ we extend the contour for $\mathcal Z_+$ so that $-\I K$
increases by at least one third of the distance from each endpoint.
Let $a_*=1-u$, so $W=-a_*+iv$. By \eqref{mid:precubic}, \eqref{eq:y2post}
and \eqref{eq:v2post}, $a_*>2/5$ and $0\le v\le9a_*/10$.

Write the upper endpoint as $\Delta=-x_0+iy_0$. By \eqref{eq:phicubic2}
and \eqref{eq:b2angles} with \eqref{mid:precubic} and \eqref{eq:boundsb2},
$1/5<x_0<7/10$ and $17/10<y_0<11/5$. Continue vertically for $t\ge y_0$.
By \eqref{mid:Kheat},
\[
 f(t)=a_*\sin t+v\cos t,\qquad
 -\I K(-x_0+it)=(x_0+a_*)t+v(1+x_0)-e^{x_0} f(t).
\]
We have $f(y_0)>a_*/5$, $f(t)\le f(y_0)$ up to $3\pi/2$
and $f(t)\le\sqrt2\,a_*$ thereafter. Thus
$f(t)-f(y_0)\le a_*(t-y_0)/2$ and $x_0+a_*(1-e^{x_0}/2)>1/3$.

For the lower endpoint write $\Delta=x_0-iy_0$ with new coordinates.
By \eqref{mid:precubic}, \eqref{eq:boundsb2} and \eqref{eq:b2angles},
\[
 x_0\ge\sqrt2-4|\I c|-8|d|>13/10,\qquad
 x_0+y_0\ge1+\sqrt3+4(\R c-|\I c|)-8\sqrt2|d|>23/8 .
\]
Continue along $\Delta+(1-i)t$, $t\ge0$. Since $|W|<\sqrt2$, \eqref{mid:Kheat} gives
\[
 \frac{\dd}{\dd t}[-\I K(\Delta+(1-i)t)]
 \ge x_0+y_0+2t-a_*-v-2e^{-x_0-t}>\sqrt2/3 .
\]
By \eqref{mid:epsilon} and \eqref{eq:pretab}, $h^3|\omega|<1/11$.
Thus the ends meet the contour conditions of Lemma~\ref{lem:gaussian} and the integrand in
\eqref{eq:b2bigint} decays by a factor $e^{-6r/(25h^3)}$ at distance $r$ from either endpoint.

We now integrate the difference. By \eqref{eq:radialerr}--\eqref{mid:radial},
for $|t|\le m$,
\[
 |e^{E+U}-e^E|\le |U|e^{\R E+|U|}
 \le\frac{|\epsilon|}{4200}|t|^3(7+|t|+|t|^3/3)e^{9/8-|t|^3/\ell}.
\]
For the tail of $(\beta\epsilon)^{1/2}\mathcal Z_+$ use this decay and
$|\phi'|>5/6$ from \eqref{eq:b2phideriv}. For $J$ use \eqref{mid:radial}
and $|t|^3\ge m^3+3m^2(|t|-m)$. After dividing by
$|\epsilon|e^{9/8-m^3/\ell}/\sqrt{2\pi}$ the respective bounds are
\[
 \frac65\cdot\frac{25h^3}{6|\epsilon|^2}=\frac{10|\beta|}m<\frac{12}m,
 \qquad \frac{\ell}{3m^2|\epsilon|}=\frac{\ell}{6m}.
\]
Thus the error per ray divided by $|\epsilon|$ is at most
\[
 \frac{e^{9/8}}{\sqrt{2\pi}}\left[
 \frac{\ell^{4/3}}{12600}\left(7+\ell^{1/3}+\frac{4\ell}9\right)
 +\frac{12+\ell/6}m e^{-m^3/\ell}\right]
 <\begin{cases}1/40&\ell=9,\\1/10&\ell=19.\end{cases}
\]
Here $m\ge2\sqrt6$ by \eqref{eq:pretab}, and $\Gamma(4/3),\Gamma(5/3)\le1$
by log convexity. Summing the two bounds according to \eqref{mid:radial} gives
\begin{equation}\label{eq:b2error}
 E_*=\begin{cases}1/20&\tau\le\tau_c,\\1/8&\tau>\tau_c,\end{cases}
 \qquad |(\beta\epsilon)^{1/2}\mathcal Z_+-J(p+2\sigma,w)|\le E_*|\epsilon| .
\end{equation}

By \eqref{eq:b2coeff} the exponent in \eqref{eq:b2shift} has modulus
at most $1/30$ for $\tau\le\tau_c$ and $1/45$ for $\tau>\tau_c$.
By \eqref{mid:precubic} and \eqref{mid:argp}, the two cases of \eqref{eq:tiltlog}
apply with the shift in \eqref{eq:b2tiltbound}. Hence
\begin{equation}\label{eq:b2Jbound}
 C=\begin{cases}8/15&\tau\le\tau_c,\\7/15&\tau>\tau_c,\end{cases}
 \qquad |\log(\sqrt H J(p+2\sigma,w))|\le C .
\end{equation}
By \eqref{eq:Hd}, \eqref{eq:pretab} and \eqref{eq:b2centerr},
\[
 |\epsilon|^2|H|\le|\epsilon|(|D_+/\beta|+|\epsilon|/2)<2/5,\quad
 e^{2i\chi_{\mathrm c}}\frac{\mathcal Z_+}{\mathcal Z_-}=\frac{\sqrt M\,\mathcal Z_+}{\sqrt{D_-}\,\mathcal Z_-}.
\]
Dividing \eqref{eq:b2error} by $|J(p+2\sigma,w)|$ and using \eqref{eq:b2Jbound}
bounds the relative error by $\sqrt{2/5}\,e^C E_*<1$.
Together with \eqref{eq:regularpart} this proves nonvanishing and gives
\[
 |\log(e^{2i\chi_{\mathrm c}}\mathcal Z_+/\mathcal Z_-)|
 \le C-\log\left(\frac{47}{50}\Big(1-\sqrt{2/5}\,e^C E_*\Big)\right)<2R .\qquad\square
\]

\section{Proof of Proposition~\ref{p:join}}\label{sec:joinproof}
We show that the local branches agree at shared endpoints away from $q=1$ and give all the zeros
of $F(\cdot,q)$ in order of increasing modulus.

For each $k$ use the lifts and heights of \eqref{eq:lift}--\eqref{eq:heightcut}.
Cut the circle at $1$ and at the ends of the Lambert arcs.
On saddle arcs use $\tau=n_b\theta$ from \eqref{eq:boundaryscale} and cut also
at $\theta=0$, at $\Lambda=R_k$ for $k\ge100$, and at $|\tau|=2/5$ for $b=2$.
There are finitely many cuts by \eqref{eq:latticepars} and Lemma~\ref{height}.
On each piece let $w_k=kX$ with $X$ from Propositions~\ref{p:lambert},
\ref{p:saddle} and~\ref{p:cusp}, using conjugation for $\theta<0$.

At $q\in\mathbb T\setminus\{1\}$ take all limits from the same side.
Throughout this section $w_k(q)$ denotes the resulting value on that side.
By \eqref{normalized} and \eqref{eq:selzero}, each $-q^{1-k}w_k(q)$
is a zero of $F(\cdot,q)$ and $w_k(q)\notin(-\infty,0]$.

\begin{lemma}\label{lem:rank}
For either choice of side, $|w_k(q)|<|w_{k+1}(q)|$ for every $k\ge1$.
\end{lemma}

\begin{lemma}\label{lem:complete}
If $q$ is a root of unity of order $b\ge12$, either list
$(-q^{1-k}w_k(q))_{k\ge1}$ exhausts the zeros of $F(\cdot,q)$ with multiplicity.
\end{lemma}

\begin{proof}[Proof of Proposition~\ref{p:join}]
Fix $q\in\mathbb T\setminus\{1\}$ and a circle $|z|=R$ free of zeros
of $F(\cdot,q)$. Let $m$ count the zeros inside with multiplicity.
Approach $q$ from one side through roots of unity of order at least $12$.
By uniform convergence in \eqref{Fdef} and \roc's theorem the count remains $m$.
By Lemmas~\ref{lem:rank}
and~\ref{lem:complete} these are precisely the first $m$ zeros in the list.
Each of the first $m$ labels has only finitely many cuts, so the zeros
converge to the corresponding one-sided limits at $q$.
The limits lie inside the circle and have distinct moduli by
Lemma~\ref{lem:rank}, hence exhaust the count.

Letting $R\to\infty$ and repeating on the other side proves completeness
of both lists. They agree by rank, so each $w_k$ is continuous and
\eqref{onCircle} follows.

For fixed $k$ near $q=1$, \eqref{eq:latticepars}--\eqref{eq:heightcut}
give $\zeta=1$ and $\Lambda\ge R_k$. Thus $s=-k\log q$ by \eqref{eq:boundaryscale}.
Take $\theta>0$ by conjugation. By \eqref{param}, \eqref{eq:saddlepars}
and \eqref{eq:atone}, $B=O(A^2)=O(|s|^{2/3})$ and $D_\pm\sim\pm iA$.
Hence $\chi=O(1)$ by \eqref{eq:phasecenter} and \eqref{eq:localsharp}.
Using \eqref{eq:selchi} and \eqref{eq:atone}, we get
\[
 \mathcal U=(\chi+A/2)B/\pi=O(|s|^{2/3}),\qquad
 e(1-q)w_k=\frac{k(1-q)}s\, e s f_1(s)e^{\mathcal U/k}
 =1+O_k(|1-q|^{2/3}),
\]
as claimed in \eqref{eq:bdryX}.
\end{proof}

\subsection{Proof of Lemma~\ref{lem:rank}}
Write $\ell_j=\log|w_j|$ and denote the heights in
\eqref{eq:latticepars}--\eqref{eq:heightcut} at $k=j$ by $\Lambda_*(j)$ and $\Lambda_0(j)$.
We compare the centers first, then the selected zeros on either side of height $7/2$.

\subsubsection{Comparison of the centers}\label{junctions}
Fix a lift with $\theta\ge0$. Vary $r>0$ and set $s=i\tau=ir\theta$,
taking $\tau>0$ for $b=1$. Use $A,B,f_b$ from \eqref{param}.
For the center $S(r)$ use $\chi_0$ from \eqref{eq:phasecenter} with
$n-N=\mathbf1_{\{b=1\}}/2$ and require $\tau\ge2/5$ for $b=2$.
By \eqref{eq:selchi} and $A/\kappa=s$, the first formula below holds at
$r=n_b$ on saddle arcs. The second defines the center.
\begin{equation}\label{ordS}
 \ell_k=\log|r f_b(s)|+\frac{\R(B\chi)}{r\delta},\qquad
 S(r)=\log|r f_b(s)|+\frac{\R(B\chi_0)}{r\delta}.
\end{equation}
Differentiating \eqref{param} and \eqref{eq:phasecenter} with respect to $r$
and using \eqref{inverseDerivative} gives
\begin{equation}\label{eq:slopeId}
 W=\frac B{A^2+B^2},\qquad rA'=AW,\quad rB'=B(1-W),\quad
 r\chi_0'=AW(W-1/2).
\end{equation}
We bound $S'(r)$ and, for $b=2$, the displacement $\R(B\chi)$.
\begin{lemma}\label{orderSlope}
For $b\ge2$ we have $rS'(r)\ge y_c-2/(3r)$, assuming $\tau\ge2/5$ if $b=2$.
For $b=2$, $2/5\le\tau\le\sqrt3$ and $|\chi-\chi_0|\le1/6$,
\begin{equation}\label{eq:transg}
 \R(B\chi)>-\pi/20 .
\end{equation}
\end{lemma}
\begin{proof}
It suffices to take $\tau>0$ by continuity at $\tau=0$ for $b\ge3$.
Use $z=A/\delta$ and $w$ from \eqref{eq:earlyRed}. Write $A=a+iy$,
$u=\R z$ and $X_0=\R B$ as in \eqref{hh:geo} and \eqref{mid:coords}.
By \eqref{eq:largev} and \eqref{ordS}--\eqref{eq:slopeId},
\begin{equation}\label{eq:shiftder}
 2r(rS'(r)-X_0)=\R\big(zBW[(W-1)+(W-2\chi_0/A)]\big).
\end{equation}
With $Z=(A/B)^2$ and $p_0=|Z|$ as in \eqref{eq:Zint}, we have
$p_0=y^2/X_0^2<1$ by \eqref{hh:geo} and \eqref{eq:quadrant}.
Let $D=|1+Z|^2=|BW|^{-2}$. By \eqref{eq:Zint},
$D\ge(1-p_0)^2+5p_0^2/2$ and $|1+Zt^2|^{-1}\le1+t^2/4$ for $0\le t\le1$.
For $b=2$, $|A|^2\le a\delta\le4a^2$ by \eqref{eq:geomtan} and \eqref{eq:twoX}.
For $b\ge3$, \eqref{eq:geomB} and \eqref{eq:ordX} give $X_0>4/5$ and
$|A|^2\le5a\delta/3$, so $4a^2-|A|^2\ge-(5\delta/12)^2>-1/5$.
In either case, using \eqref{hh:geo} and \eqref{eq:Bmin},
\[
 \R(1/W)=X_0\left(1+\frac{4a^2-|A|^2}{|B|^2}\right)\ge1/2,
 \qquad |W-1|\le1 .
\]
Subtracting \eqref{eq:Zint} from $BW=1/(1+Z)$ and using \eqref{eq:atanI} gives
$|W-2\chi_0/A|\le7p_0|W|/10$ since $\int_0^1(1-t^2)(1+t^2/4)\dd t=7/10$.
Since $|z|/|B|=(\I z)/X_0$ by \eqref{hh:geo}, \eqref{eq:Bmin}, \eqref{eq:geomB},
\eqref{eq:shiftder} and Cauchy--Schwarz give
\[
 2rD|rS'(r)-X_0|\le|z|\sqrt D+5p_0(\I z)/4
 \le\sqrt{D+25p_0^2/16}\le4D/3 .
\]
Indeed $16D^2/9\ge8D/3-1$ and $5D/3\ge5((1-p_0)^2+5p_0^2/2)/3\ge1+25p_0^2/16$.
This proves the slope bound since $X_0\ge y_c$ by \eqref{eq:Bmin}.

For \eqref{eq:transg} let $M=|B|/\delta$. Since $0<\arg A<\pi/2$,
$\R(A\bar Z)=-p_0|A|\cos(3\arg A)>-p_0a$ by \eqref{hh:geo}.
Thus \eqref{eq:Zint} and \eqref{eq:atanI} give
\[
 2\R(B\chi_0)>a\int_0^1\frac{1-p_0t^2}{(1+p_0t^2)^2}\dd t=\frac a{1+p_0}.
\]
By \eqref{param} and \eqref{redprof}, $B=1+i\tau-w$ and $(1-z)B=1-w$.
Hence \eqref{eq:Bshift} and $\tau\le\sqrt3$ give
$M\le4/\pi+1/4<8/5$ and $M(1-u)\le2/\pi+1/4<9/10$.
Since $u\ge1/4$ by \eqref{eq:twoX}, we have $M<3/5+5u/2$.
Indeed $(3/5+5u/2)(1-u)>9/10$ on $[1/4,2/5]$ by concavity,
and $M<8/5$ suffices for $u\ge2/5$.
Now $M-3/5<M^2/2$ gives $(M-3/5)(1+p_0)<5u/2+p_0M^2/2\le3u$
as $p_0M^2=|z|^2\le u$. With $|\chi-\chi_0|\le1/6$ this gives
$\R(B\chi)>\delta(u/(2+2p_0)-M/6)>-\pi/20$.
\end{proof}

\subsubsection{Separation for \texorpdfstring{$b=1$}{b=1}}\label{sec:b2one}
For $b=1$ set $y=r\theta>0$ and use $s=iy$, $X_0=\R B$, $M=|A|$,
$a=\R A$, $\phi=\arg A$ and $\mathcal H=B/A^2$ as in \eqref{eq:oneaux}.
By \eqref{param} and \eqref{eq:atone}, $X_0\to0$ as $y\to0$.
We show that the shift in \eqref{ordS} only increases the slope.
Since $A/\kappa=s$,
\begin{equation}\label{eq:ordweight}
 J=\chi_0/A+1/2,\qquad S(r)=\log|rf_1(iy)|-\theta\I J .
\end{equation}
With $W$ as in \eqref{eq:slopeId} and primes now denoting $y$-derivatives, we claim
\begin{equation}\label{eq:orderonevariation}
 0<\R W\le1,\qquad \I J\ge0,\qquad (\I J)'\le0 .
\end{equation}
By \eqref{eq:signchi}--\eqref{eq:Hinverse}, $\R(1/W)=X_0+\R(1/\mathcal H)\ge1$.
For $\lambda\ge\pi^2$, clearing denominators in
$\R((1-\tfrac i2\tan\phi)/(\lambda-A^2))\ge1/\lambda$ gives
$M^4\le\lambda a^2$, true by \eqref{box}. Summing by \eqref{eq:cotpf} gives
$|1/\mathcal H|\le3|1-\tfrac i2\tan\phi|<\pi$ since $\phi\le\pi/6$.
As $\I B\ge\pi^2\I\mathcal H>0$ termwise,
$\I(1/W)=\I B-\I\mathcal H/|\mathcal H|^2>0$.

By \eqref{eq:slopeId}, $yM'/M=\R W$ and $yJ'=W(W-J)$, whence
\[
 y(M\I J)'=M\I W(2\R W-\R J).
\]
By \eqref{eq:scaledChi} and \eqref{eq:ordweight}, $J\to0$ as $y\to\infty$
since $A\to\pi$ and $|B|\to\infty$. Thus $\I W\le0$ reduces the claim to
$\R J\le2\R W$. If $|B|\ge M$, let $P_t=B+t^2/\mathcal H$.
By \eqref{eq:atanI} and \eqref{eq:scaledChi},
\[
 2\R J=\R(1-\pi/A)+\int_0^1\frac{\R P_t}{|P_t|^2}\dd t\le4\R W .
\]
Indeed \eqref{box} and \eqref{eq:Hinverse} give $M^2\le\pi a$, $\R P_t\le\R P_1$ and
$|P_1|\le|P_t|+(1-t^2)/|\mathcal H|\le2|P_t|$ since
$|B|\ge1/|\mathcal H|$ and $P_1=1/W$.

If $|B|<M$, then $\R J\le1/2-\pi a/(4M^2)\le1/4$
by \eqref{eq:signchi} and \eqref{box}. Here $\I(e^{-i\phi}/W)=(|B|-|1/\mathcal H|)\cos(2\phi)<0$,
so $0\le\arg(1/W)\le\phi$. Since $|1/W|<2\pi$, we get
$\R W>\sqrt3/(4\pi)>1/8$, proving \eqref{eq:orderonevariation}.

At $r=k$ with $\Lambda\ge R_k$ and $|\chi-\chi_0|\le\epsilon_1$,
\eqref{eq:selchi}, \eqref{eq:phasecenter}, \eqref{eq:ups} and \eqref{eq:orderonevariation} give
\begin{equation}\label{eq:oneRebound}
 \R\mathcal U_0=-y\I J\le0,\qquad
 \R\mathcal U\le\epsilon_1/|\kappa|<1/5 .
\end{equation}
For general $r>0$ let
\begin{equation}\label{eq:nurank}
 \nu(r)=\min(1,1/|\kappa|)=\min(1,y/M).
\end{equation}
By \eqref{eq:orderonevariation}, $\nu$ is nondecreasing and $\nu(r)/r$
is nonincreasing. By \eqref{eq:ordweight}, \eqref{eq:largev} and
\eqref{eq:signchi},
\begin{equation}\label{eq:ordlower}
 r\frac{\dd S}{\dd r}\ge X_0\ge\max\{1-4\sin^2\phi,\pi\nu(r)\sin\phi\}
 \ge\tfrac34\nu(r),
\end{equation}
since $X_0=\pi y\sin\phi/M$. For the last inequality split at $\sin\phi=1/4$.

\subsubsection{Comparison by the Lambert series}\label{sec:moderateord}
Recall $z_r$ and $\eta_r$ from \eqref{eq:shiftz}. For $|Z|<k$ we have
\begin{equation}\label{eq:proj}
 |k+1+Z|-|k+Z|\ge\sqrt{1-|Z|^2/(k(k+1))}.
\end{equation}
Indeed, apply the arithmetic--geometric mean inequality to
$k|k+1+Z|^2/(k+1)$ and $(k+1)|k+Z|^2/k$.

\begin{lemma}\label{ord:low}
On a common piece of the cuts for $k,k+1$ where
$\min(\Lambda_*(k),\Lambda_*(k+1))<7/2$ in the interior,
we have $|w_k|<|w_{k+1}|$, including the one-sided limits.
\end{lemma}
\begin{proof}
Choose a lift maximizing $\Lambda(\sqrt{k(k+1)})$ over all lifts of $q$,
even if $k<6$, and take $\theta\ge0$ by conjugation. For a fixed lift
and $0<l\le r$, \eqref{eq:latticepars} gives
\begin{equation}\label{eq:heightpair}
 \frac lr\le\frac{\Lambda(l)}{\Lambda(r)}\le\frac rl .
\end{equation}
Thus $\Lambda(k),\Lambda(k+1)>15/16$ by Lemma~\ref{height}.
Any lift reaching $7/2$ at either label has height above $\pi/2$ at the
geometric mean by \eqref{eq:heightpair}, so it is the chosen lift.

For $q=-e^{i\vartheta}$, $|\vartheta|<\pi$, use $v$ from \eqref{eq:localized}
and extend the formula for $\Delta_r$ to $1\le r\le5$.
Suppose $j\in\{k,k+1\}$ uses the Lambert construction.
For $j\ge6$, \eqref{eq:radiusT} and \eqref{eq:Tscale} give
$C_{\Lambda_*(j)}/j<1/6$. Combining \eqref{eq:taylorcenter}--\eqref{eq:sharpX}
with \eqref{thetaexact}--\eqref{Fouriertails} and \eqref{eq:shiftz} gives
\begin{equation}\label{eq:modLam}
 f(t):=\frac{4t}{e^{4t}-4},\qquad |w_j-j-z_j-\Delta_j|<1/6+f(\Lambda(j)).
\end{equation}

First suppose both labels use the Lambert construction. We apply \eqref{eq:proj}
with $Z=z_k+\Delta_k$. By \eqref{eq:shiftz}, \eqref{eq:latticepars} and \eqref{eq:radiusT},
\[
 |z_k|^2=\Lambda(k)^2/36+(1/4-\Lambda(k)/6)|\eta_k|^2,\qquad
 |Z|^2\le 3k(k+1)/20 .
\]
Indeed for $k<6$ we have $|z_k|\le7/12$ at
$b=1$ since $\Lambda(k)\le7/2$. For $k=1$, substituting
$|\eta_1|^2=\Lambda(1)/\pi^2$ gives $|z_1|<1/2$.
For $b\ge2$ the quadratic in $|\eta_k|^2$ gives $|z_k|\le\max(1/2,k\pi^2/24-1/2)$.
For $k\ge6$ use $\Lambda(k)\le(7/2)(k+1)/k\le49/12$ by \eqref{eq:heightpair}.
Also $|\Delta_{k+1}-\Delta_k|\le1/6$. Indeed, for $2<r<5$, \eqref{eq:localized} gives
$6|\Delta'_r|=\sqrt{1+(4r-10)^2v^2}/(1+r^2v^2)^3\le1$.
For $k=5$ the height of $(-1,-\vartheta)$ at scale $6$ is at most $7/2$,
so $5|\vartheta|>1$ and $|\Delta_5|<1/6$ by \eqref{eq:localized}.

By convexity in $t$ on $[15/16,\max(7/2,j\pi^2/4)]$, for $j=k,k+1$,
$f(t)+t/(12j)<5/24+\mathbf1_{\{j=1\}}/6$.
Hence \eqref{eq:drift}, the arithmetic--geometric mean inequality and $\Delta_1=\Delta_2=0$ give
\[
 |z_{k+1}-z_k|+|\Delta_{k+1}-\Delta_k|+\sum_{j=k}^{k+1} f(\Lambda(j))<7/12 .
\]
Thus \eqref{eq:proj} and \eqref{eq:modLam} give strict separation since $7/12+1/3<\sqrt{17/20}$.

Now suppose one label uses a saddle at $b=1$. By \eqref{eq:heightpair} and
\eqref{eq:heightcut}, $\Lambda(j)\le49/12<\Lambda_0(j)$ for $j\ge100$,
so the saddle label is less than $100$. It must be $k$, since
$\Lambda(j)\ge7/2$ is equivalent to $\theta\le\alpha_j$ and $\alpha_j$
decreases by Lemma~\ref{lem:lamranges}.
Let $s=iy=ik\theta$. With $M,\phi,X_0$ from \eqref{eq:oneaux},
\eqref{eq:Hinverse} and \eqref{box} give $X_0\le M^2/6$ and
$X_0=\pi y\sin\phi/M\le\pi y/(2M)$.
Hence $X_0\le3y^{2/3}/4$. Since $y|f_1(iy)|\to1/e$ as $y\downarrow0$ by
\eqref{eq:atone}, integrating $y(\log|f_1|)'=X_0-1$ from \eqref{eq:largev} gives
\[
 |f_1|\le e^{9y^{2/3}/8-1}/y .
\]
For $k=1$, $15/14<\alpha_2\le y\le\alpha_1<7/5$, so $|f_1|\le9/8$.
For $k\ge2$, $y\ge k\alpha_{k+1}\ge20/11$ and
\eqref{eq:liftvars}, \eqref{Vb} and \eqref{eq:b1tail20} give
\[
 |f_1|\le|1+\rho^2/6|+\frac1{y(1+y^2)}\le1,
\]
since $\pi^2(y^2-1-\pi^2/12)/6\ge(1+y^2)/y$.
By \eqref{eq:selchi}, \eqref{eq:ups} and \eqref{eq:oneRebound},
\[
 |w_k|\le k|f_1|e^{1/(4k\sqrt{2k})}
 <\begin{cases}27/20&k=1,\\k+2/9&k\ge2.\end{cases}
\]
For $j=k+1$, \eqref{eq:heightpair} gives $t=\Lambda(j)\in[7/4,7/2]$.
By \eqref{eq:localized} and \eqref{eq:shiftz}, $|\Delta_j|<1/100$ and
\[
 \R z_j=-t/6+t(t/3-1/2)/(j\pi^2)\ge-7/12+7/(3j\pi^2).
\]
Thus \eqref{eq:modLam} gives $|w_j|>k+2/9$ for $k\ge2$
and $|w_2|>27/20$ since $\Delta_2=0$.

Suppose instead that the saddle label $j$ has $b\ge2$. Let $l$ be
the Lambert label, $n=j-1/2$ as in \eqref{eq:boundaryscale} and $t=\Lambda(n)$.
All heights refer to the chosen lift. If $(k,b)\ne(5,2)$, then
\eqref{eq:heightcut} and \eqref{eq:heightpair} give $6\le j<100$,
$35/12\le\Lambda(l)\le5\pi^2/9$
and $3<t\le11\pi^2/18$, so $n\theta>2/5$ if $b=2$.
Indeed $\Lambda(l)\le7/2$ for $k\ge6$, and $b\ge3$ for $k=5$.
By \eqref{eq:drift} and \eqref{eq:heightpair},
$|z_l-z_n|\le|l-n|\Lambda(l)/(6\min(l,n))<4/25$.
At $s=in\theta$, $nd^2=t$ by \eqref{eq:liftvars}.
With $J_b,F_b$ from Lemma~\ref{lem:manycorrection},
\eqref{eq:shiftz}, \eqref{Vb}, \eqref{eq:vtails}, \eqref{eq:oneshift}
and convexity in $t$ give
\[
 |w_j-j-z_n|\le J_b+\frac{7F_b}{15\sqrt t}
 +\frac2{11}\left(\frac3{16}+\frac{t^2}{25}\right)<\frac{13}{20}.
\]
If $k=5$, then $\Lambda(6)\ge7/2$ forces $b=3,4$, so $|\vartheta|\ge\pi/3-\theta>4/5$.
Thus $|w_l-l-z_l|<17/100$ by \eqref{eq:localized} and \eqref{eq:modLam}.
Apply \eqref{eq:proj} with $Z=z_l$, since $|Z|<1$ and
$13/20+4/25+17/100=49/50<\sqrt{29/30}$.

It remains to compare $w_5$ from the Lambert construction with $w_6$
from the saddle point construction for $b=2$. Here $\Lambda(6)\ge7/2$, so
$s=i\tau=11i\theta/2$ with $\tau<\sqrt3$ by \eqref{eq:latticepars} and \eqref{eq:boundaryscale}.
In \eqref{eq:localized} replace $\tan(\tau/11)$ by $\tau/11$.
With $\eta_5=(1+10i\tau/11)^{-1}$ from \eqref{eq:shiftz}, set
\begin{equation}\label{eq:fiveP}
 P(\tau)=5+\frac{5\pi^2}{24}\eta_5^2-\frac{\eta_5}2+\frac{\eta_5^5}2,\qquad
 L=\begin{cases}21/4&\tau\le2/5,\\27/5&\tau>2/5.\end{cases}
\end{equation}
For $u=\tau/11$ we have $0\le\tan u-u\le u^3$, so
$|P-5-z_5-\Delta_5|\le25u^3/(1+100u^2)^3\le1/320$.
Since $\Lambda(5)\ge35/12$ by \eqref{eq:heightpair}, \eqref{eq:modLam} gives $|w_5|<|P|+7/40$.
By \eqref{ordS}, \eqref{eq:cuspmeasure}, \eqref{eq:localsharp} and \eqref{eq:transg}, $|w_6|\ge L|f_2(s)|$
since $(11/2)e^{-4/(33\pi)}>21/4$ and $(11/2)e^{-1/55}>27/5$.

At $\tau_c=y_c^2/\delta$ from \eqref{eq:cuspvars} we have $W_+=-1$
by \eqref{eq:pre2} and \eqref{eq:saddlepars}, so $|f_2|=1/(e\tau_c)$
by \eqref{hh:height} and \eqref{param}.
Integrating $\tau\,\dd\log|f_2(i\tau)|/\dd\tau=\R B-1$ from \eqref{eq:largev},
using \eqref{eq:pre2} and \eqref{eq:twoX}, gives for $0\le\tau\le3/5$
\[
 L|f_2|\ge\frac L{e\tau_c}
 \bigg(\frac{\tau_c}{\max(\tau_c,\tau)}\bigg)^{1-y_c}>|P|+7/40 .
\]
Indeed $|P|\le P(0)$ by expanding \eqref{eq:fiveP} in $2\eta_5-1$ of modulus one.
Let $x=\tau^2$ and $m=1+100x/121$.
Then $\tau^{1/3}|P|$ increases since $m^6(|P|^2-9|\tau P'(\tau)|^2)-49(1-2x)^2$
has positive coefficients.
For $\tau\le\tau_c$ it suffices to compare at $\tau=0$. Since $1-y_c>1/3$,
$\tau^{1-y_c}(|P|+7/40)$ increases, so on $(\tau_c,2/5]$ and
$(2/5,3/5]$ it suffices to compare at the right endpoints.
At $0,2/5,3/5$ the lower bound for $L|f_2|$ exceeds
$29/4,25/4,28/5$, respectively, by \eqref{mid:critical}, $1-y_c<4/11$
and $e<87/32$. Each of these numbers exceeds the corresponding $|P|+7/40$.

For $x\ge9/25$ let $E=7/40+L/(4(1+x)^2)$ and use $\rho=\delta/(1+i\tau)$
from \eqref{eq:liftvars}. With \eqref{eq:fiveP}, the polynomial
\[
 m^5(1+x)^4\big(L^2|1+\rho^2/6|^2-8|P|^2/7-8E^2\big)
\]
has positive coefficients in $x-9/25$. Thus $L|1+\rho^2/6|>|P|+E$ by Cauchy--Schwarz,
and \eqref{Vb} and \eqref{eq:vtails} give $|w_6|>|w_5|$ since $\delta^4/25<1/4$.
\end{proof}

\subsubsection{Comparison at larger heights}\label{finalOrder}
For the pair $k,k+1$ use the cuts of both constructions and cut also
at $\Lambda_*(j)=7/2$ for $j=k,k+1$. By Lemma~\ref{ord:low}
it remains to consider arcs where both maxima exceed $7/2$.
All estimates extend to each endpoint other than $1$ using the
construction on the given side.
By \eqref{eq:heightpair}, the maximizing lift at $k$ still has height above
$7/4>\pi/2$ at $k+1$, so it maximizes there as well by Lemma~\ref{height}.
Thus $b=1$ or $k\ge6$. Take $\theta\ge0$ by conjugation and let $N=k-1/2$.

If $b=2$ and $N\theta<2/5$, then $(k+1)\theta<1$, so
$\Lambda(j)>R_j$ for both labels by \eqref{eq:latticepars} and \eqref{eq:heightcut}.
In \eqref{ordS}, $\R(B\chi)<3/5$ at $N$ by \eqref{eq:cuspmeasure}.
At $N+1$ we have $\R(B\chi)>-1/3$ by \eqref{eq:cuspmeasure} or by
\eqref{eq:localsharp} and \eqref{eq:transg}, since $(N+1)\theta<1/2$.
By \eqref{eq:largev} and \eqref{eq:twoX},
$r\,\dd\log|rf_2(ir\theta)|/\dd r=\R B\ge y_c$ on both sides of $r\theta=\tau_c$.
Integration from $N$ to $N+1$ and $\delta y_c>1$ give
\[
 \delta(\ell_{k+1}-\ell_k)>
 \log(1+1/N)-\frac3{5N}-\frac1{3(N+1)}>0
\]
by $\log(1+1/N)\ge1/k$ and $N\ge11/2$.

For each $j=k,k+1$ on the remaining arcs, let $n$ be its scale
in \eqref{eq:boundaryscale}. Use $\nu$ from \eqref{eq:nurank}
for $b=1$ and $\nu(r)=1$ otherwise. We claim
\begin{equation}\label{eq:joinwidth}
 n|\ell_j-S(n)|<\tfrac{13}{50}\nu(n).
\end{equation}
On a saddle piece with $\Lambda(j)\ge R_j$, the left side
is at most $\epsilon_b/|\kappa|$
by \eqref{ordS} and \eqref{eq:localsharp}. Use $\epsilon_1\le1/4$ from \eqref{eq:phasecenter} and
\eqref{eq:ups} for $b=1$ and \eqref{eq:Bshift} for $b\ge2$.

In the remaining cases \eqref{eq:heightcut} gives $j>50$ and $7/2\le\Lambda=\Lambda(j)\le R_j$,
including a Lambert limit at $\Lambda=R_j$. Here $\nu(n)=1$ by \eqref{eq:nurank},
since $j\theta>\pi\ge|A|$ when $b=1$ by \eqref{eq:latticepars} and \eqref{box}.
On a saddle piece, \eqref{eq:selchi} and \eqref{eq:localsharp} give $n|\ell_j-S(n)|<1/5$.
On a Lambert arc, apply \eqref{eq:smallcompare} with $\mathcal U=\mathcal U_0$.
By \eqref{ordS}, \eqref{eq:taylorcenter}--\eqref{eq:sharpX}, \eqref{eq:radiusT} and \eqref{eq:Tscale},
\[
 |e^{\ell_j}-e^{S(n)}|<C_\Lambda/j+(1+\Lambda^2/j)/15<3/20 .
\]
Since $e^{S(n)}>9n/10$ by \eqref{eq:smallscale}--\eqref{shortshift} and \eqref{eq:smallcompare},
both moduli exceed $3n/4$, proving \eqref{eq:joinwidth}.

For $b=1$, monotonicity of $\nu$ and $\nu(r)/r$ gives
\[
 \frac{\nu(k)}k+\frac{\nu(k+1)}{k+1}
 \le\frac52\int_k^{k+1}\frac{\nu(r)}r\,\dd r
\]
since $\nu(k+1)/(k+1)\le\nu(r)/r$ and $\log(1+1/k)\ge1/(k+1/2)$. Thus \eqref{eq:ordlower}
and \eqref{eq:joinwidth} imply $\ell_{k+1}>\ell_k$.

For $b\ge2$, integrate the bound in Lemma~\ref{orderSlope} from $N$
to $N+1$. By \eqref{eq:joinwidth} and $\log(1+1/N)\ge1/k$ we obtain
\[
 k(\ell_{k+1}-\ell_k)>
 y_c-\frac{13/25+2/(3k)}{1-1/(4k^2)}>0\qquad(k\ge6).\tag*{$\square$}
\]

\subsection{Proof of Lemma~\ref{lem:complete}}
Fix $q$ of order $b\ge12$ and let $\delta=\pi/b$, $N=k-1/2$ and $c=\delta/\sin\delta$.
For large $k$ the lift with $\theta=0$ maximizes the height by Lemma~\ref{height}.
By \eqref{eq:latticepars} and \eqref{eq:heightcut}, $\Lambda_0<k\delta^2<R_k$ since $\delta^2<7/100$.
At $s=0$, \eqref{param} and \eqref{eq:phasecenter} give $f_b=c$ and $\mathcal U_0=0$.
Thus \eqref{eq:localsharp} and \eqref{eq:selchi} give on either side
$|w_k|\le Nc\,e^{1/(5N)}<kc$.
By \eqref{half} and \eqref{psiFourier} at $k=1$ and $\theta=0$,
$-F(-z,q)=H_1(z,q)$ is a linear combination of
$\exp(ze^{i\ell\delta})$ for odd $\ell$ modulo $2b$.
For each integer $m\ge1$ let $R=mc$. Bounding by the largest exponential,
we find that the mean of $\log|F(z,q)|$ on $|z|=R$ is at most
\begin{equation}\label{eq:meanupper}
 \frac{R}{2\delta}\int_{-\delta}^{\delta}\cos t\dd t+O_q(1)=m+O_q(1).
\end{equation}
If the list missed a zero $z_*$, counting multiplicities, then for large $m$
the first $m$ zeros in Lemma~\ref{lem:rank} and $z_*$ would all lie inside
$|z|=R$. By \eqref{Fdef}, $F(0,q)=1$. Jensen's formula (by a radial limit
if needed) and Stirling's formula would bound the same mean below by
\[
 \log\frac R{|z_*|}+\sum_{k\le m}\log\frac R{|w_k|}
 \ge\log m+\log\frac{m^m}{m!}-O_q(1)=m+\tfrac12\log m-O_q(1),
\]
contradicting \eqref{eq:meanupper}.\hfill$\square$

\section{Proof of Theorem~\ref{coeffMain}}\label{sec:comparebranches}
Here $n\ge1$ denotes the Taylor degree in \eqref{germ}. Set $t=n/k$. We use a recurrence for
$t\le2/5$. For $t>2/5$ we estimate the error in the Lambert series
after subtracting the leading correction from the arc about $1$.

\begin{proposition}\label{p:low}
For $1\le n\le2k/5$, $a_{k,n}\approx\sigma_1(n)/k^2$.
\end{proposition}

\begin{proposition}\label{p:large}
For $n>2k/5$, $ka_{k,n}\approx 1+e^{-t}\sigma_1(n)/k$.
\end{proposition}

\begin{proof}[Proof of Theorem~\ref{coeffMain}]
For $t\le2/5$ we have $e^{-t}\approx1$ and $kt=n\le\sigma_1(n)$.
For $t>2/5$ we have $\min\{1,t\}\approx1$.
Thus Propositions~\ref{p:low} and~\ref{p:large} give \eqref{goal}.

For \eqref{ell2}, Lemma~\ref{lem:um} gives $u_j\in C(\overline\Ds)$.
By \eqref{eq:envelope}, $|(1-q)w_k|=e^{u_{k-1}-u_k}$.
Thus $e(1-q)w_k-1$ is bounded and is the Poisson integral of its boundary values.
By \eqref{eq:bdryX} their moduli are $\lesssim_k\R[(1-q)^{2/3}]$
since $|\arg(1-q)|\le\pi/2$. This harmonic bound extends to $\Ds$, so by \eqref{germ}
\begin{equation}\label{polebound}
 \left|X_k(q)-\frac1{ke(1-q)}\right|\lesssim_k |1-q|^{-1/3}\qquad(q\in\Ds).
\end{equation}
Since $|1-re^{i\theta}|\gtrsim|\theta|$ for $|\theta|\le\pi$,
Parseval applied to \eqref{germ} and \eqref{polebound} as $r\uparrow1$ gives
\[
 \sum_{n\ge1}\left|a_{k,n}-\frac1{ke}\right|^2
  \lesssim_k\int_0^\pi \theta^{-2/3}\dd\theta<\infty .
\]
The summands tend to zero, giving the limit in \eqref{ell2}.
\end{proof}

\subsection{Proof of Proposition~\ref{p:low}}\label{sec:directshort}
Let $D=q\,\dd/\dd q$. By Theorem~\ref{explicit} and \eqref{germ},
$X_k$ has a holomorphic logarithm $U_k$ on $\Ds$ with $U_k(0)=0$.

\subsubsection{The coefficient recurrence}
For $0<|q|<1$ set $f(r,q)=F(x_k(q)e^r,q)$ and $c=DU_k-k+1/2$.
By \eqref{germ}, $Dx_k/x_k=1-k+DU_k$, and by \eqref{Fdef}, $2DF=z^2F_{zz}$ at fixed $z$.
Hence $2Df=f''+2cf'$ at fixed $r$, with primes denoting $r$-derivatives.
By simplicity in Theorem~\ref{explicit}, write $f=r e^{g-cr}$ with
$g=g(r,q)$ locally holomorphic near $r=0$. Substitution gives
\[
 2Dg=2g'/r+g''+(g')^2+2rDc-c^2 .
\]
The coefficients of $r^{-1}$ and $r$ give $g'(0)=0$ and $g'''(0)=-D^2U_k$.
In \eqref{zeroProduct} any local logarithm of $(1-e^r)/r$ has odd part $r/2$. For $j<k$ factor
$-x_ke^r/x_j$ out of $1-x_ke^r/x_j$, contributing another $(k-1)r$ in total.
Thus the linear terms outside
the remaining logarithms in $g$ total $(c+k-1/2)r=rDU_k$.
At $r=0$, $\partial_r-\partial_r^3$ sends $g$ to $D^2U_k$ and $\log(1-Re^{\pm r})$
to $\pm\sum_{m\ge2}(m^2-1)R^m$ for $|R|<1$. Hence
\begin{equation}\label{sh:CM2}
 (D^2-D)U_k=\sum_{m\ge2,\ h\ge1}(m^2-1)
 \left[\left(\frac{x_k}{x_{k+h}}\right)^m-
 \left(\frac{x_{k-h}}{x_k}\right)^m\right],
\end{equation}
omitting the second term for $h\ge k$. For $0<q<1$, see also
\cite[(5) and the proof of Theorem~4]{TBreal}.
By \eqref{sharpOrd} the ratios
have modulus at most $|q|^h$, giving local uniform convergence.
By \eqref{germ} each $m$th power contains $q^{mh}$, so \eqref{sh:CM2}
determines $[q^n]U_k$ from lower degrees for $n\ge2$.

\subsubsection{The induction}
For series in a variable $v$ use the norm
$\|\sum_{a\ge0}c_av^a\|=\sum_{a\ge0}|c_a|(2/5)^a$.
We seek series $\Phi_n$ independent of $k$ such that at $v=t=n/k\le2/5$,
\begin{equation}\label{sh:induction}
 [q^n]U_k=\frac{\sigma_1(n)}{k^2}\Phi_n(v),\qquad
 \Phi_n(0)=1,\quad\|\Phi_n\|\le5/2,\quad
 \inf_{0\le v\le2/5}\Phi_n(v)\gtrsim1 .
\end{equation}
By \eqref{normalized}, \eqref{eq:wk} and \eqref{germ},
$[q]U_k=1/(k(k+1))$, so $\Phi_1(v)=1/(1+v)$ works.

Assume \eqref{sh:induction} below degree $n\ge2$. For each summand of
\eqref{sh:CM2} with $p=mh\le n$ let $u=p/n$, $s=1/m$ and set
\begin{equation}\label{sh:shifts}
 A(\pm s)=(1\mp suv)^{\pm m},\qquad
 E(\pm s)=k^2\frac{U_{k\mp h}-U_k}{\pm s}.
\end{equation}
Only degrees through $n-p$ in $q$ are needed in each $E$.
Since $h<k$ and $n-p\le2(k-h)/5$, \eqref{sh:induction} applies.
By \eqref{germ} the powers in \eqref{sh:CM2} are
$q^p A(-s)e^{E(-s)/k^2}$ and $q^p A(s)e^{E(s)/k^2}$ at $v=n/k$.
Thus, substituting $k^{-1}=v/n$ in the truncated series, set
\begin{equation}\label{sh:term}
 \begin{aligned}
 K&=\frac{k^2}s\left(A(-s)e^{E(-s)/k^2}-A(s)e^{E(s)/k^2}\right),\\
 \Phi_n(v)&=\frac1{n(n-1)\sigma_1(n)}
 \sum_{\substack{m\ge2,\ h\ge1\\mh\le n}}(m-1/m)[q^{n-p}]K .
 \end{aligned}
\end{equation}
Factoring the difference of $m$th powers gives
\begin{equation}\label{sh:J}
 A(-s)-A(s)=su^2v^2J,\qquad
 J=\frac1m\sum_{i=0}^{m-1}(1-suv)^i(1+suv)^{i-m}.
\end{equation}
Thus $[q^0]K=p^2J$ by \eqref{sh:term}. Both $\|J\|$ and $\|A(-s)\|$ are at most
$(1-2su/5)^{-m}\le25/16$ since $m\ge2$.
For $0\le v\le2/5$ both functions are at most $1$ and
$J\ge(1-suv)^m\ge3/5$. As
\begin{equation}\label{sh:weights}
 \sum_{\substack{mh=p\\m\ge2}}(m-1/m)=(1-1/p)\sigma_1(p),
\end{equation}
the terms $p=n$ in \eqref{sh:term} give a weighted mean of $J$.

\subsubsection{The shifts}
For $1\le l\le n-p$, \eqref{sh:induction} and \eqref{sh:shifts} show that
a monomial $(5v/2)^a$ in $\Phi_l$ contributes to $[q^l]E(s)/\sigma_1(l)$ the series
\[
  \left(\frac{5lv}{2n}\right)^a\sum_{j\ge1}\binom{a+j+1}j s^{j-1}(uv)^j .
\]
For $a,j\ge1$ the term $\binom{a+j}j u^j(1-u)^a$ in $(u+1-u)^{a+j}$
is at most $1/2$. Indeed the sum of its two neighbors divided by this
term is at least $2\sqrt{aj/((a+1)(j+1))}\ge1$. As $l/n\le1-u$,
$(a+j+1)/(a+1)\le1+j/2$ for $a\ge1$ and $\|\Phi_l-1\|\le3/2$ by \eqref{sh:induction},
the $j$th terms together have norm at most
\[
 P_j=\frac2{5^j}\left((j+1)u^j+\frac{3(j+2)}8\right).
\]
Here the first summand comes from $a=0$. Only even $j$ survive in
$E(s)-E(-s)$ by \eqref{sh:shifts}. Using $s^{j-2}\le2^{2-j}$ and $u^j\le u^2$ for these terms gives
\begin{equation}\label{eq:twoexp}
 \begin{aligned}
 \frac{\|[q^l]E(\pm s)\|}{\sigma_1(l)}&\le\sum_{j\ge1} P_j<2,\\
 \frac{\|[q^l](E(s)-E(-s))\|}{s\sigma_1(l)}
 &\le4\sum_{j\ge1} P_{2j}\le\frac{13+26u^2}{25}.
 \end{aligned}
\end{equation}

\subsubsection{Summation}
Write $(f*g)(l)=\sum_{i=1}^{l-1}f(i)g(l-i)$. Pairing the terms at $m$ and $l-m$ in \cite[Theorem~2.8(viii)]{RS}
and multiplying by $2/l$ gives Ramanujan's convolution identity
\begin{equation}\label{eq:sigmaconv}
 (\sigma_1*\sigma_1)(l)=\frac{5\sigma_3(l)+(1-6l)\sigma_1(l)}{12}
 \le\frac{5l^2}{12}\sigma_1(l),
\end{equation}
hence $\sigma_1^{*j}(l)\le(5l^2/12)^{j-1}\sigma_1(l)$ by induction.

Let $p<n$ and $l=n-p$. Split the difference in \eqref{sh:term} at
$A(-s)e^{E(s)/k^2}$. Apply \eqref{sh:J} to $A(-s)-A(s)$ and factor
$E(-s)^j-E(s)^j$ into $E(-s)-E(s)$ times a sum of $j$ products.
By \eqref{eq:twoexp} and \eqref{eq:sigmaconv}, the term of order $j\ge1$
in the exponential series contributes to $\|[q^l]K\|/\sigma_1(l)$ at most
\[
 \frac{25}{16}\left(\frac{8u^2}{25}+j\frac{13+26u^2}{25}\right)
 \frac1{j!}\left(\frac{2}{15}\right)^{j-1},
 \qquad
 2\|k^{-2}\|\,\frac{5l^2}{12}\le\frac2{15}.
\]
For the pointwise bound on $|[q^l]K|/\sigma_1(l)$ at $0\le v\le2/5$,
replace $25/16$ by $1$ since $J,A(-s)\le1$ by \eqref{sh:J} and \eqref{sh:shifts}.
All these terms vanish at $v=0$. After summing over $j$, the factor
following $25/16$ is at most $e^{2/15}(13+34u)/25$.
By \eqref{sh:term}, \eqref{sh:weights} and $(1-1/p)/(n(n-1))\le1/n^2$ it remains to sum
with weights $\sigma_1(p)/(n^2\sigma_1(n))$. Symmetry and \eqref{eq:sigmaconv} give
\[
 \sum_{p=1}^{n-1}\frac{\sigma_1(p)\sigma_1(n-p)}{n^2\sigma_1(n)}
 \frac{13+34p/n}{25}\le\frac5{12}\frac{13+17}{25}=\frac12 .
\]
Including the weighted mean from $p=n$ in \eqref{sh:term} gives $\Phi_n(0)=1$ and
\[
 \|\Phi_n\|\le\frac{25}{16}(1+e^{2/15}/2)<\frac52,\qquad
 \Phi_n(v)\ge\frac35-e^{2/15}/2>0\qquad(0\le v\le2/5).
\]
This proves \eqref{sh:induction}. Since the coefficients of $U_k$ are
positive in degrees $1$ through $n$, expanding $X_k=e^{U_k}$ in \eqref{germ} gives
\[
 \frac{\sigma_1(n)}{k^2}\lesssim [q^n]U_k\le a_{k,n}
 \le\sum_{j=1}^n\frac{(5/2)^j}{j!\,k^{2j}}\sigma_1^{*j}(n)
 \lesssim\frac{\sigma_1(n)}{k^2}
\]
by \eqref{eq:sigmaconv} and $n/k\le2/5$.

\subsection{Comparison of Taylor coefficients}\label{sec:longproof}
For $t>0$ take the Laurent coefficient at infinity, which exists by \eqref{Vb} and \eqref{KBparam},
\begin{equation}\label{eq:principalI}
 I(t)=[s^{-1}]e^{ts}(f_1(s)-1).
\end{equation}
For $0\le z\le1/6$ and $t\ge0$ set
\begin{equation}\label{eq:errcoef}
 \mathcal E(z,t)=\frac{1+5z}{8}
 +\frac7{64}\min\left\{1,\frac12+\frac{e^{24t/11}}{54}\right\},
 \qquad \mathcal E_*=\sup_{z,t}\mathcal E(z,t)=\frac{65}{192}.
\end{equation}
We take $z=1/\max(k,6)$. For $n\ge3$ we prove
\begin{equation}\label{eq:modelpositive}
 \left|ka_{k,n}-\frac{e^{-t}}k\sigma_1(n)-I(t)
 +\left(\frac{\pi^2}6-\frac1{3k}\right)te^{-t}\right|\le\mathcal E(z,t).
\end{equation}
The second term in \eqref{eq:errcoef} bounds the sum of the corrections $V_b$ from \eqref{Vb} with $b\ge2$.

\subsubsection{The correction at each root of unity}
By Theorem~\ref{explicit}, \eqref{germ} and \eqref{onCircle},
the boundary values of $X_k$ are the solutions constructed in
Propositions~\ref{p:lambert}, \ref{p:saddle} and~\ref{p:cusp}.
Let $\mu$ be normalized arc length on $\mathbb T$. Use the lifts
$q=\zeta e^{-i\theta}$, their orders $b$ and $\delta=\pi/b$ from \eqref{eq:lift}.
With $N,M_k$ from \eqref{eq:halfarg} and \eqref{eq:heightcut}, let $M=M_k$ and $x=M^{-1/2}$.
By Lemma~\ref{height} the arcs with $\Lambda\ge R_k$ are disjoint.
By \eqref{eq:latticepars}, \eqref{eq:heightcut} and \eqref{eq:boundaryscale} they are
\begin{equation}\label{eq:cutY}
 |n_b\theta|\le L_b:=\frac{n_b}k\sqrt{\frac{2\delta^2}{7x^2}-1}
\end{equation}
about roots of unity of orders $b\le\pi\sqrt{2M/7}$.
For $k<6$ retain only $\zeta=1$.
Let $W=k(X_k-1-v_{\rm L})$ off these arcs. On each arc let $s=in_b\theta$
and subtract the corrections from \eqref{Vb} and \eqref{eq:firstFu} by setting
\begin{equation}\label{eq:remW}
 W=k(X_k-1-v_{\rm L})-n_bV_b(s)-\frac{\mathbf1_{\{b=1\}}}{3(1+s)^2} .
\end{equation}

Apply Cauchy's formula to $k(X_k-1-v_{\rm L})$ using \eqref{germ} and \eqref{lambert}.
Near $1$ set $q=e^{-s/k}$ and indent the imaginary axis to the right at zero.
The positive orientation in $q$ runs downward in $s$.
Since $\dd q/q=-\dd s/k$ and $q^{-n}=e^{ts}$, we integrate upward with factor $e^{ts}/k$.
The terms $k/(es)$ in $kX_k$ and $kV_1$ cancel by \eqref{polebound},
\eqref{Vb} and \eqref{eq:atone}, leaving $O_k(|s|^{-1/3})$.
Extending the correction in \eqref{eq:remW} to this full upward contour gives
\begin{equation}\label{eq:per}
 \int e^{ts}\left(V_1+\frac1{3k(1+s)^2}\right)\frac{\dd s}{2\pi i}
 =I(t)-\left(\frac{\pi^2}6-\frac1{3k}\right)te^{-t}.
\end{equation}
Indeed, by Lemma~\ref{inverseLemma} deform the path from $-iR$ to $iR$
onto the right semicircle. Append the left semicircle from $iR$ to $-iR$.
Its contribution is $O(1/R)$ by \eqref{Vb} and \eqref{KBparam} since $\R s\le0$.
The resulting positive circle extracts \eqref{eq:principalI} for $f_1-1$,
and the double pole at $-1$ gives $te^{-t}$ for $(1+s)^{-2}$.
To bound the omitted tails, integrate \eqref{eq:b1tail20} and move the
rational term onto $s=-u\pm i(L_1+u/L_1)$, $u\ge0$.
Since $|1+s|^2=(1+L_1^2)(1+u^2/L_1^2)$ there, the two tails cost at most
\begin{equation}\label{eq:raytail}
 \frac{\log(1+L_1^{-2})}{2\pi}+\frac1{3\pi n L_1\sqrt{1+L_1^2}}
 \le\mathcal T:=\frac{11}{18\pi L_1\sqrt{1+L_1^2}}
\end{equation}
by $\log(1+v)\le v/\sqrt{1+v}$ and $n\ge3$. Since $1+L_1^2=2\pi^2 M/7$ by \eqref{eq:cutY},
$M\mathcal T$ decreases with $M$ and is less than $1/14$ for $k\ge6$.

For $k\ge6$ each other correction in \eqref{eq:remW} contributes, up to $\zeta^{-n}$,
the integral of $e^{ns/N}V_b(s)\dd s/(2\pi i)$ from $-iL_b$ to $iL_b$.
By \eqref{eq:liftvars} and \eqref{eq:vtails} its absolute integral on the whole axis is at most
$\delta^4/100$. Twice the truncated integral equals the full integral plus
the integral with sign reversed outside the segment. Moving the former
to $\R s=2$ multiplies its bound by $e^{2n/N}/27\le e^{24t/11}/27$.
This gives the minimum in \eqref{eq:errcoef}. For Euler's totient $\varphi$,
summing $\sum_{d\mid b}\varphi(d)=b$ against $b^{-4}$ gives
\[
 \frac{\pi^4}{100}\sum_{b\ge2}\frac{\varphi(b)}{b^4}
 =\frac9{10}\sum_{j\ge1}j^{-3}-\frac{\pi^4}{100}<\frac7{64},
\]
using $\sum_{j\ge4}j^{-3}\le\int_{7/2}^\infty u^{-3}\dd u$ by convexity.

\subsubsection{The remaining error}
By \eqref{eq:per} and \eqref{eq:raytail} it remains to bound
$\mathcal T+\int_{\mathbb T}|W|\dd\mu$ by $(1+5z)/8$ for $k\ge6$.
For $k<6$ only $b=1$ occurs, so the full $\mathcal E(z,t)$ in \eqref{eq:errcoef} is available.
On each arc in \eqref{eq:cutY}, $|\Theta|<10^{-4}$ by \eqref{Fouriertails}.
On the arc about $q=1$ let $s=iy=ik\theta$ and $\eta=(1+s)^{-1}$ as in \eqref{eq:liftvars}.
By conjugation take $y>0$. By \eqref{Vb}, \eqref{eq:selchi} and \eqref{eq:remW},
\[
 W=kf_1(e^{\mathcal U/k}-1)+\eta/2-\eta^2/3-\Theta .
\]
Let $E_1$ be the mean of $|W|$ over the full arc $|k\theta|\le L_1$,
whose $\mu$-measure is $\ell=L_1/(\pi k)$.
By \eqref{eq:oneRebound}, $\R \mathcal U_0\le0$ and $\R \mathcal U<1/5$.
Thus \eqref{eq:selchi}, \eqref{eq:phasecenter}, \eqref{eq:localsharp} and Taylor's formula at $\mathcal U_0$ and $0$ give
\[
 |kf_1(e^{\mathcal U/k}-1)-f_1\mathcal U_0|
 \le\frac{|f_1/\kappa|}{4k}\int_0^1e^{u/5}\dd u+\frac{|f_1\mathcal U_0^2|}{2k}.
\]
Since the integral is less than $10/9$, \eqref{eq:firstFu} and conjugation give
\begin{equation}\label{eq:arcmean}
 E_1\le 10^{-4}+\frac3{14L_1^{1/3}}+
 \frac5{18k}\left(\frac{L_1}{2\pi}+\frac3{7L_1^{1/3}}\right)
 <\begin{cases}4/11&k<6,\\2/15+1/(3M)&k\ge6.\end{cases}
\end{equation}
For $k<6$ use monotonicity of $L_1$ and $k/L_1$ in \eqref{eq:cutY}.
Otherwise let $u=6/M$. Since $2\pi^2/7-1/6\le L_1^2/M\le2\pi^2/7$, the first bound is at most
\[
 10^{-4}+\frac5{36}u^{1/6}+\frac{\sqrt u}{32}+\frac u{72}
 <\frac2{15}+\frac u{18}
\]
by $6u^{1/6}\le5+u$ and $2\sqrt u\le1+u$.

For $k<6$ only the arc about $1$ occurs. Off it $|W|\le1/6+|\Delta_k|$
by \eqref{eq:taylorcenter} and \eqref{eq:sharpX}. Using \eqref{eq:arcmean} on the arc and integrating
\eqref{eq:localized} with $\int_0^\infty(1+v^2)^{-5/2}\dd v=2/3$ gives
\[
 \int_{\mathbb T}|W|\dd\mu+\mathcal T
 <\frac16+\ell\left(\frac4{11}-\frac16\right)
 +\frac{(k-2)_+}{9\pi k}+\mathcal T .
\]
For $k=1$ this is less than $\mathcal E_*=\mathcal E(1/6,t)$ by \eqref{eq:errcoef} since $t\ge3$.
For $2\le k<6$ it is less than $\mathcal E(1/6,0)$ already at $k=2$
and decreases, since $k\mathcal T$ in \eqref{eq:raytail} decreases and exceeds $2/(9\pi)$.

Now let $k\ge6$. On each arc \eqref{eq:cutY} with $b\ge2$ take
$s=i\tau=iN\theta$, with $\tau\ge0$ by conjugation.
With $\eta_r,z_r$ from \eqref{eq:shiftz} and $\Theta$ at scale $k$,
\eqref{thetaexact}, \eqref{Vb} and \eqref{eq:remW} give
\begin{equation}\label{eq:thigh}
 W=kX_k-Nf_b-\frac{1-\eta_N}2+z_N-z_k-\Theta .
\end{equation}
Use $d=\delta|\eta_N|$ by \eqref{eq:liftvars} and \eqref{eq:shiftz}. Since $\Lambda(k)\ge R_k$, \eqref{eq:drift} gives
$|z_N-z_k|\le\delta^2|\eta_N\eta_k|/12\le d^2/12$.

For $b=2$ and $0\le\tau\le2/5$, \eqref{param} gives $|f_2/\kappa|=e^{\R B-1}/|\cos A|\le1$
since $0\le\R A\le\I A$ and $|B|\le1$ by \eqref{eq:pre2}, \eqref{eq:y2post} and \eqref{eq:twoX}.
By \eqref{eq:selchi}, \eqref{eq:cuspmeasure} and convexity,
\[
 |kX_k-Nf_2|\le|\chi|\int_0^1 e^{3u/(5N\delta)}\dd u
 \le|\chi|\frac{1+e^{3/(5N\delta)}}2\le\frac{25}{24}|\chi|.
\]
By \eqref{eq:thigh}, $|W|-1/3\le25|\chi|/24+\tau/2-1/8$ since
$10^{-4}+\pi^2/48<1/3-1/8$. Integrating \eqref{eq:cuspmeasure} over lengths
$3/16$ and $17/80$ and using $3(N/7)^{1/3}\le2+N/7$ gives
\begin{equation}\label{eq:tcusp}
 k\int_{|\tau|\le2/5}\left(|W|-\frac13-\frac5{4M}\right)\dd\mu
 \le\frac{k}{\pi N}\left(\frac3{16}+\frac{2N}{189}-\frac1{2M}\right)
 <\frac1{32}+\frac k{200}.
\end{equation}
Here $(25/24)(17/80)<2/9$ and $3/64+4/27+\int_0^{2/5}(\tau/2-1/8)\dd\tau<3/16$.
Since $M\le k$, $k(3/16-1/(2M))/N\le3/16-2/(5k)$.
The last step follows by the arithmetic--geometric mean inequality.

For $b\ge3$ and for $b=2$ with $|\tau|>2/5$, use $F_b,J_b$ from Lemma~\ref{lem:manycorrection}.
Then \eqref{eq:localsharp}, \eqref{eq:oneshift} and \eqref{eq:thigh} give
\begin{equation}\label{eq:pointcost}
 |W|\le10^{-4}+J_b+\frac{9x^2}{44}+\frac{d^2}{12}
 +\frac{13F_bx^2}{11d}<\frac4{15}+\frac54x^2+\frac{\mathbf1_{\{b=2\}}}{15}.
\end{equation}
Indeed $1/k\le x^2$, $1/N\le12x^2/11$ and $d\ge\sqrt{7/2}\,x$ by \eqref{eq:cutY}. By convexity in $d$ test
$\sqrt{7/2}\,x$ and the upper endpoint, $5\pi/(2\sqrt{29})$ for $b=2$
and $\pi/3$ for $b\ge3$. Use $J_b\le\pi/42$ and $F_b\le11/9$ for $b\ge3$.
After subtracting $5x^2/4$, the lower-endpoint bound increases on
$[0,1/\sqrt6]$ and the other is affine in $x^2$, giving \eqref{eq:pointcost}.

\subsubsection{Summation}
Let $r=\min(\Lambda_*,R_k)$ and $a=4/15+9/(20M)$. Outside the arcs
\eqref{eq:cutY} about $\pm1$, with $C_r$ from \eqref{eq:radiusT},
\begin{equation}\label{eq:layercost}
 |W|\le C_r/k+a\mathbf1_{\{\Lambda_*\ge\Lambda_0\}} .
\end{equation}
Indeed below $\Lambda_0$ use \eqref{eq:taylorcenter}--\eqref{eq:sharpX},
and above $R_k$ use \eqref{eq:pointcost} since $C_{R_k}/k\ge4/(5M)$.
For $\Lambda_0\le\Lambda_*<R_k$ we have $r=\Lambda_*>6$ by \eqref{eq:heightcut} and
$|W|<4/15+r^2/(15k)$ by \eqref{eq:localsharp} and \eqref{eq:smallcompare},
with $C_r-r^2/15=(r-6)(r-3)/30+1/40$.

For $u>\pi/2$, replacing $(k,u)$ by $(\pi k/(2u),\pi/2)$ in
$\Lambda(k)\ge u$ dilates each arc by $2u/\pi$ by \eqref{eq:latticepars}.
The enlarged arcs have disjoint interiors by Lemma~\ref{height}.
Thus $\mu\{\Lambda_*\ge u\}\le\pi/(2u)$ for all $u>0$.
Using $\Lambda_*\ge\pi\sqrt3/4$ from the same lemma and integrating
\eqref{eq:radiusT} in layers gives
\begin{align}
 \int C_r\dd\mu+ka\mu\{\Lambda_*\ge\Lambda_0\}
 &\le C_{\pi\sqrt3/4}+\frac\pi{10}\int_{3/2}^{R_k}\frac{u-3/2}u\dd u
 +\frac{ka\pi}{2\Lambda_0}\notag\\
 &<\frac56+\frac{4\pi M}{105}+\frac{k-M}{9}.\label{eq:layers}
\end{align}
Here $R_k=7/2+7(k-M)/100$ and $k/\Lambda_0\le2M/7+(k-M)/6$
by \eqref{eq:heightcut}. Split the integral at $7/2$ and use $a<1/3$
when $k>M$, so $7\pi/1000+a\pi/12<1/9$.

On the arc about $-1$ the term $\mathbf1_{\{b=2\}}/15$ in \eqref{eq:pointcost}
costs at most $\ell/30$ since $L_2/N\le L_1/(2k)$ by \eqref{eq:cutY}.
The excess on $|\tau|\le2/5$ is bounded by \eqref{eq:tcusp}.
On the arc about $1$ we replace $4/15+5/(4M)$ by the mean $E_1$ in \eqref{eq:arcmean}.
Indeed $k^2\ell^2=2M/7-1/\pi^2>4M/15$ by \eqref{eq:cutY}, so
\[
 k\ell\left(\frac4{15}+\frac5{4M}-E_1-\frac1{30}\right)
 >\sqrt{\frac{4M}{15}}\left(\frac1{10}+\frac{11}{12M}\right)
 \ge\frac{\sqrt{22}}{15}.
\]
By \eqref{eq:raytail}, $k\mathcal T\le k/(14M)$ with $k/M=1+(k-M)/50$.
Combining these changes to \eqref{eq:layercost} with \eqref{eq:layers} and \eqref{eq:tcusp} gives
\[
 k\left(\int |W|\dd\mu+\mathcal T\right)
 <\frac56+\frac1{14}+\frac1{32}-\frac{\sqrt{22}}{15}
 +\left(\frac{4\pi}{105}+\frac1{200}\right)k<\frac{k+5}8 ,
\]
where $1/9+1/700<4\pi/105$. Together with \eqref{eq:per} and \eqref{eq:errcoef}
this proves \eqref{eq:modelpositive}.

\subsubsection{The principal term for \texorpdfstring{$t\ge1$}{t at least 1}}
For $t\ge1$ we show that $I(t)$ in \eqref{eq:principalI} satisfies $I(t)\lesssim1$ and
\begin{equation}\label{eq:lowerI}
 I(t)\ge\max\left\{\frac1e,\frac3{2e}-\frac{t-1}{2\pi^2}\right\}
 -\frac{e^{-t}}{7t}.
\end{equation}
By \eqref{param}, $s=A(1-A\cot A)/\pi$ has a simple pole at $\pi$.
Continuing $f_1$ in $A$ by \eqref{param}, the change of variable in
\eqref{eq:principalI} reverses the orientation around $A=\pi$, giving
\begin{equation}\label{eq:resI}
 I(t)=-\operatorname{Res}_{A=\pi}e^{ts}f_1(s)\dd s .
\end{equation}
Integrate up $\R A=0$, indenting right at zero, and down
$\R A=\pi+\varepsilon$ with $\varepsilon\downarrow0$.
The horizontal ends vanish since $sf_1=(A/\sin A)e^{-A\cot A-s}$
and $\R s=-2|\I A|\R A/\pi+O(1)$ there.
No other singularity intervenes. For $A=a+iy$, $a>0$, $\tan A=A$ has
no real root up to $\pi+\varepsilon$ and would force
$\sin(2a)/(2a)=\sinh(2y)/(2y)$ if $y\ne0$.

For $y>0$ let $p=y/\sinh y$, $h=y\coth y-1$ and $V=yh/\pi$.
Regard $g(V)=p e^{-1-h}$ as a function of the increasing variable $V$, with $g(0)=1/e$.
For $x\ge0$ let
\begin{equation}\label{eq:sineI}
 S(x)=\int_0^\infty g(V)\sin(xV)\frac{\dd V}V .
\end{equation}
On $A=iy$, \eqref{param} gives $s=-iV$. Since $\dd s/s\sim3\dd A/A$ at zero,
the left line and the indentation in \eqref{eq:resI} contribute $3/(2e)-S(t-1)/\pi$.
With derivatives in $V$, $(\log g)'=-\pi/y$, so $-g'$ is positive and decreasing.
Integrating by parts in \eqref{eq:sineI} and pairing consecutive half-periods gives
\[
 xS'(x)=\int_0^\infty(-g')\sin(xV)\dd V\ge0\qquad(x>0).
\]
Dirichlet's integral gives $\lim_{x\to\infty}S(x)=\pi g(0)/2$. Also $\sin u\le u$ for $u\ge0$
gives $S(x)\le x/(2\pi)$ for $x\ge0$. Indeed if $w_\pm=y\coth y\pm y$, then
$g=w_\pm e^{-w_\pm}$. As $y$ runs from $0$ to $\infty$,
$w_+$ runs from $1$ to $\infty$ and $w_-$ from $1$ to $0$. Thus
\[
 2\pi\int_0^\infty g\dd V=-2\int_0^\infty y\dd g
 =\int_0^\infty g\dd(w_+-w_-)=\int_0^\infty w e^{-w}\dd w=1 .
\]

On the right line in \eqref{eq:resI} integrate $e^{ts}\dd s$ by parts before letting
$\varepsilon\downarrow0$. Near $\pi$, $s=-\pi/(A-\pi)+O(1)$ has real
part bounded above on this line and $\partial_A f_1=O(A-\pi)$ by
\eqref{Vb} and \eqref{KBparam}. On $A=\pi+iy$, \eqref{param} gives $\R s=-1-2h$ and
$B-1-s=hA/\pi$. Thus \eqref{inverseDerivative} and \eqref{eq:largev} give
$\partial_A f_1=h f_1(\partial_A s)/B$, of modulus
$e^h(-p'(y))|1+(A/B)^2|$ since $-p'(y)=ph/y$.
Here $|1+(A/B)^2|\le1$ since $\R(A\bar B)=\pi$ and
\[
 |B|^2=1-2y\coth y+|A|^2\coth^2y
 \ge\pi^2+(y-1)^2\ge |A|^2/2+2\pi^2/|A|^2 .
\]
Also $h\ge2(1-p)$ since $y(\cosh y+2)\ge3\sinh y$ by the power series.
Thus the right contribution has modulus at most
\[
  \frac{e^{-t}}{\pi t}\int_0^\infty e^{-(2t-1)h}(-p'(y))\dd y
  \le\frac{e^{-t}}{\pi t}\int_0^1e^{-2(1-p)}\dd p<\frac{e^{-t}}{7t}.
\]
Combining this with $0\le S(t-1)\le\min\{\pi/(2e),(t-1)/(2\pi)\}$
in \eqref{eq:resI} gives \eqref{eq:lowerI} and $I(t)\lesssim1$.

\subsection{Proof of Proposition~\ref{p:large}}
For $n=1,2$ the restriction $n>2k/5$ leaves finitely many $k$.
Equating powers of $q$ in \eqref{normalized} using \eqref{eq:wk} and \eqref{germ} gives
\[
 a_{k,1}=\frac1{k(k+1)},\qquad a_{k,2}=\frac{3k^2-1}{k^2(k+1)^2}.
\]
For $n\ge3$ let $D_n=e^{-t}(\sigma_1(n)-n-1)/k\ge0$.
Since $e^{-t}(n+1)/k\le(1+t)e^{-t}\le1$, it suffices to show
$ka_{k,n}-D_n\approx1$. The upper bound follows from \eqref{eq:modelpositive}
once $I(t)\lesssim1$. For the lower bound use $z=1/\max(k,6)\le1/k$
in \eqref{eq:modelpositive}. With $c=\pi^2/6-1$ it suffices to prove
\begin{equation}\label{eq:midtest}
 I(t)+\big(z(1+t/3)-ct\big)e^{-t}-\mathcal E(z,t)\gtrsim1.
\end{equation}

For $2/5\le t\le1$ let $H(s)=s(1+s)^2V_1(s)$ with $V_1$ from \eqref{Vb}.
By Lemma~\ref{inverseLemma}, \eqref{eq:atone}, \eqref{KBparam} and \eqref{eq:b1tail20},
$H$ is continuous on $\R s\ge0$,
vanishes at infinity and satisfies $|H|\le1$ by the maximum principle.
In \eqref{param} take $A=\pi/2+r$. Then
\[
 B=1+A\tan r,\qquad s=AB/\pi,\qquad f_1(s)=\frac{\pi e^{B-1-s}}{B\cos r}.
\]
At $r=1/3,1/2$ we have $1<s<3/2$ and respectively $H(s)>1/100$,
$H(s)<-1/100$. These bounds follow from $157/50<\pi<22/7$ and the
alternating series for $\sin r,\cos r,e^{B-1-s}$ through degree five,
with errors bounded by the next terms. Thus $H(a)=0$ for some $1<a<3/2$.
Schwarz's lemma gives $|H(s)|\le|(s-a)/(s+a)|$. Moving the $V_1$
integral in \eqref{eq:per} to $\R s=a$ and using $|s+a|\ge|s+1|$ gives
\begin{align*}
 \left|I(t)-\frac{\pi^2}6te^{-t}\right|
 &\le\frac{e^{at}}{\pi}\int_0^\infty
 \frac{y\dd y}{\sqrt{a^2+y^2}((1+a)^2+y^2)^{3/2}}\\
 &=\frac{e^{at}}{\pi(1+a)(1+2a)}\le\frac{e^t}{6\pi}
\end{align*}
by log convexity in $a$ and $e^{1/2}<5/3$. Thus $I(t)\lesssim1$ and
the left side of \eqref{eq:midtest} is at least
\[
 (t+z(1+t/3))e^{-t}-\frac{e^t}{6\pi}-\mathcal E(z,t).
\]
This is concave in $t$ and affine in $z$ since the minimum in \eqref{eq:errcoef}
takes its second entry. All four corner values on $[2/5,1]\times[0,1/6]$
exceed $1/300$.

For $t\ge1$, $(1+t/3)e^{-t}<5/8$, so by \eqref{eq:errcoef} we may take
$z=1/6$ in \eqref{eq:midtest} and replace $\mathcal E$ by $\mathcal E_*$.
Let $\alpha=3/(2e)-\mathcal E_*$ and
\[
 D(t)=\big((c-1/18)t+1/(7t)-1/6\big)e^{-t},\qquad
 G(t)=te^t\big(\alpha-(t-1)/(2\pi^2)-D(t)\big).
\]
By \eqref{eq:lowerI}, the left side of \eqref{eq:midtest} is at least
$\max\{1/e-\mathcal E_*-D(t),G(t)/(te^t)\}$.
For $t\ge9/2$, $D(t)\le D(9/2)<1/e-\mathcal E_*$.
Thus $G(9/2)>0$ since $3/(2e)-7/(4\pi^2)>1/e$.
Direct substitution gives $G(1),G'(1),G''(1)>0$, and
\[
 e^{-t}G'''(t)=(t+3)\alpha-(t^2+5t+3)/(2\pi^2)
\]
decreases for $t\ge1$ since $\alpha<7/(2\pi^2)$. Hence $G''$, then $G'$,
can change sign only from positive to negative. Thus $G$ has a positive
minimum at an endpoint of $[1,9/2]$, proving \eqref{eq:midtest}.

\subsection*{Declarations}
Data sharing is not applicable to this article as no datasets were generated or analyzed during the current study.
The authors have no relevant financial or non-financial interests to disclose.
The authors formulated the research questions and guided the development of the proofs.
They used LLM to assist in exploring possible arguments, checking proof details and refining the exposition. The authors take full responsibility for the mathematical results and proofs presented in this article.

\end{document}